\documentclass[11pt]{amsart}
\usepackage[a4paper,margin=23mm]{geometry}
\usepackage{amsmath,amssymb,amsthm}
\usepackage{enumitem}
\usepackage{xcolor}
\usepackage{tikz}
\usetikzlibrary{arrows.meta,positioning,shapes.geometric,decorations.pathreplacing,calc,fit,backgrounds}
\usepackage[unicode,colorlinks=true,linkcolor=blue!60!black,urlcolor=blue!60!black,citecolor=blue!60!black]{hyperref}

\newtheorem{theorem}{Theorem}[section]
\newtheorem{lemma}[theorem]{Lemma}
\newtheorem{corollary}[theorem]{Corollary}
\newtheorem{proposition}[theorem]{Proposition}
\newtheorem{claim}[theorem]{Claim}
\newtheorem{conjecture}[theorem]{Conjecture}
\theoremstyle{definition}
\newtheorem{definition}[theorem]{Definition}
\theoremstyle{remark}

\def\eps{\varepsilon}
\newcommand{\one}{\mathbf{1}}
\newcommand{\E}{\mathbb{E}}
\renewcommand{\Pr}{\mathbb{P}}
\newcommand{\tr}{\operatorname{tr}}
\newcommand{\Var}{\operatorname{Var}}
\newif\ifarxiv
\arxivtrue 
\newcommand{\arxivversion}{the arXiv version~\cite{arXivVersion}}
\newcommand{\appA}{\ifarxiv Appendix~\ref{sec:app-ore}\else Appendix~A of \arxivversion\fi}
\newcommand{\appB}{\ifarxiv Appendix~\ref{app:proofs}\else Appendix~B of \arxivversion\fi}
\newcommand{\arxref}[2]{\ifarxiv\ref{#1}\else #2 of \arxivversion\fi}
\newcommand{\parttitle}[1]{\bigskip\begin{center}\large\bfseries #1\end{center}\addcontentsline{toc}{part}{#1}\addtocontents{toc}{\protect\tocindent}\medskip}
\makeatletter
\newcommand{\tocflush}{\def\l@section{\@tocline{1}{0pt}{0pt}{}{}}}
\newcommand{\tocindent}{\def\l@section{\@tocline{1}{0pt}{1pc}{}{}}}
\renewcommand{\tocsection}[3]{\indentlabel{\@ifnotempty{#2}{\@ifempty{#1}{\sbox\tw@{00}\hbox to\wd\tw@{\hss#2}}{#1 #2}.\quad}}#3}
\makeatother
\newcommand{\parhead}[1]{\medskip\noindent\textbf{#1}}
\tikzset{
  vtx/.style={circle,fill=black,inner sep=1.3pt},
  redvtx/.style={circle,fill=red!70!black,inner sep=1.6pt},
  fedge/.style={blue!70!black,thick},
  part/.style={draw,rounded corners=6pt,fill=black!5},
  redpart/.style={draw=red!70!black,rounded corners=4pt,fill=red!8},
  rededge/.style={red!70!black,thick},
  delvtx/.style={circle,draw=black,fill=white,inner sep=1.3pt},
}

\title{The Bollob\'as--Eldridge--Catlin conjecture holds asymptotically}
\author{Jaehoon Kim}
\address{Department of Mathematical Sciences, KAIST, South Korea}
\email{jaehoon.kim@kaist.ac.kr}
\author{Hong Liu}
\address{Academy of Mathematics and Systems Science, Chinese Academy of Sciences, Beijing, China}
\email{liuhong@amss.ac.cn}
\thanks{J.~Kim was supported by the National Research Foundation of Korea (NRF) grant funded by the Korea government (MSIT) No.~RS-2023-00210430. H.~Liu was supported by CAS and IBS-R029-C4.}
\date{}

\begin{document}
\begin{abstract}
We prove that for every $\eps>0$ and all sufficiently large $n$, two graphs $H$ and $F$ on $n$ vertices pack whenever $(\Delta(H)+1)(\Delta(F)+1)\leq(1-\eps)n$. This settles the conjecture of Bollob\'as, Eldridge and Catlin asymptotically. When one of the two graphs has bounded maximum degree, we prove the exact conjectured bound $(\Delta(H)+1)(\Delta(F)+1)\leq n+1$ for all sufficiently large $n$. This extends the theorem of Hajnal and Szemer\'edi from clique factors to all graphs of bounded maximum degree. For these graphs, we use a random homomorphism balanced by a fixed point argument. For graphs of large maximum degree, we fix the images of most vertices in random rounds. In each round, every remaining vertex has its image fixed with the same probability, and we analyze the rounds by matrix concentration. We also prove, for large $n$, the Ore-type strengthening conjectured by Kostochka and Yu when $H$ has bounded maximum degree, and a conjecture of Csaba.
\end{abstract}

\maketitle
\setcounter{tocdepth}{1}
\tableofcontents
\addtocontents{toc}{\protect\tocflush}

\section{Introduction}\label{sec:intro}

Two graphs $H$ and $F$ on $n$ vertices \emph{pack} if there is a bijection $\pi:V(H)\to V(F)$ such that $\pi(x)\pi(y)$ is not an edge of $F$ for every edge $xy$ of $H$. Such a bijection is a \emph{packing} of $H$ and $F$. Thus $H$ and $F$ pack if and only if the complement of $F$ contains $H$. Sauer and Spencer~\cite{SS78} and, independently, Catlin (see~\cite[p.~300]{SS78}) proved that $H$ and $F$ pack whenever $2\Delta(H)\Delta(F)<n$. Bollob\'as and Eldridge~\cite{BE78} and Catlin~\cite{Cat76} conjectured that a product about twice as large is enough.

\begin{conjecture}[Bollob\'as, Eldridge and Catlin]\label{conj:bec}
If $H$ and $F$ are graphs on $n$ vertices with $(\Delta(H)+1)(\Delta(F)+1)\leq n+1$, then $H$ and $F$ pack.
\end{conjecture}

This bound would be best possible. For example, let $d\geq 1$ and let $d+1$ divide $n$. Then $n/(d+1)$ disjoint copies of $K_{d+1}$ do not pack with a graph which contains a clique on $n/(d+1)+1$ vertices, as a packing places at most one vertex of each copy on the clique.

Let $G$ be the complement of $F$, and let $d\geq 0$ be an integer. The condition $(d+1)(\Delta(F)+1)\leq n+1$ is equivalent to $\delta(G)\geq(dn-1)/(d+1)$. Hence Conjecture~\ref{conj:bec} states that, for every $d$, every such $G$ contains every $n$-vertex graph $H$ with $\Delta(H)\leq d$. When $d+1$ divides $n$ and $H$ is the disjoint union of $n/(d+1)$ copies of $K_{d+1}$, this is the theorem of Hajnal and Szemer\'edi~\cite{HS70} on clique factors. The conjecture would thus extend this classical theorem from clique factors to all graphs of maximum degree at most $d$. The conjecture has been open for about fifty years and is one of the central problems of extremal graph theory. We refer to the survey of Kierstead, Kostochka and Yu~\cite{KKY09} for more on packing problems.

In this paper, we prove Conjecture~\ref{conj:bec} asymptotically.

\begin{theorem}\label{thm:asymp}
For every $\eps\in(0,1)$, there exists $n_0$ such that if $H$ and $F$ are graphs on $n\geq n_0$ vertices with $(\Delta(H)+1)(\Delta(F)+1)\leq(1-\eps)n$, then $H$ and $F$ pack.
\end{theorem}

Here both maximum degrees may depend on $n$, and both may be of order $\sqrt{n}$. Theorem~\ref{thm:asymp} follows from two theorems, one for each range of the maximum degrees. We prove them in Parts~I and~II.

In the first range, one of the two graphs has bounded maximum degree. For general $H$, the case $\Delta(H)\leq d$ of Conjecture~\ref{conj:bec} was known only for $d\leq 4$. It is easy for $d=1$. Aigner and Brandt~\cite{AB93} proved it for $d=2$, and Alon and Fischer~\cite{AF96} proved independently that $\delta(G)\geq 2n/3$ suffices for large $n$. Csaba, Shokoufandeh and Szemer\'edi~\cite{CSS03} proved the case $d=3$ for large $n$, and Csaba~\cite{Csa03} proved the case $d=4$ for large $n$ in an unpublished manuscript (see~\cite[p.~662]{Csa07} and~\cite[Section~7.3]{SimSze19}). For bipartite $H$, Csaba~\cite{Csa07} proved the case $\Delta(H)\leq d$ for every $d\geq 2$ and large $n$. For such $H$ and large $d$, Allen, B\"ottcher, Skokan and Sudakov~\cite{ABSS26} showed that the bound on $\delta(G)$ can be lowered by a term of order $n\log d/d$ when $n$ is large enough in terms of $d$. They also showed that this order of magnitude is best possible. In a forthcoming paper~\cite{KK26}, Kang and the first author generalize their result to graphs $H$ of higher chromatic number. We prove the conjecture in this range for all sufficiently large $n$.

\begin{theorem}\label{thm:bec}
For every integer $K\geq 0$, there exists $n_0$ such that if $H$ and $F$ are graphs on $n\geq n_0$ vertices with $\min\{\Delta(H),\Delta(F)\}\leq K$ and $(\Delta(H)+1)(\Delta(F)+1)\leq n+1$, then $H$ and $F$ pack.
\end{theorem}

The bound is sharp, by the example above and those of Subsection~\ref{subsec:concl-b}. We assume nothing about the structure of $H$ such as small bandwidth~\cite{BST09}, so $H$ may be an expander.

In the second range, both maximum degrees are large. Here Kaul, Kostochka and Yu~\cite{KKY08} proved that $H$ and $F$ pack if $\Delta(H),\Delta(F)\geq 300$ and $(\Delta(H)+1)(\Delta(F)+1)\leq 0.6n+1$. To the best of our knowledge, no better bound had been proved for general graphs since then. We show that the bound of Conjecture~\ref{conj:bec} suffices up to a factor $1-\eps$.

\begin{theorem}\label{thm:main}
For every $\eps\in(0,1)$, there exists $d_0$ such that, for every $n$, two graphs $H$ and $F$ on $n$ vertices pack whenever $\Delta(H),\Delta(F)\geq d_0$ and $\Delta(H)\Delta(F)\leq(1-\eps)n$.
\end{theorem}

We do not need to assume that $n$ is large, as the hypotheses imply $n\geq d_0^2$. Theorem~\ref{thm:main} fails with $\eps=0$, and for $\eps\leq 1/2$ it fails without the assumption that both maximum degrees are large. The examples have $(\Delta(H)+1)(\Delta(F)+1)>n+1$ (Subsection~\ref{sec:remarks}).

To deduce Theorem~\ref{thm:asymp}, let $d_0$ be given by Theorem~\ref{thm:main} and $n_0$ by Theorem~\ref{thm:bec} with $K=d_0$. If $\min\{\Delta(H),\Delta(F)\}\leq d_0$, then $H$ and $F$ pack by Theorem~\ref{thm:bec}. Otherwise they pack by Theorem~\ref{thm:main}, as $\Delta(H)\Delta(F)<(\Delta(H)+1)(\Delta(F)+1)$.

In 2009, Kun announced a proof of Theorem~\ref{thm:main}~\cite{Kun09} and Conjecture~\ref{conj:bec} for $n\geq 10^8$, but no manuscript has appeared. As far as we know, this paper gives the first written proof of Theorem~\ref{thm:main}.

\parhead{Further results.}
Let $\Delta(H)\leq d$ with $d\geq 2$. The exact bound $\delta(G)\geq(dn-1)/(d+1)$ is needed only when $H$ is close to a $K_{d+1}$-factor. We measure this as follows.

\begin{definition}\label{def:flexible}
Let $d\geq 1$ be an integer and let $H$ be a graph. We call a vertex of $H$ \emph{flexible} if it does not lie in a component of $H$ which is isomorphic to $K_{d+1}$.
\end{definition}

In a complete $(d+1)$-partite graph $G$, every copy of $K_{d+1}$ has one vertex in each part, so $G$ contains a $K_{d+1}$-factor only if all parts have the same size. A component $K_d$ of $H$ has only flexible vertices and can leave out any one part, so such components let the parts have different sizes. We prove that if $H$ has at least $\mu n$ flexible vertices and $n$ is large, then $\delta(G)\geq(d/(d+1)-\varepsilon)n$ is already enough for $G$ to contain $H$ (Theorem~\ref{thm:flex}). Here $\varepsilon>0$ depends only on $d$ and $\mu$, and for fixed $d$ the largest possible $\varepsilon$ is of order $\mu$ (Subsection~\ref{subsec:concl-b}).

For bipartite $H$ and large $n$, Csaba~\cite{Csa07} in fact proved that $\delta(G)\geq(1-\beta)dn/(d+1)$ suffices for some $\beta>0$ which depends on $d$. He conjectured that this holds whenever $\Delta(H)=d$ and $\chi(H)\leq d$, for some $\beta>0$ which depends on $\chi(H)$ and $d$. He announced a proof for $d\leq 4$. A graph $H$ with $\chi(H)\leq d$ has no component isomorphic to $K_{d+1}$, so all its vertices are flexible. Hence Theorem~\ref{thm:flex} with $\mu=1$ implies this conjecture for all $d$ and large $n$.

\begin{corollary}\label{cor:csaba}
For every integer $d\geq 2$, there exist $\beta>0$ and $n_0$ such that every graph $G$ on $n\geq n_0$ vertices with $\delta(G)\geq(1-\beta)dn/(d+1)$ contains every $n$-vertex graph $H$ with $\Delta(H)\leq d$ and $\chi(H)\leq d$.
\end{corollary}

Kostochka and Yu proposed Ore-type versions of packing problems. For a graph $H$ with at least one edge let
$$
\sigma_2(H)=\max_{xy\in E(H)}\frac{d_H(x)+d_H(y)}{2},
$$
and let $\sigma_2(H)=0$ if $H$ has no edges. We have $\sigma_2(H)\leq\Delta(H)$, and $\sigma_2(H)$ can be almost as small as $\Delta(H)/2$, as for a star.

\begin{conjecture}[{Kostochka and Yu~\cite{KY07a}}]\label{conj:ky}
If $H$ and $F$ are graphs on $n$ vertices with
\[
(\sigma_2(H)+1)(\Delta(F)+1)\leq n+1,
\]
then $H$ and $F$ pack.
\end{conjecture}

Conjecture~\ref{conj:ky} implies Conjecture~\ref{conj:bec}. In~\cite{KY07b}, Kostochka and Yu proved an Ore-type analogue of the theorem of Sauer and Spencer, and in~\cite{KY12} the cases $\Delta(F)=2$ and $\sigma_2(H)=2$ of Conjecture~\ref{conj:ky}. For large $n$, Csaba and Nagy-Gy\"orgy~\cite{CNG19} proved a stronger form of it when $\sigma_2(H)=5/2$. For general $F$, Conjecture~\ref{conj:ky} was open for $\sigma_2(H)>5/2$. We prove it in \appA{} for bounded $\sigma_2(H)$ and sufficiently large $n$. We state the result for the complement $G$ of $F$.

\begin{theorem}\label{thm:ore}
For every real $s\geq 1$, there exists $n_0$ such that every graph $G$ on $n\geq n_0$ vertices with $\delta(G)\geq(sn-1)/(s+1)$ contains every $n$-vertex graph $H$ with $\sigma_2(H)\leq s$.
\end{theorem}

Theorem~\ref{thm:ore} implies Theorem~\ref{thm:bec}, and its proof follows that of Theorem~\ref{thm:bec}. The new difficulties are half-integer values of $s$ and the vertices of $H$ of degree larger than $\lfloor s\rfloor$. Corollary~\ref{cor:csaba} also holds with $\sigma_2(H)\leq d$ in place of $\Delta(H)\leq d$ (Corollary~\arxref{cor:csaba-ore}{A.3}). For half-integers $s$ the bound of Theorem~\ref{thm:ore} is not sharp for large $n$.

\parhead{The proofs.}
In Part~II, and in Part~I when $H$ has many flexible vertices, we place $H$ at random and balance this placement exactly in expectation.

For Theorem~\ref{thm:bec}, let $\Delta(H)\leq d$ as before. If $H$ has a linear number of flexible vertices, then we use the regularity lemma and a blow-up lemma. For this we need a homomorphism from $H$ to the reduced graph $R$ of a regular partition of $G$ under which all vertices of $R$ receive almost the same number of vertices of $H$. For bipartite $H$, Csaba~\cite{Csa07} maps one part of $H$ at random and distributes the other part evenly by Hall's theorem. This last step uses that the unmapped vertices form an independent set, so it does not extend directly to general $H$.

We therefore map the vertices of $H$ one at a time in a random order, apart from some vertices which we map first. Each vertex of $H$ in this order goes to a random vertex of $R$ adjacent to the images of its neighbors mapped before it. The choice is biased by a weight on each vertex of $R$. A fixed point argument yields weights such that all vertices of $R$ receive the same number of vertices of $H$ in expectation, provided that a condition of Hall type holds. Roughly, this condition says that, for every nonempty proper subset $T$ of $V(R)$, the expected number of vertices of $H$ which can go to a vertex of $T$ is more than $|T|n/|V(R)|$, whatever the weights. The flexible vertices give this condition because they have fewer than $d$ neighbors or two nonadjacent neighbors, which may share an image. This random homomorphism with these weights is the main new idea of Part~I.

If $H$ has few flexible vertices, then it is close to a $K_{d+1}$-factor. We then follow the extremal case of the proof of Gan, Han and Hu~\cite{GHH23} for $K_{d+1}$-factors. The new point is the choice of the vertices of $G$ which receive the flexible vertices, so that the rest of $G$ has a $K_{d+1}$-factor.

For Theorem~\ref{thm:main}, call an edge $xy$ of $H$ a conflict of a bijection $\pi$ if $\pi(x)\pi(y)$ is an edge of $F$. Sauer and Spencer~\cite{SS78} remove conflicts by swaps of two images, and Kaul, Kostochka and Yu~\cite{KKY08} also by rotations of three images. For a given $\pi$, consider the bipartite graph of the pairs $xu$ such that placing $x$ at $u$ creates no conflict when the other vertices are placed by $\pi$. For small $\eps$, a rotation needs an edge of this graph between two given sets of about $\eps n$ vertices. A random graph would have such an edge. But we know only the minimum degree of this graph, and the graph can change with every move as $\pi$ changes. We therefore first fix most vertices at random, in a bounded number of rounds as in the R\"odl nibble~\cite{Rod85}. After this, whatever the images of the remaining vertices, the fixed vertices alone decide whether a pair creates a conflict, apart from a small fraction of the pairs. For every such choice of images, the graph of the pairs that create no conflict has many edges between any two large sets. Rotations then place the rest.

In each round, we place the vertices which are not yet fixed by a new random bijection and fix some of those which lie in no conflict. If we fixed all of them, then vertices which lie in a conflict more often (such as vertices of large degree) would be fixed less often. The main new idea of Part~II is to fix them with probabilities such that every vertex which is not yet fixed becomes fixed with exactly the same probability. Every image which is not yet used also becomes the image of a fixed vertex with exactly the same probability. As in Part~I, the random placement is balanced exactly in expectation, now for the vertices of $H$ and of $F$ instead of the vertices of $R$. Then no bias builds up over the rounds. The probabilities come from a doubly stochastic matrix, whose row sums give the balance for the vertices of $H$ and whose column sums give the balance for the vertices of $F$. This matrix is zero at the pairs that would create a conflict with a fixed vertex. It is still close to a constant matrix in spectral norm (Lemma~\ref{lem:doubly-stochastic}).

The maximum degrees may be as small as the constant $d_0$, so the numbers of neighbors which are not yet fixed are not concentrated at single vertices. We bound these numbers only on average. For the edges between large sets, we use only that the matrix counting the conflicts with the fixed vertices stays close in spectral norm to a suitable matrix of rank one. As the vertices are not fixed independently, we estimate the fluctuations of its increment in each round by a matrix version of the Efron--Stein inequality due to Huang and Tropp~\cite{HT21}.

While we were preparing this manuscript, we learned that Lin and Yang~\cite{LY26} independently proved Theorem~\ref{thm:bec}, also using a random homomorphism balanced by a fixed point argument.

\parhead{Organization.}
Each part can be read on its own after this section. It starts with an outline of its proof (Sections~\ref{sec:outline-b} and~\ref{sec:outline-l}) and has its own notation apart from the notation below. In Section~\ref{sec:concl}, we discuss sharpness, the number of packings, the size of $d_0$ and what remains open. \appA{} proves Theorem~\ref{thm:ore}, and \appB{} proves two lemmas of Part~II.

\parhead{Notation.}
Throughout, we use $x,y,z$ for vertices of $H$ and $u,v,w$ for vertices of $F$ and of its complement $G$, and $X,Y,Z$ and $U,V,W$ for sets of them. We use standard notation for a graph $G$ and a vertex $v$ of $G$: $N_G(v)$ is the neighborhood of $v$ and $N_G[v]=N_G(v)\cup\{v\}$, $d_G(v)=|N_G(v)|$, $\delta(G)$ and $\Delta(G)$ are the minimum and the maximum degree of $G$, and $\alpha(G)$ is its independence number. For a set $S\subseteq V(G)$, we write $G[S]$ for the subgraph induced by $S$, $e_G(S)$ for the number of edges of $G[S]$, $G-S$ for $G[V(G)\setminus S]$, and
\[
d_G(v,S)=|N_G(v)\cap S|,\qquad N_G[S]=\bigcup_{v\in S}N_G[v].
\]

For disjoint nonempty sets $S,T\subseteq V(G)$, the density $d_G(S,T)$ is the number of edges between $S$ and $T$ divided by $|S||T|$. For $\eps>0$, the pair $(S,T)$ is \emph{$\eps$-regular} if
\[
|d_G(S',T')-d_G(S,T)|<\eps\qquad\text{for all $S'\subseteq S$ and $T'\subseteq T$ with $|S'|>\eps|S|$ and $|T'|>\eps|T|$.}
\]
We omit the subscript when the graph is clear. For a vertex $x$ of $H$, the ball $B^t(x)$ is the set of vertices of $H$ at distance at most $t$ from $x$.

A \emph{$K_t$-factor} of $G$ is a set of vertex-disjoint copies of $K_t$ in $G$ which together cover $V(G)$. A graph is \emph{$t$-degenerate} if each of its nonempty subgraphs has a vertex of degree at most $t$.

If we say that a claim holds when $0<a\ll b,c\ll d\leq 1$, we mean that there are functions $f$ and $g$ with values in $(0,1]$ such that the claim holds when $b,c\leq f(d)$ and $a\leq g(b,c,d)$. Longer hierarchies are read in the same way from right to left. We often treat large numbers as integers by omitting floors and ceilings when this does not affect the argument. All logarithms are natural.

\clearpage
\parttitle{Part I. Graphs of bounded maximum degree}

\section{Outline of Part~I}\label{sec:outline-b}

Let $d\geq 2$, and let $G$ and $H$ be $n$-vertex graphs with $\delta(G)\geq(dn-1)/(d+1)$ and $\Delta(H)\leq d$ (the cases $d\leq 1$ are well known). The proof that $G$ contains $H$ has two cases. If $H$ has a linear number of flexible vertices (Definition~\ref{def:flexible}), then we map $H$ to the reduced graph of a regular partition of $G$ by a random homomorphism. Its probabilities come from a fixed point argument, and this is the main new idea of Part~I. Under this homomorphism all vertices of the reduced graph receive almost the same number of vertices of $H$. By a blow-up lemma, this homomorphism yields an embedding of $H$ into $G$. Otherwise $H$ is close to a $K_{d+1}$-factor, and we follow the extremal case of the proof of Gan, Han and Hu~\cite{GHH23} for $K_{d+1}$-factors.

In both cases the difficulty is to balance the sizes. Let $G$ be a complete $(d+1)$-partite graph and let $H$ be a $K_{d+1}$-factor. Every copy of $K_{d+1}$ in $G$ has exactly one vertex in each part, so $G$ contains $H$ only if all parts have the same size. But if we move a single vertex from one part to another, then $\delta(G)$ is only just below our bound. However, if $H$ has a component $K_d$, then this component may avoid any one part. Such a component can therefore make up for a part which is too small. Its vertices are flexible. This is why $\delta(G)\geq(d/(d+1)-\varepsilon)n$ is enough when $H$ has at least $\mu n$ flexible vertices, for a fixed $\mu>0$ and some $\varepsilon>0$ (Theorem~\ref{thm:flex}). With fewer flexible vertices we need the exact bound (Lemma~\ref{lem:few}).

\parhead{A balanced homomorphism.}
Suppose that $H$ has at least $\mu n$ flexible vertices. The regularity lemma splits most of $V(G)$ into $k$ sets of equal size and yields a reduced graph $R$ on $[k]$, whose vertices we call clusters. The minimum degree of $R$ is at least $dk/(d+1)$ minus a small multiple of $k$, so any $d$ clusters have many common neighbors~\eqref{eq:common}. We look for a homomorphism from $H$ to $R$ under which every cluster receives $n/k$ vertices of $H$, up to an error much smaller than $n/k$. We call such a homomorphism \emph{balanced}. By a standard argument, a balanced homomorphism with some further properties yields an embedding of $H$ into $G$ (Proposition~\ref{prop:embed}). The further properties concern a small part of $H$, which we map in advance and ignore until the end of this case. As the homomorphism may map the edges of $H$ to any edges of $R$, we apply a blow-up lemma to all of $R$ at once. Its regularity constant must then not depend on the number of clusters. The blow-up lemma of Allen, B\"ottcher, H\`an, Kohayakawa and Person~\cite{ABHKP25} has this property. The blow-up lemma of Koml\'os, S\'ark\"ozy and Szemer\'edi~\cite{KSS97} does not.

If $R$ were complete $(d+1)$-partite with parts of equal size, then an equitable $(d+1)$-coloring of $H$ would give a balanced homomorphism, and such a coloring exists by the theorem of Hajnal and Szemer\'edi~\cite{HS70}. But we know only the minimum degree of $R$. For bipartite $H$, Csaba~\cite{Csa07} finds such a homomorphism as follows. He sends the vertices of one part of $H$ to clusters chosen independently at random and distributes the other part evenly by Hall's theorem. This is possible as the vertices of the other part are pairwise nonadjacent and do not restrict each other. A general graph $H$ has no such part.

We therefore map the vertices of $H$ one at a time, in a uniformly random order. Each vertex goes to a random cluster which is adjacent to the images of its neighbors mapped before it, and we say that such a cluster is available to the vertex. At most $d$ neighbors come before, so some cluster is available, and we obtain a homomorphism. In order to balance it, we give every cluster $i$ a weight $\lambda_i$, and a vertex picks an available cluster $i$ with probability proportional to $e^{\lambda_i}$ (Section~\ref{sec:process}).

We find the weights by a fixed point argument. Consider the map that raises the weight of every cluster which receives too few vertices in expectation and lowers the weight of every cluster which receives too many, with the weights kept in a bounded range. By Brouwer's fixed point theorem, it has a fixed point. If a fixed point does not balance the expected sizes, then some set $T$ of clusters has much larger weights than all other clusters and still receives at most $|T|n/k$ vertices in expectation (Lemma~\ref{lem:brouwer}). With such weights, however, a vertex goes to $T$ with probability close to $1$ whenever a cluster of $T$ is available to it. Hence it is enough that the number of vertices to which a cluster of $T$ is available has expectation more than $|T|n/k$. We need this for all weights, with a margin which does not depend on them. This is a condition of Hall type (assumption~\ref{L:hall} of Lemma~\ref{lem:process}).

\parhead{The margin.}
Every cluster has at most $b$ non-neighbors in $R$ including itself, where $b$ is about $k/(d+1)$. If $j$ neighbors of a vertex $x$ are mapped before $x$, then at most $jb$ clusters are not available to $x$, wherever these neighbors are mapped. Hence a cluster of $T$ is available to $x$ if $|T|>jb$, whatever the weights are. In a uniformly random order, $j$ is uniform on $\{0,1,\dots,d_H(x)\}$. For simplicity, let $T$ consist of $tb$ clusters for an integer $t\leq d$. For a vertex of degree $d$, we have $j<t$ with probability $t/(d+1)$. This is only about $|T|/k$ and gives no margin. For the vertices in components $K_{d+1}$, no better bound holds for every $R$. Indeed, if $R$ is complete $(d+1)$-partite and $T$ is the union of $t$ parts, then every homomorphism sends exactly $t$ vertices of each copy of $K_{d+1}$ to $T$.

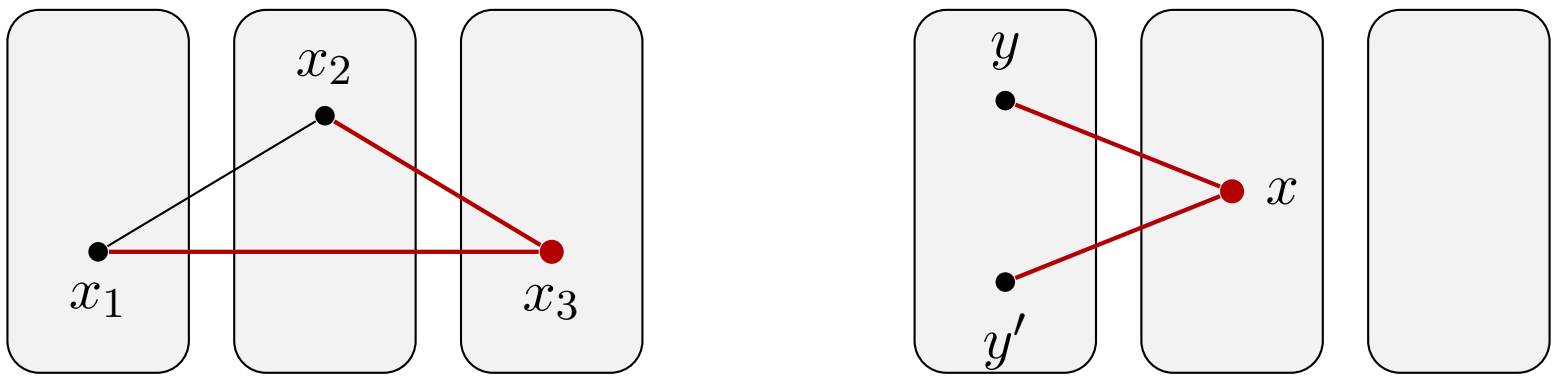
\begin{figure}[ht]
\centering
\begin{tikzpicture}
\begin{scope}
\draw[part] (0,0) rectangle (1.2,2.4);
\draw[part] (1.5,0) rectangle (2.7,2.4);
\draw[part] (3,0) rectangle (4.2,2.4);
\node[vtx,label=below:{$x_1$}] (x) at (0.6,0.8) {};
\node[vtx,label=above:{$x_2$}] (y) at (2.1,1.7) {};
\node[redvtx,label=below:{$x_3$}] (z) at (3.6,0.8) {};
\draw (x)--(y);
\draw[rededge] (x)--(z) (y)--(z);
\end{scope}
\begin{scope}[xshift=6cm]
\draw[part] (0,0) rectangle (1.2,2.4);
\draw[part] (1.5,0) rectangle (2.7,2.4);
\draw[part] (3,0) rectangle (4.2,2.4);
\node[vtx,label=above:{$y$}] (a) at (0.6,1.8) {};
\node[vtx,label=below:{$y'$}] (b) at (0.6,0.6) {};
\node[redvtx,label=right:{$x$}] (v) at (2.1,1.2) {};
\draw[rededge] (a)--(v) (b)--(v);
\end{scope}
\end{tikzpicture}
\caption{The case $d=2$, when $R$ is complete $3$-partite. Left: in a triangle $x_1x_2x_3$ of $H$ mapped in this order, $x_3$ has one part left. Right: a flexible vertex $x$ with nonadjacent neighbors $y$ and $y'$. We place $y$ and $y'$ in the same part, and $x$ has two parts left.}
\label{fig:excess}
\end{figure}

Flexible vertices give a margin (Figure~\ref{fig:excess}). For a flexible vertex $x$ of degree less than $d$, we have $j<t$ with probability at least $t/d$. A flexible vertex $x$ of degree $d$ has two nonadjacent neighbors $y$ and $y'$, and they can be mapped to the same cluster. We choose this cluster uniformly at random, before the random order starts. Together they rule out only the non-neighbors of their common image. Each cluster of $T$ is therefore ruled out with probability at most $b/k$, which is about $1/(d+1)$. At the same time, only $d-2$ neighbors of $x$ remain in the random order, so $j$ takes $d-1$ values in place of $d+1$. Thus a cluster of $T$ is available to $x$ with probability at least $t/d$, as for a vertex of degree $d-1$ (Claim~\ref{claim:hom-average}). For another neighbor of $y$ or $y'$ the probability is still at least about $t/(d+1)$, as the cluster of $y$ and $y'$ takes the place of one neighbor in the random order.

We choose a linear number of flexible vertices which are far apart in $H$. For each of them of degree $d$, we choose a pair $y,y'$ of nonadjacent neighbors. Then for every set $T$ with $1\leq|T|\leq db$, the expected number of vertices with an available cluster in $T$ exceeds $|T|n/k$ by at least a constant times $\mu n$, where the constant depends only on $d$. Both vertices of a chosen pair count if their common cluster lies in $T$, so each pair contributes $2|T|/k$ in expectation. If $|T|>db$, then every vertex in the random order has an available cluster in $T$. The two small parts of $H$ mapped in advance, described below, and the error in $b$ change this count by $O(\varepsilon n)$ only, and this is why the proof needs $\varepsilon$ much smaller than $\mu$.

\parhead{Concentration.}
The weights balance the sizes only in expectation. For the concentration, a bounded differences inequality is not enough, since a change of the random choices at one vertex $x$ can change the images of many later vertices. However, the change can reach a vertex only along a path $x,z_1,\dots,z_s$ of $H$ whose vertices $z_1,\dots,z_s$ are mapped in this order. Here we use that the weights are fixed in advance, so that the probabilities with which a vertex picks its cluster depend only on the images of its earlier neighbors. 
For each $s$ there are at most $d^s$ paths from $x$, and each of them has $z_1,\dots,z_s$ mapped in this order with probability $1/s!$. Each such path has an indicator of $L^2$-norm $1/\sqrt{s!}$, so by Minkowski's inequality the number of changed images has a bounded second moment, and the Efron--Stein inequality implies that the number of vertices in each cluster has variance $O(n)$ for fixed $d$ (Claim~\ref{claim:hom-variance}).

\parhead{The vertices mapped in advance.}
Besides the pairs $y,y'$, two small parts of $H$ are mapped before the random order starts (Section~\ref{sec:hom}). The first contains the buffer of vertices which the blow-up lemma needs in each cluster. The second covers the small exceptional set of vertices of $G$ outside the sets to which the blow-up lemma applies. Each vertex $v$ of the exceptional set must receive a vertex $x$ of $H$ whose neighbors go to clusters in which $v$ has many neighbors, and these clusters depend on $v$.

For these vertices $x$ we use flexible vertices once more. When we map a flexible vertex $x$ and then its neighbors at random, in a suitable order, each neighbor has to avoid at most $db$ clusters~\eqref{eq:hom-flexible}. The last neighbor of a vertex in a component $K_{d+1}$ may have to avoid up to $(d+1)b$ of them. In this way every cluster receives many such vertices $x$ for every $v$ (Lemma~\ref{lem:hosts}). Every cluster also receives slightly more vertices of $H$ than its set in $G$ can take. We choose these extra vertices among the vertices $x$ and send them to the exceptional set. This makes the sizes exact.

\parhead{Few flexible vertices.}
Suppose now that $H$ has at most $\mu n$ flexible vertices. They span a graph $H_0$, and the rest of $H$ consists of copies of $K_{d+1}$. We would like to embed $H_0$ onto some set $D$ and then find a $K_{d+1}$-factor of $G-D$. But the minimum degree of $G-D$ may be about $|D|/(d+1)$ below the threshold of the theorem of Hajnal and Szemer\'edi for this factor. Hence we have to choose $D$ according to the structure of $G$.

As Gan, Han and Hu do, we compare $G$ with the complete $(d+1)$-partite graph above. We take at most $d$ disjoint sets of $m=\lfloor(n+1)/(d+1)\rfloor$ vertices, as many as possible, such that each of them spans only a small number of edges. We adjust them slightly to sets $A_1,\dots,A_\ell$ and let $B$ be the set of the remaining vertices. The sets $A_i$ play the role of $\ell$ parts of the complete $(d+1)$-partite graph, and most copies of $K_{d+1}$ in our factor have one vertex in each $A_i$ and $d+1-\ell$ vertices in $B$.

By Lemma~\ref{lem:few-G}, the graph $G-D$ has a $K_{d+1}$-factor for every set $D$ which has suitable numbers of vertices in the sets $A_i$ and in $B$ and avoids a small set reserved in advance. As only these numbers matter, we can embed $H_0$ greedily onto such a set $D$. The vertices of $H_0$ which go to the sets $A_i$ form independent sets of $H_0$, at least as large as the classes of an equitable coloring of $H_0$ (Subsection~\ref{subsec:few-proof}). The choice of $D$ is the main difference from~\cite{GHH23}.

The exact minimum degree is needed twice in the proof of Lemma~\ref{lem:few-G}. It implies that every vertex has at most $m-1$ non-neighbors other than itself. First, a set $A_i$ may have too many vertices. In this case some copies of $K_{d+1}$ must have two vertices in $A_i$, and the minimum degree ensures that $A_i$ spans the edges that these copies need. Second, when $d+1-\ell=2$, the vertices of $B$ which are left at the end need a perfect matching. Such a matching exists unless these vertices span exactly two components, both of odd size. We avoid this by a suitable choice of the last vertex in $B$ of one copy of $K_{d+1}$. Both obstructions occur in graphs whose minimum degree is smaller by one (Subsection~\ref{subsec:concl-b}).

\parhead{Organization of Part~I.}
Section~\ref{sec:prelim-b} states the two cases of the proof, deduces Theorem~\ref{thm:bec} and Corollary~\ref{cor:csaba}, and reduces each case to statements proved later. For graphs $H$ with many flexible vertices, we construct the random homomorphism in Section~\ref{sec:process} and show how to balance it under the condition of Hall type. We verify this condition in Section~\ref{sec:hom} and use the balanced homomorphism to embed $H$ in Section~\ref{sec:flex}. Section~\ref{sec:few} proves Lemma~\ref{lem:few-G}, which we use for graphs $H$ with at most $\mu n$ flexible vertices. A reader interested first in the random homomorphism can stop after Section~\ref{sec:hom} and return later to the embedding in Section~\ref{sec:flex} and to our adaptation of the extremal argument of Gan, Han and Hu in Section~\ref{sec:few}.

\section{Proof of Theorem~\ref{thm:bec}}\label{sec:prelim-b}

We prove Theorem~\ref{thm:bec} in two cases, according to the number of flexible vertices of $H$. In the first case, $H$ has many flexible vertices.

\begin{theorem}\label{thm:flex}
Let $d\geq 2$ be an integer and let $\mu\in(0,1]$. There exist $\varepsilon>0$ and $n_0$ such that every graph $G$ on $n\geq n_0$ vertices with $\delta(G)\geq(d/(d+1)-\varepsilon)n$ contains every $n$-vertex graph $H$ with $\Delta(H)\leq d$ which has at least $\mu n$ flexible vertices.
\end{theorem}

In the second case, the graph $H$ has at most $\mu n$ flexible vertices and is close to a $K_{d+1}$-factor. We treat it in Subsection~\ref{subsec:few-proof} and Section~\ref{sec:few}. We state Lemma~\ref{lem:few} for $\sigma_2(H)\leq d+1/2$, since \appA{} uses it in this form. For Theorem~\ref{thm:bec}, the reader may assume $\Delta(H)\leq d$.

\begin{lemma}\label{lem:few}
Let $d\geq 2$ be an integer, and let $0<1/n\ll\mu\ll 1/d\leq 1$. Then every $n$-vertex graph $G$ with $\delta(G)\geq(dn-1)/(d+1)$ contains every $n$-vertex graph $H$ with $\sigma_2(H)\leq d+1/2$ which has at most $\mu n$ flexible vertices.
\end{lemma}

\begin{proof}[Proof of Theorem~\ref{thm:bec}]
For each integer $d$ with $2\leq d\leq K$, we choose $\mu$ as in Lemma~\ref{lem:few} and then $\varepsilon$ as in Theorem~\ref{thm:flex}. We take $n_0$ so large that both results apply with these constants for every such $d$, and that $\varepsilon n\geq 1$ for $n\geq n_0$. Now let $H$ and $F$ be as in Theorem~\ref{thm:bec}. Packing is symmetric, so we may assume that $d:=\Delta(H)\leq K$. Then the complement $G$ of $F$ satisfies $\delta(G)\geq(dn-1)/(d+1)$. The cases $d\leq 1$ are well known. If $d\geq 2$, then $\delta(G)\geq dn/(d+1)-1/(d+1)\geq(d/(d+1)-\varepsilon)n$. Therefore $G$ contains $H$ by Lemma~\ref{lem:few} if $H$ has at most $\mu n$ flexible vertices, and by Theorem~\ref{thm:flex} otherwise.
\end{proof}

\begin{proof}[Proof of Corollary~\ref{cor:csaba}]
Let $\varepsilon$ and $n_0$ be given by Theorem~\ref{thm:flex} applied with $d$ and $\mu=1$, and let $\beta=\varepsilon(d+1)/d$. Let $H$ be an $n$-vertex graph with $\Delta(H)\leq d$ and $\chi(H)\leq d$. Then no component of $H$ is isomorphic to $K_{d+1}$, and all $n$ vertices of $H$ are flexible. Every $n$-vertex graph $G$ with $\delta(G)\geq(1-\beta)dn/(d+1)=(d/(d+1)-\varepsilon)n$ contains $H$ by Theorem~\ref{thm:flex}.
\end{proof}

\subsection{Theorem~\ref{thm:flex} from a balanced homomorphism}\label{subsec:reduce}

Proposition~\ref{prop:embed} says that a homomorphism from $H$ to the reduced graph with suitable properties yields an embedding of $H$ into $G$. As the reduced graph depends on $G$, the hypothesis of the proposition is that there is such a homomorphism for every graph $R$ of large minimum degree. We call the vertices of the reduced graph clusters. \appA{} needs the proposition for $r\in\{d+1,d+3/2\}$ and for graphs $H$ with $\Delta(H)\leq 2d$, so we state it in this form. For Theorem~\ref{thm:flex}, we only need $r=d+1$ and $\Delta(H)\leq d$.

\begin{proposition}\label{prop:embed}
Let $d\geq 1$ be an integer and $r\in\{d+1,d+3/2\}$, and let $0<1/n\ll 1/M_0\ll 1/k_0\ll\vartheta\ll 1/d\leq 1$. Let $H$ be an $n$-vertex graph with $\Delta(H)\leq 2d$ such that for every integer $k$ with $k_0\leq k\leq M_0$ and every graph $R$ on $[k]$ with $\delta(R)\geq(1-1/r-\vartheta)k$, there are a spanning subgraph $R'$ of $R$ with $\Delta(R')\leq 5d(d+1)^2$, a homomorphism $\varphi:H\to R$, sets $\widetilde X_i\subseteq X_i:=\varphi^{-1}(i)$ for $i\in[k]$, and a set $P\subseteq V(H)$ with the following properties.
\begin{enumerate}[label=\upshape(H\arabic*)]
\item\label{embed:sizes} $\big||X_i|-n/k\big|\leq n/k^3$ for every $i\in[k]$.
\item\label{embed:buffer} $|\widetilde{X}_i|\geq \vartheta^3n/k$ for every $i\in[k]$. Moreover, if $x\in\widetilde{X}_i$ and $xy,yz\in E(H)$ with $y\in X_j$ and $z\in X_{j'}$, then $ij$ and $jj'$ are edges of $R'$.
\item\label{embed:hosts} For every $i\in[k]$ and every $\Gamma\subseteq[k]$ with $|\Gamma|\geq(1-1/r-\vartheta)k$, at least $\vartheta^3n/k$ vertices $x\in P\cap X_i$ satisfy $\varphi(N_H(x))\subseteq\Gamma$.
\item\label{embed:far} The vertices of $P$ are pairwise at distance at least $3$, and $P\cap\widetilde{X}_i=\emptyset$ for every $i\in[k]$.
\end{enumerate}
Then every $n$-vertex graph $G$ with $\delta(G)\geq(1-1/r-\vartheta/4)n$ contains $H$.
\end{proposition}

The sets $\widetilde X_i$ of~\ref{embed:buffer} form the buffer for Lemma~\ref{lem:ABHKP}, and the vertices of $P$ will cover the exceptional set.

Lemma~\ref{lem:hom} provides such a homomorphism.

\begin{lemma}\label{lem:hom}
Let $d\geq 2$ be an integer, write $r=d+1$, and let $0<1/n\ll 1/k\ll\vartheta\ll\mu,1/d\leq 1$. Let $R$ be a graph on $[k]$ with $\delta(R)\geq(1-1/r-\vartheta)k$, and let $H$ be an $n$-vertex graph with $\Delta(H)\leq d$ which has at least $\mu n$ flexible vertices.
Then there are a spanning subgraph $R'$ of $R$ with $\Delta(R')\leq 5d(d+1)^2$, a homomorphism $\varphi:H\to R$, sets $\widetilde{X}_i\subseteq X_i:=\varphi^{-1}(i)$ for $i\in[k]$, and a set $P\subseteq V(H)$ with properties~\ref{embed:sizes}--\ref{embed:far} of Proposition~\ref{prop:embed}.
\end{lemma}

\begin{proof}[Proof of Theorem~\ref{thm:flex}]
Let $d\geq 2$ and $\mu\in(0,1]$. We choose constants with $0<1/n\ll 1/M_0\ll 1/k_0\ll\vartheta\ll\mu,1/d\leq 1$ such that Proposition~\ref{prop:embed} applies with $r=d+1$, and we set $\varepsilon=\vartheta/4$. These constants depend only on $d$ and $\mu$, so we can use the same $k_0$, $M_0$ and lower bound on $n$ for every graph $H$. Let $H$ be an $n$-vertex graph with $\Delta(H)\leq d$ which has at least $\mu n$ flexible vertices. For every integer $k$ with $k_0\leq k\leq M_0$ we have $1/n\ll 1/k\ll\vartheta$, so the hypothesis of Proposition~\ref{prop:embed} holds by Lemma~\ref{lem:hom}. Hence every $n$-vertex graph $G$ with $\delta(G)\geq(d/(d+1)-\varepsilon)n$ contains $H$.
\end{proof}

We prove Lemma~\ref{lem:hom} in Sections~\ref{sec:process} and~\ref{sec:hom}, and Proposition~\ref{prop:embed} in Section~\ref{sec:flex}.

\subsection{Lemma~\ref{lem:few} from a partition of \texorpdfstring{$G$}{G}}\label{subsec:few-proof}

We follow the extremal case of the proof of Gan, Han and Hu~\cite[Sections~5 and~6]{GHH23}. They look for a $K_{d+1}$-factor of $G$. The main difference is that here $H$ also has up to $\mu n$ flexible vertices. As most of the proof is about $G$ alone, we state this part as Lemma~\ref{lem:few-G}.

\begin{lemma}\label{lem:few-G}
Let $d\geq 2$ be an integer, let $0<1/n\ll\mu\ll 1/d\leq 1$, and let $m=\lfloor(n+1)/(d+1)\rfloor$. Let $G$ be an $n$-vertex graph with $\delta(G)\geq(dn-1)/(d+1)$.

Then there are an integer $\ell\in\{0,\dots,d\}$, a partition $V(G)=A_1\cup\dots\cup A_\ell\cup B$ and a real $\omega\geq 2\mu$ such that, with $r'=d+1-\ell$, the following hold.
\begin{enumerate}[label=\upshape(G\arabic*)]
\item\label{G:extend-B} If $U\subseteq V(G)$ with $|U|\leq 2d$ and $|U\cap B|\leq r'-1$, then more than $\omega n$ vertices of $B$ are adjacent to all vertices of $U$.
\item\label{G:extend-A} If $i\leq\ell$ and $U\subseteq\bigcup_{j\neq i}A_j$ with $|U|\leq 2d$, then more than $\omega n$ vertices of $A_i$ are adjacent to all vertices of $U$.
\item\label{G:factor} Let $N$ and $f_1,\dots,f_\ell,f_B$ be nonnegative integers with
$$(d+1)N+f_1+\dots+f_\ell+f_B=n\qquad\text{and}\qquad f_1+\dots+f_\ell+f_B\leq\mu n,$$
\begin{equation}\label{eq:few-size}N+f_i\geq\min\{m,|A_i|\}\ \text{ for every }i\leq\ell,\quad\text{and}\quad N+f_B\geq\min\{m,|B|\}\ \text{ if }r'=1.\end{equation}
Then there is a set $W_0\subseteq V(G)$ with $|W_0|\leq\omega n/2$ such that $G-D$ has a $K_{d+1}$-factor for every vertex set $D\subseteq V(G)\setminus W_0$ with $|D\cap B|=f_B$ and $|D\cap A_i|=f_i$ for every $i\leq\ell$.
\end{enumerate}
\end{lemma}

As in the proof of Gan, Han and Hu, we start with disjoint sets of $m$ vertices, each spanning only a small number of edges. We adjust these sets slightly to obtain $A_1,\dots,A_\ell$, and $B$ is the set of the remaining vertices. In the factors that we construct for~\ref{G:factor}, most copies of $K_{d+1}$ have one vertex in each $A_i$ and $r'$ vertices in $B$. The size condition~\eqref{eq:few-size} says that $D$ and one vertex for each of the $N$ copies take at least $\min\{m,|A_i|\}$ vertices of $A_i$. The same holds for $B$ if $r'=1$. We prove Lemma~\ref{lem:few-G} in Section~\ref{sec:few}. Now we deduce Lemma~\ref{lem:few} from it.

\begin{proof}[Proof of Lemma~\ref{lem:few}]
Let $G$ be as in Lemma~\ref{lem:few}, let $\ell$, $A_1,\dots,A_\ell$, $B$ and $\omega$ be given by Lemma~\ref{lem:few-G}, and set $r'=d+1-\ell$. Let $H$ be an $n$-vertex graph with $\sigma_2(H)\leq d+1/2$ which has at most $\mu n$ flexible vertices. The ends of an edge of $H$ have degree sum at most $2d+1$, and so $\Delta(H)\leq 2d$. We show that $G$ contains $H$.

Let $H_0$ be the union of the components of $H$ which are not isomorphic to $K_{d+1}$, and let $f$ be the number of flexible vertices of $H$ (so $f=|V(H_0)|$). The plan is to split $V(H_0)$ into independent sets $J_1,\dots,J_\ell$ and a set $X$, to embed $J_i$ into $A_i$ and $X$ into $B$, and to find the components $K_{d+1}$ by~\ref{G:factor}. Let $N$ be the number of components of $H$ which are isomorphic to $K_{d+1}$, so that $n=(d+1)N+f$, and let $h=\lfloor(f+1)/(d+1)\rfloor$. Then
\begin{equation}\label{eq:few-m}
m=\Big\lfloor\frac{(d+1)N+f+1}{d+1}\Big\rfloor=N+h.
\end{equation}

\begin{claim}\label{claim:few-splitH}
There are disjoint independent sets $J_1,\dots,J_\ell\subseteq V(H_0)$ such that, with $X=V(H_0)\setminus(J_1\cup\dots\cup J_\ell)$, the graph $H_0[X]$ is $(r'-1)$-degenerate and~\eqref{eq:few-size} holds with $f_i=|J_i|$ for $i\leq\ell$ and $f_B=|X|$.
\end{claim}

\begin{proof}
As $\sigma_2(H_0)\leq\sigma_2(H)\leq d+1/2$, the theorem of Kierstead and Kostochka~\cite{KKore08} on equitable colorings provides a proper $(d+1)$-coloring of $H_0$ with color classes $C_1,\dots,C_{d+1}$ of sizes $\lfloor f/(d+1)\rfloor$ or $\lceil f/(d+1)\rceil$. If $\Delta(H_0)\leq d$, we can also use the theorem of Hajnal and Szemer\'edi~\cite{HS70} (see also~\cite{KK08}). If $d+1$ does not divide $f+1$, then $\lfloor f/(d+1)\rfloor=h$, so every class has size at least $h$. If $d+1$ divides $f+1$, then $f=(d+1)h-1$, so exactly one class has size $h-1$.

First let $r'\geq 2$. We may assume that $C_{d+1}$ is a smallest class. The classes $C_i$ with $i\leq\ell$ then have size at least $h$, as $\ell\leq d$. We start with $J_i=C_i$ for $i\leq\ell$. While some vertex of $H_0$ outside $J_1\cup\dots\cup J_\ell$ has no neighbor in some $J_i$, we move it to such a $J_i$. Clearly the sets $J_i$ are still independent after each move, and their sizes do not decrease. At the end, every vertex of $X$ has a neighbor in each of $J_1,\dots,J_\ell$, which implies that $\sigma_2(H_0[X])\leq d+1/2-\ell=r'-1/2$. Hence $H_0[X]$ is $(r'-1)$-degenerate. Indeed, in a nonempty subgraph of minimum degree at least $r'$, the ends of an edge would have degree sum at least $2r'$.

Now let $r'=1$, so $\ell=d$. We assign the classes to the $d+1$ sets $A_1,\dots,A_d,B$ bijectively so that a smallest class goes to a smallest set. If there is a class of size $h-1$, then $f=(d+1)h-1$, so $n=(d+1)(N+h)-1=(d+1)m-1$ by~\eqref{eq:few-m}, and a smallest of these sets has at most $m-1$ vertices, as they partition $V(G)$. Let $J_i$ and $X$ be the classes assigned to $A_i$ and $B$, respectively. As $X$ is a color class, $H_0[X]$ is $0$-degenerate.

It remains to check~\eqref{eq:few-size}. Let $(A,J)$ be a pair $(A_i,J_i)$ with $i\leq\ell$, or $(B,X)$ if $r'=1$. If $|J|\geq h$, then $N+|J|\geq N+h=m$ by~\eqref{eq:few-m}. Otherwise we have $r'=1$ and $|J|=h-1$, so $J$ is the smallest class and $A$ is a smallest set. Thus $|A|\leq m-1$ and $N+|J|=m-1\geq|A|$. This proves the claim.
\end{proof}

We fix $J_1,\dots,J_\ell$ and $X$ given by Claim~\ref{claim:few-splitH}, and we apply~\ref{G:factor} of Lemma~\ref{lem:few-G} with $N$, $f_i=|J_i|$ and $f_B=|X|$. Its assumptions hold by Claim~\ref{claim:few-splitH}, as $n=(d+1)N+f$ and $f\leq\mu n$. We obtain the set $W_0$. We embed $H_0$ so that $J_i$ is mapped into $A_i$ for every $i\leq\ell$ and $X$ is mapped into $B$, and so that no vertex of $W_0$ is used. At every moment, let $W$ be the union of $W_0$ and the set of the vertices already used. We always have $|W|\leq\omega n/2+\mu n\leq\omega n$, as $\omega\geq 2\mu$.

We first embed the sets $J_1,\dots,J_\ell$ in turn, one vertex at a time. Let $x\in J_i$ be the next vertex. As $J_i$ is independent, the images of the at most $2d$ embedded neighbors of $x$ lie in sets $A_j$ with $j\neq i$. We embed $x$ at a vertex of $A_i\setminus W$ which is adjacent to all these images. Such a vertex exists by~\ref{G:extend-A}. Then we embed the vertices of $X$ one at a time. Recall that $H_0[X]$ is $(r'-1)$-degenerate, so we can order the vertices of $X$ as $x_1,\dots,x_{|X|}$ so that every $x_j$ has at most $r'-1$ neighbors among $x_1,\dots,x_{j-1}$. The vertex $x_j$ has at most $2d$ embedded neighbors, and at most $r'-1$ of them have their images in $B$. By~\ref{G:extend-B}, we can embed $x_j$ at a vertex of $B\setminus W$ which is adjacent to all these images.

Let $D$ be the image of $H_0$. The graph $G-D$ has a $K_{d+1}$-factor by~\ref{G:factor}, and this factor consists of $N$ copies of $K_{d+1}$. We map the $N$ components of $H$ which are isomorphic to $K_{d+1}$ onto them, and $H_0$ as above. This yields the desired embedding of $H$ into $G$.
\end{proof}

\section{A random homomorphism}\label{sec:process}

Lemma~\ref{lem:process} says that, with suitable weights, the random homomorphism of Section~\ref{sec:outline-b} has an outcome in which every cluster receives almost $n/k$ vertices of $H$. Its main assumption is the condition~\ref{L:hall} of Hall type. We will use the lemma in Section~\ref{sec:hom} and in \appA{}. For Theorem~\ref{thm:bec}, we only need $r=d+1$ and $\Delta(H)\leq d$. In the lemma, the vertices of a set $Y$ are mapped in advance and the vertices of an independent set $I$ go to random clusters. The vertices of the remaining set $Z$ are mapped one at a time in a random order.

\begin{lemma}\label{lem:process}
Let $d\geq 1$ be an integer, let $r\in\{d+1,d+3/2\}$, and let $0<1/n\ll 1/k\ll\vartheta\ll 1/d\leq 1$. Let $R$ be a graph on $[k]$ with $\delta(R)\geq(1-1/r-\vartheta)k$, and let $b=(1/r+\vartheta)k$.

Let $H$ be an $n$-vertex graph with $\Delta(H)\leq 2d$ whose vertex set is the disjoint union of sets $Y$, $I$ and a nonempty set $Z$. Let $\varphi_0$ be a homomorphism from $H[Y]$ to $R$, and let $\mathcal{F}$ be a family of disjoint pairs of vertices of $I$.

For each $z\in Z$, let $\xi_z$ be a uniform random variable on $[0,1]$, and for each $y\in I$, let $\zeta_y$ be a uniform random element of $[k]$, with $\zeta_y=\zeta_{y'}$ for $\{y,y'\}\in\mathcal{F}$. Apart from this, all these variables are independent. Suppose that the following hold.

\begin{enumerate}[label=\upshape(Z\arabic*)]
\item\label{L:sizes} $|\varphi_0^{-1}(i)|\leq\vartheta|Z|/k$ for every $i\in[k]$.
\item\label{L:structure} Every vertex of $Z$ has degree at most $d$, the set $I$ is independent, and $N[I]$ and $Y$ are disjoint.
\item\label{L:hall} For $z\in Z$, let $j(z)$ be the number of neighbors $z'\in Z$ of $z$ with $\xi_{z'}<\xi_z$. For $z\in Z$ and $T\subseteq[k]$, let
$$T_z=T\cap\bigcap_{y\in N_H(z)\cap I}N_R(\zeta_y).$$
Let $D$ be the set of vertices of $Z$ with a neighbor in $Y$. For every $T\subseteq[k]$ with $1\leq|T|\leq db$, we have
$$\sum_{z\in Z\setminus D}\Pr\big[|T_z|>j(z)b\big]\geq\Big(\frac{|T|}{k}+3\vartheta\Big)|Z|.$$
\end{enumerate}
Then there is a homomorphism $\varphi:H\to R$ which extends $\varphi_0$ and satisfies $\big||\varphi^{-1}(i)|-n/k\big|\leq n/k^3$ for every $i\in[k]$, that is,~\ref{embed:sizes} of Proposition~\ref{prop:embed} with $X_i=\varphi^{-1}(i)$.
\end{lemma}

In~\ref{L:hall}, for $z\in Z\setminus D$, the set $T_z$ is what is left of $T$ for $z$ after $I$ is mapped, and $j(z)$ counts the other neighbors of $z$ mapped before $z$. If $|T_z|>j(z)b$, then some cluster of $T$ is available to $z$ (Claim~\ref{claim:hom-basic}~\ref{basic:T}). Thus, for $1\leq|T|\leq db$, \ref{L:hall} implies that the expected number of vertices of $Z$ to which a cluster of $T$ is available is at least $(|T|/k+3\vartheta)|Z|$. Here $3\vartheta|Z|$ is the margin of Section~\ref{sec:outline-b}, and we use it to obtain~\ref{embed:sizes}.

In Section~\ref{sec:hom}, $Y$ is the union of the $2$-balls around the buffer vertices in~\ref{embed:buffer} and the closed neighborhoods of the vertices in $P$ from~\ref{embed:hosts}. For each of the far-apart flexible vertices of degree $d$ chosen for~\ref{L:hall}, we put a pair of nonadjacent neighbors in $\mathcal{F}$, and $I$ is the union of these pairs.

We use the following simple fact several times. Let $d\geq 1$ be an integer, let $r\geq d+1$ and $0<\vartheta\leq 1/(2dr)$, and let $R$ be a graph on $[k]$ with $\delta(R)\geq(1-1/r-\vartheta)k$. Then
\begin{equation}\label{eq:common}
\text{any set of at most $d$ vertices of $R$ has at least $k/(2r)$ common neighbors.}
\end{equation}
Indeed, every vertex of $R$ has at most $(1/r+\vartheta)k$ non-neighbors, including itself, so any set of at most $d$ vertices has at least $k-d(1/r+\vartheta)k\geq(1/r-d\vartheta)k\geq k/(2r)$ common neighbors, as $r\geq d+1$ and $d\vartheta\leq 1/(2r)$.

Throughout this section, the objects of Lemma~\ref{lem:process} are fixed, and its assumptions hold. In particular, every cluster has at most $b$ non-neighbors in $R$, including itself, and~\eqref{eq:common} holds, as $\vartheta\ll 1/d$ and $r\geq d+1$.

\subsection{The random process}\label{subsec:hom-process}

We first describe how we choose $\varphi$. The process depends on a weight vector $\lambda\in\mathbb{R}^k$. Given $\lambda$, it produces a random homomorphism $\varphi$ from $H$ to $R$ which extends $\varphi_0$. It has three steps.

\parhead{Step 1: mapping $Y$ and $I$.} We let $\varphi=\varphi_0$ on $Y$ and $\varphi(y)=\zeta_y$ for $y\in I$.

\parhead{Step 2: ordering the remaining vertices.} With probability one, the values $\xi_z$ with $z\in Z$ are distinct, so we may assume this from now on. We order the vertices of $Z$ by increasing $\xi_z$.

\parhead{Step 3: choosing the images with exponential weights.} We map the vertices of $Z$ one at a time in this order. Each of them gets a random cluster adjacent to the images of its neighbors mapped so far. We use exponential weights, so that a cluster is rarely chosen when another available cluster has a much larger weight. For a nonempty set $A\subseteq[k]$ and for $\lambda\in\mathbb{R}^k$, let $q(A,\lambda)\in\mathbb{R}^k$ be the vector with
$$q(A,\lambda)_i=\frac{e^{\lambda_i}}{\sum_{j\in A}e^{\lambda_j}}\quad\text{for }i\in A\qquad\text{and}\qquad q(A,\lambda)_i=0\quad\text{for }i\notin A.$$
It is easy to see that $q(A,\lambda)$ is a probability vector which depends continuously on $\lambda$.

For $z\in Z$, we say that a vertex $z'\in N_H(z)$ is an \emph{earlier} neighbor of $z$ if $z'\in Y\cup I$, or $z'\in Z$ and $\xi_{z'}<\xi_z$. When we map $z$, all earlier neighbors of $z$ are already mapped, and the clusters available to $z$ are those of the set
$$A(z)=\bigcap_{z'\text{ an earlier neighbor of }z}N_R(\varphi(z')),$$
with $A(z)=[k]$ if $z$ has no earlier neighbor. Every $z\in Z$ has at most $d_H(z)\leq d$ earlier neighbors, and so $A(z)\neq\emptyset$ by~\eqref{eq:common}. We choose $\varphi(z)$ according to the probability vector $q(A(z),\lambda)$. This completes the description of the process.

For $z\in Z$, the \emph{history} before $z$ is mapped consists of all values $\xi_{z'}$ with $z'\in Z$ and $\zeta_y$ with $y\in I$, and the images of the vertices of $Z$ mapped before $z$. Given this history, the probability that $\varphi(z)=i$ is $q(A(z),\lambda)_i$.

\begin{claim}\label{claim:hom-basic}
For every $\lambda\in\mathbb{R}^k$ and every outcome of the process, the following hold.
\begin{enumerate}[label=\upshape(\alph*)]
\item\label{basic:hom} $\varphi$ is a homomorphism from $H$ to $R$ which extends $\varphi_0$.
\item\label{basic:T} For every $z\in Z\setminus D$ and every $T\subseteq[k]$, we have $|A(z)\cap T|\geq|T_z|-j(z)b$.
\end{enumerate}
\end{claim}

\begin{proof}
We first prove~\ref{basic:hom}. Let $zz'\in E(H)$. If $z,z'\in Y$, then $\varphi(z)\varphi(z')\in E(R)$, as $\varphi_0$ is a homomorphism from $H[Y]$ to $R$. Otherwise at least one end lies in $Z$, by~\ref{L:structure}. We may assume by symmetry that $z\in Z$, and that $z'\in Y\cup I$ or $\xi_{z'}<\xi_z$. Then $z'$ is an earlier neighbor of $z$, and so $\varphi(z)\in A(z)\subseteq N_R(\varphi(z'))$.

For~\ref{basic:T}, let $z\in Z\setminus D$ and $T\subseteq[k]$. As $z$ has no neighbor in $Y$, the earlier neighbors of $z$ in $Y\cup I$ are exactly the neighbors of $z$ in $I$. Thus $A(z)\cap T$ is obtained from $T_z$ by deleting the non-neighbors of the images of the other earlier neighbors of $z$. There are $j(z)$ such neighbors, and the image of each of them has at most $b$ non-neighbors. This proves the claim.
\end{proof}

The rest of the proof has two parts. In Subsection~\ref{subsec:hom-balance}, we choose $\lambda$ so that each cluster receives exactly $n/k$ vertices in expectation. In Subsection~\ref{subsec:hom-conc}, we show that the sizes $|\varphi^{-1}(i)|$ are concentrated. Then some outcome of the process satisfies~\ref{embed:sizes}. We take this outcome as $\varphi$.

\subsection{Choosing \texorpdfstring{$\lambda$}{lambda} to balance the expected sizes}\label{subsec:hom-balance}

The vertices of $Y$ are mapped by $\varphi_0$, and every vertex of $I$ goes to each cluster with probability $1/k$, for every $\lambda$. This means that each cluster must receive the rest of its expected $n/k$ vertices from $Z$. For $i\in[k]$, let $X_i=\varphi^{-1}(i)$. Let $f(\lambda)\in\mathbb{R}^k$ be the probability vector with entries $f(\lambda)_i=\E|X_i\cap Z|/|Z|$. For $i\in[k]$, let
$$p_i=\frac{n/k-|I|/k-|\varphi_0^{-1}(i)|}{|Z|}.$$
As $n-|I|=|Z|+|Y|$, we have
\begin{equation}\label{eq:hom-identity}
p_i=\frac{1}{k}+\frac{|Y|/k-|\varphi_0^{-1}(i)|}{|Z|}\qquad\text{and}\qquad\sum_{i\in[k]}p_i=1.
\end{equation}
By~\ref{L:sizes}, both $|\varphi_0^{-1}(i)|/|Z|$ and $|Y|/(k|Z|)$ are at most $\vartheta/k$. Hence
\begin{equation}\label{eq:hom-target}
\frac{1-\vartheta}{k}\leq p_i\leq\frac{1+\vartheta}{k}\qquad\text{for every }i\in[k].
\end{equation}

We want weights $\lambda$ with $f(\lambda)=p$. Then every cluster receives exactly $n/k$ vertices in expectation. We find such weights by a fixed point argument. The next lemma says that if large weights on a set $T$ give $T$ more than its share $\sum_{i\in T}p_i$, then some weights give every $i$ exactly its share $p_i$.

\begin{lemma}\label{lem:brouwer}
Let $p\in\mathbb{R}^k$ be a probability vector and $g_0>0$, and let $f:\mathbb{R}^k\to\mathbb{R}^k$ be a continuous map whose values are probability vectors, such that $\sum_{i\in T}f(\lambda)_i>\sum_{i\in T}p_i$ for all $\lambda\in\mathbb{R}^k$ and all sets $\emptyset\neq T\subsetneq[k]$ with $\min_{i\in T}\lambda_i-\max_{i\notin T}\lambda_i\geq g_0$. Then $f(\lambda^*)=p$ for some $\lambda^*\in\mathbb{R}^k$.
\end{lemma}

\begin{proof}
The map from $[0,kg_0]^k$ to itself with $i$-th coordinate $\min\{kg_0,\max\{0,\lambda_i+p_i-f(\lambda)_i\}\}$ is continuous. By Brouwer's fixed point theorem~\cite{Bro11}, it has a fixed point $\lambda^*$. If $f(\lambda^*)_i<p_i$, then $\lambda^*_i=kg_0$ by the fixed point equation, and if $f(\lambda^*)_i>p_i$, then $\lambda^*_i=0$. Suppose that $f(\lambda^*)\neq p$. As both are probability vectors, both cases occur, so $0$ and $kg_0$ are among the $k$ values $\lambda^*_i$, and some two consecutive values in the sorted order differ by at least $kg_0/(k-1)\geq g_0$. Let $T$ be the set of $i$ with $\lambda^*_i$ above this gap. Then $\emptyset\neq T\subsetneq[k]$, and $\lambda^*_i>0$ for $i\in T$, so $f(\lambda^*)_i\leq p_i$ for every $i\in T$. This contradicts the assumption on $f$.
\end{proof}

For $S\subseteq[k]$, we write $p(S)=\sum_{i\in S}p_i$ and $f(\lambda)(S)=\sum_{i\in S}f(\lambda)_i$. By Lemma~\ref{lem:brouwer}, it is enough to show that $f$ is continuous and that $f(\lambda)(T)>p(T)$ when the weights of the clusters of $T$ exceed the weights of the other clusters by a large gap.

Let $\lambda\in\mathbb{R}^k$ and $\emptyset\neq T\subsetneq[k]$, and let the gap be $g=\min_{i\in T}\lambda_i-\max_{i\notin T}\lambda_i$. Let $z\in Z$, and consider a history before $z$ is mapped such that $A(z)\cap T\neq\emptyset$. We claim that then $\varphi(z)\in T$ with probability at least $1-ke^{-g}$ given this history. Indeed, let $j\in A(z)\cap T$. Every cluster $i\in A(z)\setminus T$ has weight at most $\lambda_j-g$, so $q(A(z),\lambda)_i\leq e^{\lambda_i-\lambda_j}\leq e^{-g}$, and there are at most $k$ such clusters.
As $f(\lambda)(T)$ is the average of $\Pr[\varphi(z)\in T]$ over $z\in Z$, this yields
\begin{equation}\label{eq:hom-f-lower}
f(\lambda)(T)\geq\frac{1}{|Z|}\sum_{z\in Z}\Pr\big[A(z)\cap T\neq\emptyset\big]-ke^{-g}.
\end{equation}

\begin{claim}\label{claim:hom-margin}
For every $\lambda\in\mathbb{R}^k$ and every set $\emptyset\neq T\subsetneq[k]$, we have
$$\frac{1}{|Z|}\sum_{z\in Z}\Pr\big[A(z)\cap T\neq\emptyset\big]\geq p(T)+\frac{1}{2k}.$$
\end{claim}

\begin{proof}
Let $\alpha=|T|/k$. Then~\eqref{eq:hom-target} implies
\begin{equation}\label{eq:hom-p-bounds}
p(T)\leq(1+\vartheta)\alpha\qquad\text{and}\qquad p(T)=1-p([k]\setminus T)\leq 1-(1-\vartheta)(1-\alpha).
\end{equation}
First suppose that $|T|>db$. Every $z\in Z$ has at most $d$ earlier neighbors, and the image of each has at most $b$ non-neighbors. Hence $|T\setminus A(z)|\leq db<|T|$, so $A(z)\cap T\neq\emptyset$ for every $z\in Z$, and the average in the claim is $1$. This is at least $p(T)+1/(2k)$, as $1-p(T)\geq(1-\vartheta)(1-\alpha)\geq 1/(2k)$ by~\eqref{eq:hom-p-bounds} and $|T|\leq k-1$.

Now suppose that $|T|\leq db$. For $z\in Z\setminus D$, the event $|T_z|>j(z)b$ implies $A(z)\cap T\neq\emptyset$ by Claim~\ref{claim:hom-basic}~\ref{basic:T}. Together with~\ref{L:hall}, this shows that the average in the claim is at least $\alpha+3\vartheta$. Finally, $p(T)+1/(2k)\leq\alpha+3\vartheta$ by~\eqref{eq:hom-p-bounds} and $1/k\ll\vartheta$. This proves the claim.
\end{proof}

\begin{claim}\label{claim:hom-balance}
There is $\lambda^*\in\mathbb{R}^k$ such that, for $\lambda=\lambda^*$, we have $\E|X_i|=n/k$ for every $i\in[k]$.
\end{claim}

\begin{proof}
Let us first check that $f$ is continuous. Summing over the finitely many orders of $Z$, the finitely many values of the variables $\zeta_y$ with $y\in I$ and the assignments of clusters to $Z$, we can write $f(\lambda)_i$ as a sum of products of entries $q(A(z),\lambda)_{\varphi(z)}$ with coefficients which do not depend on $\lambda$. These entries depend continuously on $\lambda$, and so $f$ is continuous.

Moreover, $p$ is a probability vector by~\eqref{eq:hom-identity} and~\eqref{eq:hom-target}. Claim~\ref{claim:hom-margin} and~\eqref{eq:hom-f-lower} imply that $f(\lambda)(T)\geq p(T)+1/(2k)-ke^{-g}$ for all $\lambda$ and $T$. This lower bound is larger than $p(T)$ if $g\geq k$, as $2k^2<e^k$. Thus, by Lemma~\ref{lem:brouwer} with $g_0=k$, there is $\lambda^*\in\mathbb{R}^k$ with $f(\lambda^*)=p$. For $\lambda=\lambda^*$, we obtain
$$\E|X_i|=|\varphi_0^{-1}(i)|+\frac{|I|}{k}+|Z|f(\lambda^*)_i=|\varphi_0^{-1}(i)|+\frac{|I|}{k}+|Z|p_i=\frac{n}{k}.$$
This proves the claim.
\end{proof}

\subsection{Concentration}\label{subsec:hom-conc}

We bound the variances of the sizes $|X_i|$ by the Efron--Stein inequality~\cite{ES81,Ste86} (see also~\cite{BLM13}), and we first write the process as a function of independent variables. For every $z\in Z$, let $\omega_z$ be a uniform random variable on $[0,1]$. The variables $\omega_z$ are independent of each other and of the variables $\xi_z$ and $\zeta_y$ of Lemma~\ref{lem:process}. We may assume that all the variables $\omega_z$ are positive, as this holds with probability one. We write $\boldsymbol{\zeta}$ for the family of the random variables $\zeta_y$ for $y\in I$ and the pairs $(\xi_z,\omega_z)$ for $z\in Z$. When we map $z\in Z$ in Step~3, we let $\varphi(z)$ be the least $j\in[k]$ with
$$\sum_{i\leq j}q(A(z),\lambda)_i\geq\omega_z.$$
Note that $\varphi(z)\in A(z)$, as $\omega_z>0$ and $q(A(z),\lambda)$ vanishes outside $A(z)$. This choice has the distribution of Step~3, since $\omega_z$ is independent of the history before $z$ is mapped. Thus $\varphi$ is a function of $\boldsymbol{\zeta}$ and $\lambda$.

\begin{claim}\label{claim:hom-variance}
Let $\lambda\in\mathbb{R}^k$ and $i\in[k]$. Then $\Var|X_i|=O_d(n)$.
\end{claim}

\begin{proof}
For $x\in I\cup Z$, let $\Lambda_x$ be the set of vertices $z'$ for which there is a path $x=z_0,z_1,\dots,z_\ell=z'$ in $H$ with $\ell\geq 0$ such that $z_1,\dots,z_\ell\in Z$ and $\xi_{z_1}<\dots<\xi_{z_\ell}$. Note that $\Lambda_x$ does not depend on the variable of $x$, as $x\notin\{z_1,\dots,z_\ell\}$.

The variables of $\boldsymbol{\zeta}$ are indexed by $Z$, by the pairs of $\mathcal{F}$ and by the other vertices of $I$. Let $c$ be $\{x\}$ for some $x\in Z$, a pair of $\mathcal{F}$, or $\{y\}$ for a vertex $y\in I$ in no pair of $\mathcal{F}$, and let $\Lambda_c=\bigcup_{x\in c}\Lambda_x$. Let $\boldsymbol{\zeta}$ and $\boldsymbol{\zeta}'$ be two outcomes which differ only in the variable of $c$. We first show that
\begin{equation}\label{eq:hom-same}
\varphi_{\boldsymbol{\zeta}}(z)=\varphi_{\boldsymbol{\zeta}'}(z)\quad\text{for every }z\in(I\cup Z)\setminus\Lambda_c.
\end{equation}
If $z\in I\setminus\Lambda_c$, then $z\notin c$, and so $\varphi(z)=\zeta_z$ is the same for both outcomes. The orders for $\boldsymbol{\zeta}$ and $\boldsymbol{\zeta}'$ agree on $Z\setminus\Lambda_c$, as $c\subseteq\Lambda_c$. We prove~\eqref{eq:hom-same} for the vertices of $Z\setminus\Lambda_c$ one by one in this order.

Let $z\in Z\setminus\Lambda_c$, and suppose that~\eqref{eq:hom-same} holds for the vertices of $Z\setminus\Lambda_c$ before $z$. Clearly $z\notin c$, and $z$ is not adjacent to a vertex of $c$, since otherwise $z\in\Lambda_c$. Hence $z$ has the same earlier neighbors for $\boldsymbol{\zeta}$ and $\boldsymbol{\zeta}'$.

None of the earlier neighbors of $z$ lies in $\Lambda_c$. Indeed, suppose that an earlier neighbor $z'$ of $z$ lies in $\Lambda_x$ for some $x\in c$. As $z$ has no neighbor in $c$, we have $z'\neq x$, so $z'\in Z$ and $\xi_{z'}<\xi_z$. A path $x=z_0,z_1,\dots,z_\ell=z'$ as in the definition of $\Lambda_x$ extends to $z$, as $z\notin c$ and $\xi_{z_1}<\dots<\xi_{z_\ell}=\xi_{z'}<\xi_z$. Hence $z\in\Lambda_c$, contrary to the choice of $z$. Thus every earlier neighbor of $z$ lies in $Y$, in $I\setminus\Lambda_c$ or in $Z\setminus\Lambda_c$ before $z$, and its image is the same for both outcomes. Recall that $\varphi(z)$ is determined by $\lambda$, $\omega_z$ and the images of the earlier neighbors of $z$. As $z\notin c$, the variable $\omega_z$ is also the same. Hence $\varphi(z)$ is the same.

Now we estimate $\E|\Lambda_x|^2$. For $\ell\geq 1$, let $\mathcal{Q}_\ell$ be the set of paths $x=z_0,z_1,\dots,z_\ell$ in $H$ with $z_1,\dots,z_\ell\in Z$, and for $Q\in\mathcal{Q}_\ell$ let $\one_Q$ be the indicator of the event $\xi_{z_1}<\dots<\xi_{z_\ell}$. The vertex $x$ has at most $2d$ neighbors, and each vertex of $Z$ has at most $d$ neighbors. Hence $|\mathcal{Q}_\ell|\leq 2d\cdot d^{\ell-1}=2d^\ell$. The variables $\xi_{z_1},\dots,\xi_{z_\ell}$ are independent and uniform, so $\E\one_Q=1/\ell!$. Every vertex of $\Lambda_x$ other than $x$ is the last vertex of a path $Q$ with $\one_Q=1$. Thus
$$|\Lambda_x|\leq 1+\sum_{\ell\geq 1}\sum_{Q\in\mathcal{Q}_\ell}\one_Q.$$
As $(\E\one_Q^2)^{1/2}=(\E\one_Q)^{1/2}=1/\sqrt{\ell!}$, Minkowski's inequality implies
$$\big(\E|\Lambda_x|^2\big)^{1/2}\leq 1+\sum_{\ell\geq 1}\frac{|\mathcal{Q}_\ell|}{\sqrt{\ell!}}\leq 1+\sum_{\ell\geq 1}\frac{2d^\ell}{\sqrt{\ell!}}=O_d(1).$$

Finally, let $\boldsymbol{\zeta}^{(c)}$ be obtained from $\boldsymbol{\zeta}$ by replacing the variable of $c$ with an independent copy. By~\eqref{eq:hom-same}, $\varphi_{\boldsymbol{\zeta}}$ and $\varphi_{\boldsymbol{\zeta}^{(c)}}$ differ only on $\Lambda_c$, so $|X_i|$ changes by at most $|\Lambda_c|$. As $|\Lambda_c|\leq\sum_{x\in c}|\Lambda_x|$ and $|c|\leq 2$, the square of this change has expectation at most $\E|\Lambda_c|^2\leq 2\sum_{x\in c}\E|\Lambda_x|^2=O_d(1)$. There are at most $n$ variables, so the Efron--Stein inequality yields the claim.
\end{proof}

\subsection{Completing the proof of Lemma~\ref{lem:process}}\label{subsec:process-proof}

Let $\lambda^*$ be the weight vector given by Claim~\ref{claim:hom-balance}, and let $\varphi$ be the random homomorphism of Subsection~\ref{subsec:hom-process} with $\lambda=\lambda^*$. Claim~\ref{claim:hom-basic}~\ref{basic:hom} shows that, in every outcome, $\varphi$ is a homomorphism from $H$ to $R$ which extends $\varphi_0$. By Claims~\ref{claim:hom-balance} and~\ref{claim:hom-variance} and Chebyshev's inequality, each $|X_i|$ deviates from $n/k$ by more than $n/k^3$ with probability $O_d(k^6/n)$. A union bound over $i\in[k]$ shows that some $|X_i|$ deviates from $n/k$ by more than $n/k^3$ with probability $O_d(k^7/n)<1$, as $1/n\ll 1/k,1/d$. Therefore some outcome satisfies~\ref{embed:sizes}. This completes the proof of Lemma~\ref{lem:process}.
\qed

\section{Flexible vertices give a balanced homomorphism}\label{sec:hom}

In this section, we prove Lemma~\ref{lem:hom} with the random process of Section~\ref{sec:process}, as outlined in Section~\ref{sec:outline-b}.

We need the following two lemmas. We state Lemma~\ref{lem:hosts} in the form used in \appA{}. In this section, we apply it only with $r=d+1$, $\Delta(H)\leq d$ and $I=\emptyset$.

\begin{lemma}\label{lem:cliques}
Let $d\geq 1$ be an integer, and let $R$ be a graph on $k$ vertices in which any set of at most $d$ vertices has more than $k/(4(d+1))$ common neighbors. Then there are cliques $Q(i)$ of $R$ with $d+1$ vertices and $i\in Q(i)$, one for each vertex $i$, such that every vertex lies in $Q(i')$ for at most $5(d+1)^2$ vertices $i'$.
\end{lemma}

\begin{proof}
We choose the sets $Q(i)$ one vertex $i$ at a time. At most $k$ sets of size $d+1$ are chosen, so at most $k/(4(d+1))$ vertices lie in at least $4(d+1)^2$ of the sets chosen so far. For the next vertex $i$, we choose vertices $j_1,\dots,j_d$ one by one such that each $j_t$ lies in fewer than $4(d+1)^2$ of the sets chosen so far and is adjacent in $R$ to each of $i,j_1,\dots,j_{t-1}$. This is possible by the assumption on common neighbors. Let $Q(i)=\{i,j_1,\dots,j_d\}$. A vertex $j$ enters a set $Q(i')$ with $i'\neq j$ only while $j$ lies in fewer than $4(d+1)^2$ of the sets chosen so far. Thus $j$ lies in at most $4(d+1)^2+1\leq 5(d+1)^2$ of the sets.
\end{proof}

\begin{lemma}\label{lem:hosts}
Let $d\geq 1$ be an integer and $r\in\{d+1,d+3/2\}$ with $r\geq 5/2$, and let $0<1/n\ll 1/k\ll\vartheta\ll 1/d\leq 1$. Let $R$ be a graph on $[k]$ with $\delta(R)\geq(1-1/r-\vartheta)k$. Let $H$ be an $n$-vertex graph with $\Delta(H)\leq 2d$, and let $I\subseteq V(H)$ be independent. Let $P\subseteq V(H)\setminus I$ be a set of $\vartheta^2n$ vertices which are pairwise at distance at least $6$. Suppose that every $x\in P$ has degree at most $d$, and that its neighbors outside $I$ have an order $z_1,\dots,z_\ell$ such that for every $t\in[\ell]$,
$$d_H\big(z_t,I\cup\{x,z_1,\dots,z_{t-1}\}\big)\leq\lceil r\rceil-2.$$
For $x\in P$, let $Y_x=N_H[x]\cup(I\cap B^2(x))$. Then there is a homomorphism $\varphi_P$ from $H[\bigcup_{x\in P}Y_x]$ to $R$ with $|\varphi_P^{-1}(i)|\leq\vartheta n/(10k)$ for every $i\in[k]$, which satisfies~\ref{embed:hosts} with $\varphi_P$ in place of $\varphi$.
\end{lemma}

\begin{proof}
We map the sets $Y_x$ independently at random. For $x\in P$, we map each vertex of $I\cap Y_x$ to a uniformly random cluster, independently. Then we map $x,z_1,\dots,z_\ell$ in this order (see Figure~\ref{fig:hosts}), each to a uniformly random cluster of the set $A$ of common neighbors of the images of its neighbors mapped so far. Each of these vertices has at most $d$ such neighbors, as $d_H(x)\leq d$ and $\lceil r\rceil-2\leq d$, so $|A|\geq k/(2r)$ by~\eqref{eq:common}. We obtain a homomorphism, as $I$ is independent and there is no edge between two sets $Y_x$. Every vertex of $Y_x$ goes to a given cluster with probability at most $2r/k$, and $|Y_x|\leq|B^2(x)|\leq 8d^2$, as $d_H(x)\leq d$ and $\Delta(H)\leq 2d$. Hence, as $\vartheta\ll 1/d$, we have
\[
\E|\varphi_P^{-1}(i)|\leq|P|\cdot 8d^2\cdot 2r/k\leq 16rd^2\vartheta^2n/k\leq\vartheta n/(20k)\qquad\text{for every }i\in[k].
\]

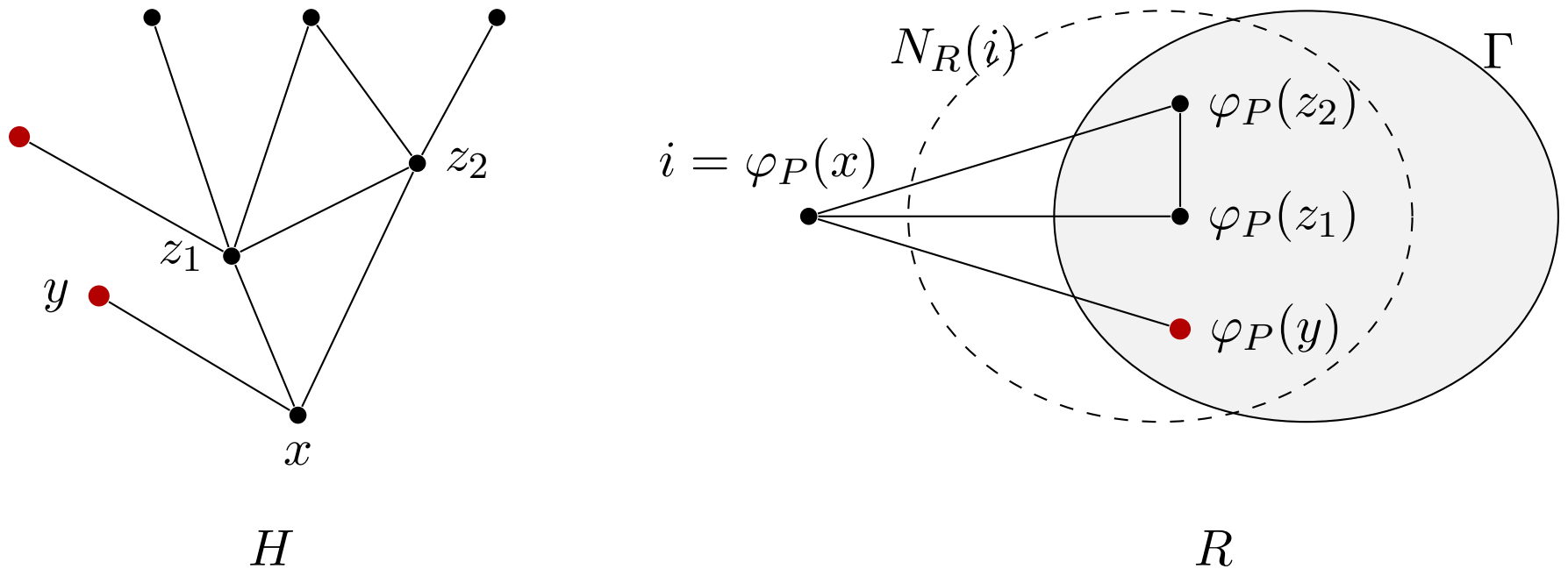
\begin{figure}[b]
\centering
\begin{tikzpicture}[scale=1]
\begin{scope}
\node[vtx,label=below:{$x$}] (x) at (0,0) {};
\node[redvtx,label=left:{$y$}] (y) at (-1.5,0.9) {};
\node[vtx,label=left:{$z_1$}] (z1) at (-0.5,1.2) {};
\node[vtx,label=right:{$z_2$}] (z2) at (0.9,1.9) {};
\node[vtx] (w1) at (-1.1,3.0) {};
\node[vtx] (w2) at (0.1,3.0) {};
\node[vtx] (w3) at (1.5,3.0) {};
\node[redvtx] (y2) at (-2.1,2.1) {};
\draw (x)--(y) (x)--(z1) (x)--(z2) (z1)--(z2) (z1)--(y2) (z1)--(w1) (z1)--(w2) (z2)--(w2) (z2)--(w3);
\node at (-0.2,-1.0) {$H$};
\end{scope}
\begin{scope}[xshift=6.6cm,yshift=1.3cm]
\draw[part] (1.0,0.2) ellipse (1.9cm and 1.55cm);
\node at (2.45,1.45) {$\Gamma$};
\draw[dashed] (-0.1,0.2) ellipse (1.9cm and 1.55cm);
\node at (-1.65,1.45) {$N_R(i)$};
\node[vtx,label={[xshift=-3mm]above:{$i=\varphi_P(x)$}}] (i) at (-2.75,0.2) {};
\node[redvtx,label=right:{$\varphi_P(y)$}] (Zy) at (0.05,-0.65) {};
\node[vtx,label=right:{$\varphi_P(z_1)$}] (fz1) at (0.05,0.2) {};
\node[vtx,label=right:{$\varphi_P(z_2)$}] (fz2) at (0.05,1.05) {};
\draw (i)--(Zy) (i)--(fz1) (i)--(fz2) (fz1)--(fz2);
\node at (0.3,-2.3) {$R$};
\end{scope}
\end{tikzpicture}
\caption{A vertex $x\in P$ with $\varphi_P(x)=i$ and $\varphi_P(N_H(x))\subseteq\Gamma$. We map the vertices of $I$ first, and then $x$, $z_1$ and $z_2$ in this order. The vertices of $I$ are red.}
\label{fig:hosts}
\end{figure}

Now fix $i\in[k]$ and $\Gamma\subseteq[k]$ with $|\Gamma|\geq(1-1/r-\vartheta)k$ as in~\ref{embed:hosts}, and let $x\in P$. We bound the probability that $\varphi_P(x)=i$ and $\varphi_P(N_H(x))\subseteq\Gamma$. Every cluster has at most $b=(1/r+\vartheta)k$ non-neighbors, and $|[k]\setminus\Gamma|\leq b$. Also $k-(\lceil r\rceil-1)b\geq k/(4r)$, as $\lceil r\rceil-1\leq r-1/2$ and $\vartheta\ll 1/d$. As $\lceil r\rceil\geq 3$, each neighbor of $x$ in $I$ goes to $N_R(i)\cap\Gamma$ with probability at least $1/(4r)$. If every neighbor of $x$ in $I$ goes to $N_R(i)\cap\Gamma$, then $x$ goes to $i$ with probability at least $1/k$. After $x$, each $z_t$ goes to $\Gamma$ with probability at least $|A\cap\Gamma|/|A|\geq 1/(4r)$, as $|A\cap\Gamma|\geq k-(\lceil r\rceil-1)b$. As $x$ has at most $d$ neighbors, these two conditions hold together with probability at least $(4r)^{-d}/k$.

The number of vertices $x\in P$ with $\varphi_P(x)=i$ and $\varphi_P(N_H(x))\subseteq\Gamma$ is a sum of independent indicators with expectation at least $|P|\cdot(4r)^{-d}/k=(4r)^{-d}\vartheta^2n/k\geq 2\vartheta^3n/k$. Also $|\varphi_P^{-1}(i)|$ is a sum of $|P|$ independent variables in $[0,8d^2]$. By Chebyshev's inequality and a union bound over at most $2k2^k$ events, some outcome has the required properties, as $1/n\ll 1/k,\vartheta$.
\end{proof}

\begin{proof}[Proof of Lemma~\ref{lem:hom}]
We first choose some cliques of $R$ and build $\varphi_0$ on the $2$-balls around some far-apart vertices, the centers, and on the closed neighborhoods of a set $P$ of flexible vertices. Then we choose the sets $I$ and $Z$ of Lemma~\ref{lem:process}, check~\ref{L:hall} in Claim~\ref{claim:hom-average}, and apply the lemma.

Let $d$, $r$, $\mu$, $\vartheta$, $k$, $n$, $R$ and $H$ be as in Lemma~\ref{lem:hom}, so that
\begin{equation}\label{eq:hom-consts}
0<1/n\ll 1/k\ll\vartheta\ll\mu,1/d\leq 1.
\end{equation}
Let $M=2(2d)^7$. Note that every ball $B^s(x)$ of $H$ with $s\leq 7$ has at most $M$ vertices, as $\Delta(H)\leq d\leq 2d$.

Any set of at most $d$ clusters has at least $k/(2r)>k/(4(d+1))$ common neighbors by~\eqref{eq:common}. Hence Lemma~\ref{lem:cliques} provides cliques $Q(i)$ of $R$ with $d+1$ clusters and $i\in Q(i)$, one for each $i\in[k]$. Let $R'$ be the spanning subgraph of $R$ whose edges are the edges of the cliques $Q(i)$ with $i\in[k]$. Every cluster lies in at most $5(d+1)^2$ of these cliques and has $d$ neighbors in each, so $\Delta(R')\leq 5d(d+1)^2$.

\parhead{Centers and the buffer.} Let $N=\vartheta^2n$. We greedily choose vertices $c_1,\dots,c_N$ of $H$ pairwise at distance at least $8$. These vertices are the \emph{centers}. Every chosen vertex $x$ forbids only the vertices of $B^7(x)$, and $|B^7(x)|\leq M$. By~\eqref{eq:hom-consts}, at most
\begin{equation}\label{eq:hom-near}
MN=M\vartheta^2n\leq\frac{\vartheta n}{100}
\end{equation}
vertices are at distance at most $7$ from some center. In particular, such a choice is possible, as fewer than $n$ vertices are forbidden. We choose clusters $j_1,\dots,j_N$ such that every cluster equals $j_t$ for $N/k$ indices $t$. For $i\in[k]$, let $\widetilde{X}_i=\{c_t:t\in[N],\ j_t=i\}$. Then $|\widetilde{X}_i|=N/k\geq\vartheta^3n/k$.

For $t\in[N]$, let $Y_t=B^2(c_t)$. Each $Y_t$ has at most $M$ vertices. As the centers are pairwise at distance at least $8$, the sets $Y_t$ are disjoint and there is no edge between two of them. Since $\Delta(H)\leq d$, the graph $H[Y_t]$ has a proper coloring with $d+1$ colors. We identify the colors with the clusters of $Q(j_t)$, and after permuting them we obtain a proper coloring $\chi_t:Y_t\to Q(j_t)$ of $H[Y_t]$ with $\chi_t(c_t)=j_t$. Clearly $\chi_t$ is a homomorphism from $H[Y_t]$ to $R'$.

A cluster $i$ lies in $\chi_t(Y_t)$ only if $i\in Q(j_t)$. Recall that $i$ lies in $Q(j)$ for at most $5(d+1)^2$ clusters $j$, and that every $j$ equals $j_t$ for $N/k$ indices $t$. As $|Y_t|\leq M$, we have
\begin{equation}\label{eq:hom-phi0}
\sum_{t\in[N]}|\chi_t^{-1}(i)|\leq 5(d+1)^2M\vartheta^2\frac{n}{k}\leq\frac{\vartheta n}{10k}.
\end{equation}

\parhead{Flexible vertices.} Next we choose two sets $S$ and $P$ of far-apart flexible vertices. The vertices of $S$ give the margin in~\ref{L:hall}, and $P$ supplies candidates for covering the exceptional set, as required in~\ref{embed:hosts}. By~\eqref{eq:hom-near}, at most $\vartheta n/100\leq\mu n/2$ vertices are at distance at most $5$ from some center. As $H$ has at least $\mu n$ flexible vertices, at least $\mu n/2$ flexible vertices are at distance at least $6$ from every center. Let $S'$ be a maximal set of such vertices pairwise at distance at least $6$. Every vertex $x$ of $S'$ forbids at most $M$ such vertices, and so $|S'|\geq\mu n/(2M)$. By~\eqref{eq:hom-consts}, we can choose two disjoint sets $S,P\subseteq S'$ with $|S|=\mu n/(8M)$ and $|P|=N$.

We use the following property of flexible vertices.
\begin{equation}\label{eq:hom-flexible}
\begin{gathered}
\text{If $x$ is flexible and $d_H(z)\leq d$ for every $z\in N_H[x]$,}\\
\text{then $H[N_H(x)]$ is $(d-2)$-degenerate.}
\end{gathered}
\end{equation}
Indeed, a subgraph of $H[N_H(x)]$ with minimum degree at least $d-1$ would have exactly $d$ vertices and be complete. Then $N_H[x]$ would span a component isomorphic to $K_{d+1}$, a contradiction.

For each $x\in P$, the graph $H[N_H(x)]$ is $(d-2)$-degenerate by~\eqref{eq:hom-flexible}, and we order $N_H(x)$ so that each vertex has at most $d-2$ neighbors before it. Then each vertex of $N_H(x)$ has at most $d-1=\lceil r\rceil-2$ neighbors among $x$ and the vertices before it, as Lemma~\ref{lem:hosts} requires. Since $r=d+1\geq5/2$, we can apply Lemma~\ref{lem:hosts} with $I=\emptyset$ and obtain a homomorphism $\varphi_P$ from $H[N_H[P]]$ to $R$ as in that lemma. Let
$$Y=\bigcup_{t\in[N]}Y_t\cup N_H[P]\qquad\text{and}\qquad\varphi_0=\bigcup_{t\in[N]}\chi_t\cup\varphi_P:Y\to[k].$$
The vertices of $P$ are at distance at least $6$ from every center, so $N_H[P]$ is disjoint from every $Y_t$ and there is no edge between them. Hence $\varphi_0$ is a homomorphism from $H[Y]$ to $R$. By~\eqref{eq:hom-phi0} and Lemma~\ref{lem:hosts}, we have $|\varphi_0^{-1}(i)|\leq\vartheta n/(10k)+\vartheta n/(10k)=\vartheta n/(5k)$ for every $i\in[k]$.

Let $x\in S$ with $d_H(x)=d$. The $d$ neighbors of $x$ do not form a clique by~\eqref{eq:hom-flexible}, so we can fix two nonadjacent neighbors $y_x$ and $y'_x$ of $x$. Let $\mathcal{F}$ be the family of these pairs $\{y_x,y'_x\}$ for all such $x$, and let $I$ be the set of their vertices. Let $Z=V(H)\setminus(Y\cup I)$.

We will use the following facts about distances. The vertices of $S$ are pairwise at distance at least $6$, and at distance at least $6$ from every center and every vertex of $P$. From this, it is easy to check that the following hold.
\begin{itemize}
\item The pairs of $\mathcal{F}$ are disjoint, $I$ is independent, and $N[I]$ and $Y$ are disjoint.
\item Every vertex of $S$ lies in $Z$ and has no neighbor in $Y$.
\item Every vertex of $H$ has neighbors in at most one pair of $\mathcal{F}$.
\item A vertex $x\in S$ of degree $d$ has exactly the neighbors $y_x$ and $y'_x$ in $I$, and a vertex of $S$ of degree at most $d-1$ has no neighbor in $I$.
\end{itemize}

Let $D$ be the set of vertices of $Z$ with a neighbor in $Y$. Every vertex of $Y\cup D$ is at distance at most $3$ from some center or from a vertex of $P$. As $|P|=N$, we have $|Y\cup D|\leq\vartheta n/50$ by~\eqref{eq:hom-near}. Also $|I|\leq 2|S|\leq n/4$. This implies that $|Z|\geq n/2$ and that
\begin{equation}\label{eq:hom-deltaD}
|D|\leq\frac{\vartheta n}{50}\leq\frac{\vartheta|Z|}{10}.
\end{equation}

\parhead{Checking~\ref{L:hall}.} Let $b=(1/r+\vartheta)k$, as in Lemma~\ref{lem:process}. Let $z\in Z$, and recall that $j(z)$ is the number of neighbors $z'\in Z$ of $z$ with $\xi_{z'}<\xi_z$. The variables $\xi_z$ and $\xi_{z'}$ with $z'\in N_H(z)\cap Z$ are independent and uniform on $[0,1]$, so all orders of their values are equally likely. Hence
\begin{equation}\label{eq:hom-rank}
j(z)\text{ is uniformly distributed on }\{0,1,\dots,|N_H(z)\cap Z|\}.
\end{equation}

\begin{claim}\label{claim:hom-average}
Let $T\subseteq[k]$ with $1\leq|T|\leq db$. Then
$$\sum_{z\in Z\setminus D}\Pr\big[|T_z|>j(z)b\big]\geq\Big(\frac{|T|}{k}+3\vartheta\Big)|Z|.$$
\end{claim}

\begin{proof}
Let $\alpha=|T|/k$, $\kappa=k/b$ and $t=|T|/b=\alpha\kappa$. Then $1/\kappa=1/(d+1)+\vartheta$ and $t\leq d$. We show that $\Pr[|T_z|>j(z)b]$ is at least $\alpha-(d+1)\vartheta$ for every $z\in Z\setminus D$, and at least $\alpha+1/(2d(d+1))$ for $z\in S$.

Let $z\in Z\setminus D$, and let $q=|N_H(z)\cap Z|+1$. Let $h=1$ if $z$ has a neighbor in $I$, and $h=0$ otherwise. As $Z$ and $I$ are disjoint, we have $h+q\leq d_H(z)+1$. If $h=0$, then $T_z=T$, as $T_z$ depends only on the neighbors of $z$ in $I$. If $h=1$, then the neighbors of $z$ in $I$ lie in one pair of $\mathcal{F}$, and so $T_z=T\cap N_R(\zeta)$ for a uniformly random cluster $\zeta$.

Note that $j(z)$ is uniform on $\{0,\dots,q-1\}$ by~\eqref{eq:hom-rank}, and that it is independent of $T_z$. Given $T_z$, exactly $\min\{\lceil|T_z|/b\rceil,q\}$ of these $q$ values of $j(z)$ satisfy $|T_z|>j(z)b$, so
\begin{equation}\label{eq:hom-capped}
\Pr\big[|T_z|>j(z)b\big]=\frac{1}{q}\E\min\big\{\lceil|T_z|/b\rceil,q\big\}.
\end{equation}
If $t>q+h-1$, then $|T_z|\geq|T|-hb>(q-1)b$, and this probability is $1$. Otherwise $|T_z|/b\leq t\leq q$, so the minimum is at least $|T_z|/b$. It is also at least $1$ when $T_z\neq\emptyset$. Every cluster of $T$ lies in $T_z$ with probability at least $1-h/\kappa$, as it has at most $b$ non-neighbors. As $T\neq\emptyset$, we also have $\Pr[T_z\neq\emptyset]\geq 1-h/\kappa$. Hence
\begin{equation}\label{eq:hom-u}
\Pr\big[|T_z|>j(z)b\big]\geq\min\Big\{1,\Big(1-\frac{h}{\kappa}\Big)\frac{\max\{t,1\}}{q}\Big\}.
\end{equation}
As $h+q\leq d+1$ and $\kappa\leq d+1$, we have $(1-h/\kappa)/q\geq(1-1/\kappa)/d=1/(d+1)-\vartheta/d$. The probability in~\eqref{eq:hom-u} is therefore at least $\min\{1,t/(d+1)-\vartheta t/d\}\geq\alpha-(d+1)\vartheta$, as $\alpha=t/(d+1)+\vartheta t$ and $t\leq d$.

If $z\in S$, then $h+q\leq d$, as $z$ has exactly two neighbors in $I$ if $d_H(z)=d$, and none otherwise. As $\kappa\geq d$, we have $(1-h/\kappa)/q\geq 1/d$. The probability is thus at least $\max\{t,1\}/d$, as $t\leq d$. This is at least $\alpha+1/(2d(d+1))$, as $\alpha\leq\max\{t,1\}/\kappa$ and $1/d-1/\kappa=1/(d(d+1))-\vartheta$.

We sum these bounds over $Z\setminus D$, using $S\subseteq Z\setminus D$, $|D|\leq\vartheta|Z|/10$ by~\eqref{eq:hom-deltaD} and $|Z|\leq n$, and obtain
$$\frac{1}{|Z|}\sum_{z\in Z\setminus D}\Pr\big[|T_z|>j(z)b\big]\geq\alpha-(d+1)\vartheta-\frac{\vartheta}{10}+\frac{|S|}{2d(d+1)n}\geq\alpha+3\vartheta,$$
where the last inequality follows from~\eqref{eq:hom-consts}, since $|S|=\mu n/(8M)$.
This proves the claim.
\end{proof}

\parhead{Applying Lemma~\ref{lem:process}.} We apply Lemma~\ref{lem:process} with the graph $R$, the sets $Y$, $I$ and $Z$, the map $\varphi_0$ and the family $\mathcal{F}$ chosen above. We check its assumptions. First, $\Delta(H)\leq d\leq 2d$, and $\varphi_0$ is a homomorphism from $H[Y]$ to $R$. As $|Z|\geq n/2$, the bound on $|\varphi_0^{-1}(i)|$ above implies~\ref{L:sizes}. The facts above on $I$ and $Y$ imply~\ref{L:structure}, as $\Delta(H)\leq d$, and~\ref{L:hall} is Claim~\ref{claim:hom-average}.
Thus Lemma~\ref{lem:process} yields a homomorphism $\varphi:H\to R$ which extends $\varphi_0$ and for which~\ref{embed:sizes} holds. Note that $\varphi$ also extends $\varphi_P$, so property~\ref{embed:hosts} holds by Lemma~\ref{lem:hosts}.

Next, we show~\ref{embed:buffer}. As $\varphi$ extends $\varphi_0$ and $\chi_t(c_t)=j_t$, we have $\widetilde{X}_i\subseteq X_i$, and we have seen that $\widetilde{X}_i$ has at least $\vartheta^3n/k$ vertices. Let $c_t\in\widetilde{X}_i$, and let $c_ty,yz\in E(H)$ with $y\in X_j$ and $z\in X_{j'}$. Then $y,z\in B^2(c_t)=Y_t$. As $\chi_t$ is a homomorphism from $H[Y_t]$ to $R'$, both $ij$ and $jj'$ are edges of $R'$.

Finally, \ref{embed:far} holds. Indeed, the vertices of $P$ are pairwise at distance at least $6$. Moreover, every $\widetilde{X}_i$ consists of centers, and no center lies in $P$.
\end{proof}

\section{From a balanced homomorphism to an embedding}\label{sec:flex}

In this section, we prove Proposition~\ref{prop:embed}. We apply the regularity lemma to $G$, cover the exceptional set by vertices of $P$, and embed the rest of $H$ by the blow-up lemma.

The following is the degree form of Szemer\'edi's regularity lemma~\cite{Sze78} (see Koml\'os and Simonovits~\cite[Theorem~1.10]{KS96}).

\begin{lemma}\label{lem:reg}
Let $0<1/M_0\ll\eps\leq 1$, let $\eta\in[0,1]$, and let $G$ be a graph on $n$ vertices. Then there are a partition $V(G)=V_0\cup V_1\cup\dots\cup V_k$ and a spanning subgraph $G'\subseteq G$ such that
\begin{enumerate}[label=\upshape(\roman*)]
\item $k\leq M_0$ and $|V_0|\leq\eps n$,
\item $|V_1|=\dots=|V_k|=m$ for some $m\leq\lceil\eps n\rceil$,
\item $d_{G'}(v)>d_G(v)-(\eta+\eps)n$ for every $v\in V(G)$,
\item $G'[V_i]$ has no edges for $1\leq i\leq k$, and
\item for $1\leq i<j\leq k$, the pair $(V_i,V_j)$ is $\eps$-regular in $G'$ with density either $0$ or greater than $\eta$.
\end{enumerate}
\end{lemma}

We will use the blow-up lemma of Allen, B\"ottcher, H\`an, Kohayakawa and Person in its dense form. Roughly, it says the following. Suppose that $H$ and $G$ are split into parts of the same size indexed by the vertices of a graph $R$, that every edge of $H$ joins two parts which are adjacent in $R$, and that $G$ is regular on the edges of $R$ and super-regular on a spanning subgraph $R'$ of bounded degree. Suppose also that a positive fraction of the vertices of each part have their neighbors and second neighbors along $R'$. Then $H$ embeds in $G$, and a small fraction of the vertices of $H$ can be restricted to large prescribed sets.

\begin{lemma}[{\cite[Lemma~7.1]{ABHKP25}}]\label{lem:ABHKP}
Let $M\geq 2$ be an integer, and let $0<1/n\ll 1/k_1\ll\eps\ll\alpha,1/M\leq 1$. Let $R$ be a graph on $[k]$ with $k\leq k_1$, and let $R'\subseteq R$ be a spanning subgraph with $\Delta(R')\leq M$. Let $H$ and $G$ be graphs on $n$ vertices with $\Delta(H)\leq M$, with partitions $(X_i)_{i\in[k]}$ and $(V_i)_{i\in[k]}$ of $V(H)$ and $V(G)$ such that $|X_i|=|V_i|=n/k$ for every $i$. Let $\widetilde X_i\subseteq X_i$ for $i\in[k]$, and let $A_x\subseteq V_i$ for $x\in X_i$ and $i\in[k]$, with the following properties.
\begin{enumerate}[label=\upshape(B\arabic*)]
\item\label{B:one} $ij\in E(R)$ whenever $xy\in E(H)$ with $x\in X_i$ and $y\in X_j$. Moreover, $|\widetilde X_i|\geq\alpha n/k$ for every $i$, and $ij$ and $jj'$ are edges of $R'$ whenever $x\in\widetilde X_i$ and $xy,yz\in E(H)$ with $y\in X_j$ and $z\in X_{j'}$.
\item\label{B:two} We have $d(V'_i,V'_j)\geq\alpha-\eps$ for every edge $ij$ of $R$ and all $V'_i\subseteq V_i$ and $V'_j\subseteq V_j$ with $|V'_i|,|V'_j|\geq\eps n/k$. Moreover, if $j$ is a neighbor of $i$ in $R'$, then every vertex of $V_i$ has at least $(\alpha-\eps)n/k$ neighbors in $V_j$.
\item\label{B:three} For every $i$, at most $\eps n/k$ vertices $x\in X_i$ have $A_x\neq V_i$, and $|A_x|\geq\alpha n/k$ for every $x\in X_i$.
\end{enumerate}
Then there is an embedding $\psi$ of $H$ into $G$ such that $\psi(x)\in A_x$ for every $x\in V(H)$.
\end{lemma}

Lemma~\ref{lem:ABHKP} is the special case of the cited lemma for $1$-balanced partitions, with $\Delta=\Delta_{R'}=M$, $\rho=\eps$, $\zeta=\alpha$, and with $\alpha$ also in place of the density $d$ of the cited lemma. In the terms of~\cite[Section~7.1 and Definition~1.19]{ABHKP25}, the three conditions read as follows.
\begin{itemize}
\item \ref{B:one} says that $(X_i)$ is an $R$-partition of $H$ with an $(\alpha,R')$-buffer $(\widetilde X_i)$.
\item \ref{B:two} says that $(V_i)$ is an $(\eps,\alpha)$-regular $R$-partition of $G$ which is $(\eps,\alpha)$-super-regular on $R'$.
\item \ref{B:three} says that the sets $A_x$ are $(\eps,\alpha)$-image restrictions.
\end{itemize}
Partitions into parts of equal size $n/k$ are $1$-balanced and size-compatible. Their parts have size $n/k\geq n/k_1$, as the cited lemma requires. Note that decreasing $\eps$ only strengthens~\ref{B:two} and~\ref{B:three}, so all sufficiently small $\eps$ work.

\begin{proof}[Proof of Proposition~\ref{prop:embed}]
We choose constants with
\begin{equation}\label{eq:flex-consts}
0<1/n\ll 1/M_0\ll\eps_0\ll 1/k_0,\eps\ll\vartheta\ll 1/d\leq 1.
\end{equation}
Let $r$ and $H$ be as in Proposition~\ref{prop:embed}, and set $\eta=\vartheta/4$ and $\Delta_{R'}=5d(d+1)^2$.

From now on, let $G$ be an $n$-vertex graph with $\delta(G)\geq(1-1/r-\eta)n$. We show that $G$ contains $H$ in four steps.

\parhead{Step 1: the reduced graph.} Lemma~\ref{lem:reg} applies with $\eps_0$ in place of $\eps$ by~\eqref{eq:flex-consts}, and we obtain a partition $V(G)=V_0\cup V_1\cup\dots\cup V_k$ and a spanning subgraph $G'\subseteq G$ with properties (i)--(v) of Lemma~\ref{lem:reg}. Let $m$ be the common size of $V_1,\dots,V_k$, and let $R$ be the reduced graph on $[k]$, in which $ij$ is an edge if and only if $d_{G'}(V_i,V_j)>\eta$.

We have
\begin{equation}\label{eq:flex-R}
\frac{n}{2k}\leq m\leq\frac{n}{k},\qquad k_0\leq\frac{1}{2\eps_0}\leq k\leq M_0\qquad\text{and}\qquad\delta(R)\geq(1-1/r-\vartheta)k.
\end{equation}
These bounds are standard, and we only sketch them. The bounds on $m$ and $k$ follow from Lemma~\ref{lem:reg}(i) and~(ii) by~\eqref{eq:flex-consts}. For the minimum degree, let $i\in[k]$ and $v\in V_i$. By Lemma~\ref{lem:reg}(iii), $v$ keeps all but at most $(\eta+\eps_0)n$ of its neighbors in $G'$, and by~(iv) and~(v) these lie in $V_0$ or in sets $V_j$ with $ij\in E(R)$. Hence $d_R(i)\,m\geq(1-1/r-2\eta-2\eps_0)n$, which implies the bound on $\delta(R)$, as $m\leq n/k$ and $\eta=\vartheta/4$.

The hypothesis of Proposition~\ref{prop:embed} applies to $R$ by~\eqref{eq:flex-R}, and so there are a spanning subgraph $R'$ of $R$ with $\Delta(R')\leq\Delta_{R'}$, a homomorphism $\varphi$ from $H$ to $R$, sets $\widetilde X_i\subseteq X_i=\varphi^{-1}(i)$ for $i\in[k]$ and a set $P\subseteq V(H)$ with properties~\ref{embed:sizes}--\ref{embed:far}.

\parhead{Step 2: super-regular pairs.} We shrink each set $V_i$ to a set $U_i$ of the same size $m'$ such that the pairs of $R'$ become super-regular. The removed vertices and $V_0$ form the exceptional set $U_0$.

Let $i\in[k]$ and let $j$ be a neighbor of $i$ in $R'$. As $R'\subseteq R$, the pair $(V_i,V_j)$ is $\eps_0$-regular in $G'$ with density greater than $\eta$. Thus at most $\eps_0m$ vertices $u\in V_i$ satisfy $d_{G'}(u,V_j)<(\eta-\eps_0)m$. The cluster $i$ has at most $\Delta_{R'}$ neighbors in $R'$. Hence all but at most $\Delta_{R'}\eps_0m$ vertices $u\in V_i$ satisfy $d_{G'}(u,V_j)\geq(\eta-\eps_0)m$ for every neighbor $j$ of $i$ in $R'$. Let $m'=m-\lceil\Delta_{R'}\eps_0m\rceil$. For each $i\in[k]$, let $U_i\subseteq V_i$ be a set of exactly $m'$ such vertices. Let $U_0=V(G)\setminus\bigcup_{i\in[k]}U_i$.

For $i\in[k]$, the set $X_i$ is slightly larger than $U_i$. We let $\ell_i=|X_i|-m'$. We will cover $U_0$ by the images of exactly $\ell_i$ vertices of $X_i$ for each $i\in[k]$.

\begin{claim}\label{claim:flex-sizes}
The following hold.
\begin{enumerate}[label=\upshape(\roman*)]
\item $|U_0|\leq\eps^2n$.
\item $km'=n-|U_0|$. In particular $n/(2k)\leq m'\leq n/k$.
\item $m-m'\leq\eta m/4$.
\item $0\leq\ell_i\leq \vartheta^3n/k$ for every $i\in[k]$, and $\sum_{i\in[k]}\ell_i=|U_0|$.
\end{enumerate}
\end{claim}

\begin{proof}
For (i), we have
$$|U_0|\leq\eps_0n+k(\Delta_{R'}\eps_0m+1)\leq(\Delta_{R'}+1)\eps_0n+M_0\leq\eps^2n$$
by~\eqref{eq:flex-consts}, as $km\leq n$ and $k\leq M_0$. We obtain (ii) from the definition of $U_0$ and from (i). For (iii), note that $m\geq n/(2k)\geq n/(2M_0)$ by~\eqref{eq:flex-R}, so $m-m'\leq\Delta_{R'}\eps_0m+1\leq\eta m/4$.

For the lower bound in (iv), since $m'\leq(1-\eps_0)m$ and $m\leq n/k$, property~\ref{embed:sizes} and~\eqref{eq:flex-R} yield
$$\ell_i\geq\frac{n}{k}-\frac{n}{k^3}-m+\eps_0m\geq\frac{\eps_0n}{2k}-\frac{n}{k^3}\geq 0,$$
as $k\geq 1/(2\eps_0)$ and $\eps_0\leq 1/8$. For the upper bound, we have $\ell_i=|X_i|-(n-|U_0|)/k$ by~(ii), and so $\ell_i\leq\eps^2n/k+n/k^3$ by property~\ref{embed:sizes} and~(i). This is at most $\vartheta^3n/k$ by~\eqref{eq:flex-consts}, as $k\geq k_0$. Finally, $\sum_{i\in[k]}\ell_i=n-km'=|U_0|$ by (ii). This proves the claim.
\end{proof}

\parhead{Step 3: covering $U_0$.} We now choose for every vertex $v\in U_0$ a vertex of $H$ which we will map to $v$. The neighbors of this vertex of $H$ must then be mapped to neighbors of $v$, so the sets $U_j$ containing their images must contain many neighbors of $v$. No set $X_j$ may contain too many neighbors of the chosen vertices, as Lemma~\ref{lem:ABHKP} allows image restrictions only for a small fraction of the vertices of each part. For $v\in U_0$, let
$$C(v)=\{j\in[k]:d_G(v,U_j)\geq\eta m'\}.$$

\begin{claim}\label{claim:flex-C}
For every $v\in U_0$, we have $|C(v)|\geq(1-1/r-3\eta)k$.
\end{claim}

\begin{proof}
As $|U_0|\leq\eta n$ and $km'\leq n$ by Claim~\ref{claim:flex-sizes}(i) and~(ii), we have
$$\sum_{j\in[k]}d_G(v,U_j)\geq d_G(v)-|U_0|\geq\left(1-\frac{1}{r}-2\eta\right)n\geq\left(1-\frac{1}{r}-2\eta\right)km'.$$
Every term of this sum is at most $m'$ and every term with $j\notin C(v)$ is less than $\eta m'$. Hence the sum is at most $|C(v)|m'+k\eta m'$. This proves the claim.
\end{proof}

We use Claim~\ref{claim:flex-sizes}(iv) to choose a map $\tau:U_0\to[k]$ such that, for each $i\in[k]$, exactly $\ell_i$ vertices $v\in U_0$ have $\tau(v)=i$. For each $v\in U_0$, the vertex of $H$ which we map to $v$ will lie in $X_{\tau(v)}$.

Write $U_0=\{v_1,\dots,v_{|U_0|}\}$. For $t=1,\dots,|U_0|$ in turn, we choose a vertex $x_t$ of $H$ as follows. For $j\in[k]$, let $a_j(t)$ be the number of vertices of $X_j$ which are adjacent in $H$ to at least one of $x_1,\dots,x_{t-1}$, and let
$$S_t=\{j\in[k]:a_j(t)\geq\eps m'/2\}\qquad\text{and}\qquad\Gamma_t=C(v_t)\setminus S_t.$$
The set $\Gamma_t$ consists of the clusters we may still use for the neighbors of $x_t$. We choose $x_t$ such that
\begin{enumerate}[label=\upshape(X\arabic*)]
\item\label{E:cluster} $x_t\in P\cap X_{\tau(v_t)}$ and $x_t\notin\{x_1,\dots,x_{t-1}\}$, and
\item\label{E:nbrs} $\varphi(N_H(x_t))\subseteq\Gamma_t$.
\end{enumerate}

\begin{claim}\label{claim:flex-hosts}
For every $t$, there is a vertex $x_t$ satisfying~\ref{E:cluster} and~\ref{E:nbrs}. Moreover, for every $j\in[k]$, at most $\eps m'$ vertices of $X_j$ are adjacent to one of $x_1,\dots,x_{|U_0|}$.
\end{claim}

\begin{proof}
Let $1\leq t\leq|U_0|$ and write $i=\tau(v_t)$. Every vertex of $H$ has at most $2d$ neighbors, so $\sum_{j\in[k]}a_j(t)\leq 2d|U_0|\leq 2d\eps^2n$ by Claim~\ref{claim:flex-sizes}(i). Since $a_j(t)\geq\eps m'/2\geq\eps n/(4k)$ for all $j\in S_t$ by Claim~\ref{claim:flex-sizes}(ii), we obtain
$$|S_t|\leq\frac{2d\eps^2n}{\eps n/(4k)}=8d\eps k\leq\eta k$$
by~\eqref{eq:flex-consts}. Together with Claim~\ref{claim:flex-C}, this implies $|\Gamma_t|\geq|C(v_t)|-|S_t|\geq(1-1/r-4\eta)k=(1-1/r-\vartheta)k$.

By property~\ref{embed:hosts} with $\Gamma=\Gamma_t$, at least $\vartheta^3n/k$ vertices $x\in P\cap X_i$ satisfy $\varphi(N_H(x))\subseteq\Gamma_t$. Recall from~\ref{E:cluster} that a vertex $x_{t'}$ with $t'<t$ lies in $X_i$ only if $\tau(v_{t'})=i$. Exactly $\ell_i$ vertices $v\in U_0$ have $\tau(v)=i$, and $v_t$ is one of them. Hence fewer than $\ell_i$ of the vertices $x_1,\dots,x_{t-1}$ lie in $X_i$. As $\ell_i\leq \vartheta^3n/k$ by Claim~\ref{claim:flex-sizes}(iv), one of the vertices $x$ above is not among $x_1,\dots,x_{t-1}$. We choose it as $x_t$.

For the second statement, let $j\in[k]$. If $j\in S_t$, then by~\ref{E:nbrs} the vertex $x_t$ has no neighbor in $X_j$, so $a_j(t+1)=a_j(t)$. If $j\notin S_t$, then $a_j(t)<\eps m'/2$ and $a_j(t+1)\leq a_j(t)+2d$. If $a_j$ never grows, then $a_j(|U_0|+1)=0$. Otherwise let $t$ be the last step at which $a_j$ grows. Then $j\notin S_t$, and so $a_j(|U_0|+1)\leq a_j(t)+2d<\eps m'/2+2d\leq\eps m'$. The last inequality holds as $m'\geq n/(2k)\geq n/(2M_0)\geq 4d/\eps$ by~\eqref{eq:flex-consts}. This proves the claim.
\end{proof}

\parhead{Step 4: the blow-up lemma.} We map each $x_t$ to $v_t$, and then we embed the rest of $H$ into $G-U_0$ by Lemma~\ref{lem:ABHKP}.

Let $H'=H-\{x_1,\dots,x_{|U_0|}\}$, and, for $i\in[k]$, let $X'_i=X_i\cap V(H')$. As exactly $\ell_i$ of the vertices $x_t$ lie in $X_i$ by~\ref{E:cluster} and the choice of $\tau$, we have $|X'_i|=|X_i|-\ell_i=m'=|U_i|$. Thus $(X'_i)_{i\in[k]}$ and $(U_i)_{i\in[k]}$ are partitions of $V(H')$ and $V(G-U_0)$ into $k$ parts of size $m'$.

We first check~\ref{B:one}. As $\varphi$ is a homomorphism from $H$ to $R$, we have $ij\in E(R)$ whenever $xy\in E(H')$ with $x\in X'_i$ and $y\in X'_j$. We have $\widetilde X_i\subseteq X'_i$ for all $i\in[k]$, since the vertices $x_t$ lie in $P$ and $P\cap\widetilde X_i=\emptyset$ by property~\ref{embed:far}. Property~\ref{embed:buffer} and $m'\leq n/k$ imply
$$|\widetilde X_i|\geq\frac{\vartheta^3n}{k}\geq \vartheta^3m'=\vartheta^3|X'_i|.$$
If $x\in\widetilde X_i$ and $xy,yz\in E(H')$ with $y\in X'_j$ and $z\in X'_{j'}$, then $ij$ and $jj'$ are edges of $R'$ by property~\ref{embed:buffer}.

Condition~\ref{B:two} holds with $\alpha=\vartheta^3$. Indeed, let $ij$ be an edge of $R$. Subsets of $U_i$ and $U_j$ with at least $\eps|U_i|$ and $\eps|U_j|$ vertices have more than $\eps_0|V_i|$ and $\eps_0|V_j|$ vertices by Claim~\ref{claim:flex-sizes}(iii) and~\eqref{eq:flex-consts}. Hence, by the $\eps_0$-regularity of $(V_i,V_j)$ in $G'\subseteq G$, the density between two such subsets is more than $\eta-\eps_0\geq\vartheta^3-\eps$. If $ij$ is an edge of $R'$ and $u\in U_i$, then $d_G(u,U_j)\geq(\eta-\eps_0)m-(m-m')\geq \vartheta^3m'$ by the choice of $U_i$ and Claim~\ref{claim:flex-sizes}(iii). The same holds for $u\in U_j$ and $U_i$.

We now check~\ref{B:three}. The vertices $x_t$ lie in $P$, so by property~\ref{embed:far} no two of them are adjacent, and every vertex of $H'$ is adjacent to at most one of them. Let $y\in X'_j$. If $y$ is adjacent to some $x_t$, then let $A_y=N_G(v_t)\cap U_j$. Otherwise, let $A_y=U_j$. In the first case, $j=\varphi(y)\in\Gamma_t\subseteq C(v_t)$ by~\ref{E:nbrs}, so $|A_y|\geq\eta m'=\eta|U_j|$. Each vertex $y\in X'_j$ with $A_y\neq U_j$ is adjacent to some $x_t$. There are at most $\eps m'=\eps|X'_j|$ such vertices by Claim~\ref{claim:flex-hosts}. Thus~\ref{B:three} holds, as $\eta\geq \vartheta^3$.

Each of the graphs $H'$ and $G-U_0$ has $km'=n-|U_0|\geq n/2$ vertices by Claim~\ref{claim:flex-sizes}(i) and~(ii), and the graph $R$ has $k\leq M_0$ vertices. Moreover, $\Delta(R')\leq\Delta_{R'}$ and $\Delta(H')\leq\Delta(H)\leq 2d\leq\Delta_{R'}$. We can apply Lemma~\ref{lem:ABHKP} to $H'$ and $G-U_0$ by~\eqref{eq:flex-consts}, with $M=\Delta_{R'}$, $k_1=M_0$ and $\alpha=\vartheta^3$. Since~\ref{B:one}--\ref{B:three} hold, we obtain an embedding $\psi'$ of $H'$ into $G-U_0$ with $\psi'(y)\in A_y$ for every $y\in V(H')$.

Finally, we extend $\psi'$ to $V(H)$ by mapping each $x_t$ to $v_t$. It is easy to check that this map is an embedding of $H$ into $G$, as no two vertices $x_t$ are adjacent and $A_y\subseteq N_G(v_t)$ whenever $y\in V(H')$ is adjacent to $x_t$.
\end{proof}

\section{A partition of \texorpdfstring{$G$}{G} for few flexible vertices}\label{sec:few}

In this section, we prove Lemma~\ref{lem:few-G}. The proof follows the extremal case of~\cite{GHH23}. In Subsections~\ref{subsec:few-const} and~\ref{subsec:few-partition}, we find the sets $A_1,\dots,A_\ell$ and the set $B$ of the remaining vertices. The sets $A_i$ are close to disjoint sparse sets of size $m$. Subsection~\ref{subsec:few-common} proves~\ref{G:extend-B} and~\ref{G:extend-A}. These properties are about the common neighbors that small sets have in $B$ and in each $A_i$. Subsections~\ref{subsec:few-matchings} and~\ref{subsec:few-factor} prove~\ref{G:factor}, the existence of a $K_{d+1}$-factor of $G-D$ for every small set $D$ which avoids a set $W_0$ chosen in advance and has prescribed numbers of vertices in the sets $A_i$ and $B$.

We first collect general facts on clique factors and matchings used in Subsections~\ref{subsec:few-matchings} and~\ref{subsec:few-factor}. We use the following result of Gan, Han and Hu~\cite[Theorem~2.2]{GHH23} for their non-extremal case, in which the graph has no large sparse set.

\begin{lemma}\label{thm:GHH}
Let $t\geq 3$ and $0<1/n\ll\alpha\ll\gamma\ll 1/t\leq 1$. Let $G$ be a graph on $n$ vertices with $t\mid n$ and $\delta(G)\geq(1-1/t-\alpha)n$. If every set of $n/t$ vertices of $G$ spans at least $\gamma n^2$ edges, then $G$ has a $K_t$-factor.
\end{lemma}

We need two elementary facts on matchings.

\begin{lemma}\label{lem:matching}
Let $t\geq 1$ be an integer, and let $G$ be a graph. Then the following hold.
\begin{enumerate}[label=\upshape(\roman*)]
\item\label{matching:d} If $|V(G)|\geq 2t$ and $\delta(G)\geq t$, then $G$ has a matching with $t$ edges.
\item\label{matching:bip} If $G$ is bipartite with parts of size $t$ and $\delta(G)>t/2$, then $G$ has a perfect matching.
\end{enumerate}
\end{lemma}

Part~\ref{matching:bip} follows from Hall's theorem~\cite{Hal35}. For~\ref{matching:d}, any two vertices $u$ and $v$ not covered by a maximum matching $\mathcal{M}$ satisfy $d(u)+d(v)\leq 2|\mathcal{M}|$, as otherwise there is an augmenting path.

In the next lemma, we extend a clique factor one vertex set at a time, using perfect matchings.

\begin{lemma}\label{lem:extend-factor}
Let $t\geq 1$, $\ell\geq 0$ and $N\geq 1$ be integers, and let $V(G)=V_0\cup V_1\cup\dots\cup V_\ell$ be a vertex partition of a graph $G$ with $|V_i|=N$ for $i\in[\ell]$. Suppose that $G[V_0]$ has a $K_t$-factor with $N$ cliques, and that for all distinct $i,j\in\{0,\dots,\ell\}$ every vertex of $V_i$ has fewer than $N/(2(t+\ell))$ non-neighbors in $V_j$. Then $G$ has a $K_{t+\ell}$-factor.
\end{lemma}

\begin{proof}
Let $\mathcal{Q}_0$ be the given factor. We add the sets $V_1,\dots,V_\ell$ one at a time. Let $i\in[\ell]$, and suppose that $\mathcal{Q}_{i-1}$ is a $K_{t+i-1}$-factor of $G[V_0\cup\dots\cup V_{i-1}]$ with $N$ cliques. Let $L_i$ be the bipartite graph with parts $\mathcal{Q}_{i-1}$ and $V_i$ in which a clique $Q$ and a vertex $v$ are adjacent if $v$ is adjacent in $G$ to all vertices of $Q$. A clique of $\mathcal{Q}_{i-1}$ has $t+i-1\leq t+\ell$ vertices, each with fewer than $N/(2(t+\ell))$ non-neighbors in $V_i$, so the clique has more than $N/2$ neighbors in $L_i$. A vertex of $V_i$ has fewer than $N/(2(t+\ell))$ non-neighbors in each of the $i$ sets $V_0,\dots,V_{i-1}$, and each of these non-neighbors lies in one clique, so the vertex also has more than $N/2$ neighbors in $L_i$. Hence $L_i$ has a perfect matching by Lemma~\ref{lem:matching}~\ref{matching:bip}. We add to each clique of $\mathcal{Q}_{i-1}$ its partner in this matching and obtain $\mathcal{Q}_i$. Then $\mathcal{Q}_\ell$ is the required factor.
\end{proof}

\subsection{Set-up: the sparse sets}\label{subsec:few-const}

We now prove Lemma~\ref{lem:few-G}. Let $d$, $\mu$ and $G$ be as in this lemma. Recall that $m=\lfloor(n+1)/(d+1)\rfloor$, so that $(d+1)m\leq n+1$. For every vertex $v$, we have $n-d_G(v)\leq n-(dn-1)/(d+1)=(n+1)/(d+1)$, and $n-d_G(v)$ is an integer. Hence
\begin{equation}\label{eq:few-miss}
|V(G)\setminus N(v)|\leq m\qquad\text{and}\qquad d_G(v,S)\geq |S|-m
\end{equation}
for every vertex $v$ and every set $S\subseteq V(G)$. Note that the vertex $v$ itself is counted in $V(G)\setminus N(v)$, so every vertex has at most $m-1$ non-neighbors other than itself.

Next we take at most $d$ disjoint sparse sets of size $m$, as many as possible. The threshold for being sparse becomes larger when there are more sets. We choose constants $\beta_1,\dots,\beta_d$, depending only on $d$, with
$$0<1/n\ll\mu=\beta_0\ll\beta_1\ll\dots\ll\beta_d\ll 1/(d+1)\leq 1.$$
Write $V=V(G)$. Let $\ell\in\{0,\dots,d\}$ be maximal such that $V$ contains disjoint sets $A^0_1,\dots,A^0_\ell$ of size $m$ with $e(A^0_i)\leq\beta_\ell n^2$ for all $i\leq\ell$. We fix these sets, write $B^0=V\setminus(A^0_1\cup\dots\cup A^0_\ell)$, and set
$$r'=d+1-\ell,\qquad\omega=\beta_\ell^{1/3}\qquad\text{and, if $r'\geq 2$,}\qquad\nu=\beta_{\ell+1}.$$
By the choice of the constants $\beta_j$, we have $0<1/n\ll\omega\ll 1/(d+1)$, and $\omega\ll\nu\ll 1/(d+1)$ if $r'\geq 2$. Moreover, $\mu\leq\omega^3\leq\omega/2$, so $\omega\geq 2\mu$, as Lemma~\ref{lem:few-G} requires. The sets $A^0_i$ are sparse, and, if $r'\geq 2$, no set of $m$ vertices of $B^0$ is sparse, in the following sense.
\begin{equation}\label{eq:few-sparse}
e(A^0_i)\leq\omega^3n^2\quad\text{for every }i\leq\ell,
\end{equation}
\begin{equation}\label{eq:few-nonsparse}
e(W')>\nu n^2\quad\text{for every set }W'\subseteq B^0\text{ of size }m\text{, if }r'\geq 2.
\end{equation}
Indeed, otherwise $A^0_1,\dots,A^0_\ell,W'$ would be $\ell+1\leq d$ disjoint sets of size $m$, each spanning at most $\beta_{\ell+1}n^2$ edges, contrary to the choice of $\ell$.

\subsection{The partition of \texorpdfstring{$G$}{G}}\label{subsec:few-partition}

We adjust the sets $A^0_i$ slightly. Then every vertex of the new sets $A_i$ has only a small number of non-neighbors outside $A_i$. For $i\leq\ell$, let
$$A_i=\{v\in V:d_G(v,A^0_i)<4\omega n\}\qquad\text{and}\qquad B=V\setminus(A_1\cup\dots\cup A_\ell).$$
We call a vertex $v$ \emph{bad} if, for some $i\leq\ell$ with $v\notin A_i$, it has more than $\omega n/(4(d+1))$ non-neighbors in $A_i$. Let $B'$ be the set of vertices of $B$ which are not bad. If $r'=1$, let $G_B$ be the graph obtained from $G[B]$ by deleting all edges between two bad vertices.

\begin{claim}\label{claim:few-partition}
The following hold, where $i$ is any index with $i\leq\ell$.
\begin{enumerate}[label=\upshape(A\arabic*)]
\item\label{it:few-disj} The sets $A_1,\dots,A_\ell$ are pairwise disjoint.
\item\label{it:few-moved} $|A^0_i\setminus A_i|\leq\omega^2n$ and $|A_i\setminus A^0_i|\leq\omega^2n$.
\item\label{it:few-sizes} $m-\omega^2n\leq|A_i|\leq m+\omega^2n$, and $|B|\geq r'n/(d+1)-2(d+1)\omega^2n$.
\item\label{it:few-Amiss} Every vertex of $A_i$ has at most $5\omega n$ non-neighbors in each of the sets $B$ and $A_j$ with $j\neq i$.
\item\label{it:few-bad} There are at most $\omega n/(4(d+1))$ bad vertices (cf.~\cite[Fact~6.8]{GHH23}).
\item\label{it:few-Gmin} $\delta(G[A_i])\geq|A_i|-m$, and if $r'=1$, then $\delta(G_B)\geq|B|-m$.
\item\label{it:few-dense} If $r'\geq 2$, then $e(W)\geq\nu n^2/2$ for every $W\subseteq B$ with $|W|\geq m-\nu n/4$.
\end{enumerate}
\end{claim}

\begin{proof}
\noindent\ref{it:few-disj}: A vertex $v\in A_i\cap A_j$ with $j\neq i$ has fewer than $4\omega n$ neighbors in each of $A^0_i$ and $A^0_j$, and so $|V(G)\setminus N(v)|>2(m-4\omega n)>m$, as $1/n\ll\omega\ll 1/(d+1)$, contrary to~\eqref{eq:few-miss}.

\noindent\ref{it:few-moved}: Every vertex of $A^0_i\setminus A_i$ has at least $4\omega n$ neighbors in $A^0_i$, and $2e(A^0_i)\leq 2\omega^3n^2$ by~\eqref{eq:few-sparse}. We obtain
$$|A^0_i\setminus A_i|\leq\frac{2\omega^3n^2}{4\omega n}\leq\omega^2n.$$
For the second bound, we count the nonadjacent pairs $uv$ with $u\in A^0_i$ and $v\notin A^0_i$. By~\eqref{eq:few-miss}, a vertex $u\in A^0_i$ has at most $m-|A^0_i\setminus N(u)|=d_G(u,A^0_i)$ non-neighbors outside $A^0_i$. The number of such pairs is therefore at most
\begin{equation}\label{eq:few-cross}
\sum_{u\in A^0_i}d_G(u,A^0_i)=2e(A^0_i)\leq 2\omega^3n^2.
\end{equation}
A vertex $v\in A_i\setminus A^0_i$ has more than $m-4\omega n\geq n/(2(d+1))$ non-neighbors in $A^0_i$. Hence
$$|A_i\setminus A^0_i|\leq\frac{2\omega^3n^2}{n/(2(d+1))}=4(d+1)\omega^3n\leq\omega^2n.$$

\noindent\ref{it:few-sizes}: This follows from~\ref{it:few-disj} and~\ref{it:few-moved}, as $|A^0_i|=m$ and $(d+1)m\leq n+1$.

\noindent\ref{it:few-Amiss}: Let $v\in A_i$. Then $|A^0_i\setminus N(v)|>m-4\omega n$, so $|V(G)\setminus(A^0_i\cup N(v))|<4\omega n$ by~\eqref{eq:few-miss}. Moreover, for $j\neq i$, the sets $A_j\cap A^0_i\subseteq A_j\setminus A^0_j$ and $B\cap A^0_i\subseteq A^0_i\setminus A_i$ have at most $\omega^2n$ vertices each, by~\ref{it:few-moved}. Hence $v$ has at most $4\omega n+\omega^2n\leq 5\omega n$ non-neighbors in each of $A_j$ and $B$.

\noindent\ref{it:few-bad}: Let $i\leq\ell$, and let $v\notin A_i$ have more than $\omega n/(4(d+1))$ non-neighbors in $A_i$. If $v\in A^0_i$, then $v$ lies in $A^0_i\setminus A_i$, and this set has at most $\omega^2n$ vertices by~\ref{it:few-moved}. If $v\notin A^0_i$, then $v$ has at least $\omega n/(4(d+1))-\omega^2n\geq\omega n/(8(d+1))$ non-neighbors in $A^0_i$, since $|A_i\setminus A^0_i|\leq\omega^2n$. The number of such vertices is at most
$$\frac{2\omega^3n^2}{\omega n/(8(d+1))}=16(d+1)\omega^2n$$
by~\eqref{eq:few-cross}. Adding the at most $\omega^2n$ vertices of $A^0_i\setminus A_i$ for each $i$ and summing over $i\leq\ell$ yields at most $17(d+1)^2\omega^2n\leq\omega n/(4(d+1))$ bad vertices.

\noindent\ref{it:few-Gmin}: Every vertex of $A_i$ has at least $|A_i|-m$ neighbors in $A_i$ by~\eqref{eq:few-miss}. Now let $r'=1$. We have $d_{G_B}(v)=d_G(v,B)\geq|B|-m$ for every $v\in B'$ by~\eqref{eq:few-miss}. Let $v\in B$ be bad. Then $v$ has more than $\omega n/(4(d+1))$ non-neighbors in some $A_i$, and $A_i\cap B=\emptyset$, so $v$ has fewer than $m-\omega n/(4(d+1))$ non-neighbors in $B$, including itself, by~\eqref{eq:few-miss}. Thus $d_G(v,B)>|B|-m+\omega n/(4(d+1))$. At most $\omega n/(4(d+1))$ neighbors of $v$ are bad by~\ref{it:few-bad}, and so $d_{G_B}(v)\geq|B|-m$.

\noindent\ref{it:few-dense}: Let $r'\geq 2$ and let $W\subseteq B$ with $|W|\geq m-\nu n/4$. Passing to a subset, we may assume that $|W|\leq m$. By~\ref{it:few-moved}, at most $(d+1)\omega^2n\leq\nu n/4$ vertices of $W$ lie outside $B^0$. Note that $|B^0|=n-\ell m\geq m$, as $\ell\leq d-1$ and $(d+1)m\leq n+1$. We add at most $\nu n/2$ vertices of $B^0$ to $W\cap B^0$ and obtain a set $W'\subseteq B^0$ of size $m$. Each added vertex lies in fewer than $n$ edges. Thus, by~\eqref{eq:few-nonsparse}, we obtain
$$e(W)\geq e(W\cap B^0)\geq e(W')-\frac{\nu n^2}{2}\geq\frac{\nu n^2}{2}.$$
This proves the claim.
\end{proof}

\subsection{Common neighbors}\label{subsec:few-common}

In the next claim, we find a clique of common neighbors of a small set $U$, outside a small set $W$. We will use the claim to prove~\ref{G:extend-B} and~\ref{G:extend-A} of Lemma~\ref{lem:few-G}. We also use it in Subsection~\ref{subsec:few-factor} to extend small cliques to the copies of $K_{d+1}$ chosen before the last step. There, $U$ may contain one bad vertex of $B$.

\begin{claim}\label{claim:few-greedy}
Let $W\subseteq V$ with $|W|\leq\omega n$, let $U\subseteq V$, and let $I\subseteq[\ell]$ with $U\cap A_i=\emptyset$ for every $i\in I$. If $I\neq\emptyset$, suppose that no vertex of $U\cap B$ is bad, or that $U$ has exactly one bad vertex and this vertex lies in $B$. Let $s$ be an integer with
$$0\leq s\leq\max\{r'-|U\cap B|,0\}\qquad\text{and}\qquad|U|+s+|I|\leq 2d+1.$$
Then there are $s$ vertices of $B'\setminus W$ and, for every $i\in I$, a vertex of $A_i\setminus W$ which is not bad, such that these $s+|I|$ vertices form a clique and are adjacent to all vertices of $U$.
\end{claim}

\begin{proof}
We choose the vertices one at a time, first the $s$ vertices of $B$ and then one vertex of $A_i$ for every $i\in I$, each adjacent to all vertices of $U$ and to the vertices chosen before. Let $U^+$ be the set of the vertices of $U$ and of those chosen so far. Then $|U^+|\leq 2d$. If $I\neq\emptyset$, then whichever of the two alternatives holds for $U$ also holds for $U^+$, as no chosen vertex is bad. As $|W|\leq\omega n$, by Claim~\ref{claim:few-partition}~\ref{it:few-bad}, it suffices to find more than $2\omega n$ vertices of $B$, or of $A_i$, adjacent to all vertices of $U^+$.

First let the next vertex lie in $B$. Then $s\geq 1$, so $|U\cap B|+s\leq r'$ and $|U^+\cap B|\leq|U\cap B|+s-1\leq r'-1$. Every vertex of $U^+\cap B$ has at most $m\leq(n+1)/(d+1)$ non-neighbors in $B$, including itself, by~\eqref{eq:few-miss}, and every vertex of $U^+\setminus B$ has at most $5\omega n$ non-neighbors in $B$ by Claim~\ref{claim:few-partition}~\ref{it:few-Amiss}. Together with Claim~\ref{claim:few-partition}~\ref{it:few-sizes}, this shows that at least
$$|B|-(r'-1)\frac{n+1}{d+1}-10d\omega n\geq\frac{n}{2(d+1)}>2\omega n$$
vertices of $B$ are adjacent to all vertices of $U^+$.

Now let the next vertex lie in $A_i$, so that $U^+\cap A_i=\emptyset$. If no vertex of $U^+\cap B$ is bad, then every vertex of $U^+$ has at most $5\omega n$ non-neighbors in $A_i$, by the definition of bad vertices and by Claim~\ref{claim:few-partition}~\ref{it:few-Amiss}. Hence, by Claim~\ref{claim:few-partition}~\ref{it:few-sizes} and $\omega\ll 1/(d+1)$, at least
$$|A_i|-10d\omega n\geq\frac{n}{2(d+1)}>2\omega n$$
vertices of $A_i$ are adjacent to all vertices of $U^+$.

Otherwise, some vertex of $U^+\cap B$ is bad. As $i\in I$, the second alternative for $U^+$ holds, so $U^+$ has exactly one bad vertex $v_0$, and $v_0\in B$. Since $v_0\in B$ is not in $A_i$, it has at least $4\omega n$ neighbors in $A^0_i$, and at most $\omega^2n\leq\omega n$ of them lie outside $A_i$, by Claim~\ref{claim:few-partition}~\ref{it:few-moved}. Therefore $v_0$ has at least $3\omega n$ neighbors in $A_i$. Each vertex of $U^+\setminus\{v_0\}$ lies outside $A_i$ and is not bad, so it has at most $\omega n/(4(d+1))$ non-neighbors in $A_i$. Thus at least $3\omega n-2d\omega n/(4(d+1))>2\omega n$ vertices of $A_i$ are adjacent to all vertices of $U^+$. This proves the claim.
\end{proof}

We obtain~\ref{G:extend-B} from Claim~\ref{claim:few-greedy} with $s=1$ and $I=\emptyset$, and~\ref{G:extend-A} with $s=0$ and $I=\{i\}$. Indeed, otherwise the vertices of $B$, or of $A_i$, which are adjacent to all vertices of $U$ would form a set $W$ with $|W|\leq\omega n$, contrary to the claim.

In Subsection~\ref{subsec:few-factor}, some copies of $K_{d+1}$ have $r'+1$ vertices in $B$. For them we need the following. If $r'\geq 2$ and $W\subseteq V$ with $|W|\leq\omega n$, then
\begin{equation}\label{eq:few-Kr}
G[B\setminus W]\text{ contains a copy of }K_{r'+1}\text{ with no bad vertex.}
\end{equation}
Indeed, by Claim~\ref{claim:few-greedy} with $U=\emptyset$, $I=\emptyset$ and $s=r'-1$, there are vertices $v_1,\dots,v_{r'-1}$ of $B'\setminus W$ which form a clique. Recall from~\eqref{eq:few-miss} that each $v_j$ has at most $m$ non-neighbors in $B$, including itself. Let $S$ be the set of common neighbors of $v_1,\dots,v_{r'-1}$ in $B\setminus W$ which are not bad. Then $S$ has at least $|B|-(r'-1)m-2\omega n\geq m-\nu n/4$ vertices, by Claim~\ref{claim:few-partition}~\ref{it:few-sizes} and~\ref{it:few-bad}. Hence $S$ spans an edge by Claim~\ref{claim:few-partition}~\ref{it:few-dense}. This edge and $v_1,\dots,v_{r'-1}$ form the copy.

\subsection{Clique factors in subsets of \texorpdfstring{$B$}{B}}\label{subsec:few-matchings}

In the last step of the proof of~\ref{G:factor}, we will need a $K_{r'}$-factor of the unused vertices of $B$. When $r'\geq 3$, this factor exists by Lemma~\ref{thm:GHH} (Claim~\ref{claim:few-factor}). When $r'=2$, the factor is a perfect matching. Here it exists unless the graph on these vertices splits into two components of odd size (Lemma~\ref{lem:matching-two}). If the graph splits in this way and $|B|\geq 2m-1$, Claim~\ref{claim:few-tutte} yields a path $vuw$ such that $v$ and $w$ have at most $\omega n$ common neighbors in $B$. In Subsection~\ref{subsec:few-factor}, we choose the last vertex $v'$ in $B$ of one copy of $K_{d+1}$ from a set of odd size, and the other vertices of this set need a perfect matching. The choice of $v'$ matters. For example, if the set induces the disjoint union of two cliques, one of odd and one of even size, then removing a vertex of the odd clique leaves a graph with a perfect matching, and removing a vertex of the even clique leaves two components of odd size. We use Claim~\ref{claim:few-odd} to choose $v'$.

\begin{claim}\label{claim:few-factor}
Let $r'\geq 3$, and let $U\subseteq B$ with $|U|=r'N'$ for an integer $N'\geq m-\omega n$. Then $G[U]$ has a $K_{r'}$-factor.
\end{claim}

\begin{proof}
We can apply Lemma~\ref{thm:GHH} to $G[U]$ with $t=r'$, and with $2(d+1)\omega$ and $\nu/4$ in place of $\alpha$ and $\gamma$, since $|U|\geq N'\geq n/(2(d+1))$ and $1/n\ll\omega\ll\nu\ll 1/(d+1)$. As $m\leq N'+\omega n$ and $\omega n\leq 2(d+1)\omega|U|$, we have, by~\eqref{eq:few-miss},
$$\delta(G[U])\geq|U|-m\geq\Big(1-\frac{1}{r'}-2(d+1)\omega\Big)|U|.$$
Every set $S\subseteq U$ of $N'$ vertices spans at least $\nu n^2/2\geq(\nu/4)|U|^2$ edges by Claim~\ref{claim:few-partition}~\ref{it:few-dense}, as $N'\geq m-\nu n/4$. Hence $G[U]$ has a $K_{r'}$-factor by Lemma~\ref{thm:GHH}.
\end{proof}

For $r'=2$, we need the following consequence of Tutte's theorem~\cite{Tut47} for graphs of large minimum degree.

\begin{lemma}\label{lem:matching-two}
Let $G$ be a graph on an even number $N$ of vertices with $\delta(G)\geq N/3$ and $\alpha(G)<\delta(G)$. If $G$ has no perfect matching, then $G$ has exactly two components $O_1$ and $O_2$, both of odd size. Moreover, $G[O_j\setminus\{u\}]$ has a perfect matching for every $j\in[2]$ and $u\in O_j$.
\end{lemma}

\begin{proof}
By Tutte's theorem, there is a set $S\subseteq V(G)$ such that $G-S$ has more than $|S|$ components with an odd number of vertices. Since $N$ is even, the number of such odd components has the same parity as $|S|$, so there are at least $|S|+2$ of them. Let $\rho=\delta(G)$. Every vertex of a component $O$ of $G-S$ has at least $\rho$ neighbors, all in $O\cup S$, so $|O|\geq\rho-|S|+1$. Suppose that $|S|\geq 1$. One vertex from each odd component gives an independent set, so $|S|+2\leq\alpha(G)<\rho$. Then
$$N\geq|S|+(|S|+2)(\rho-|S|+1)=3\rho+1+(|S|-1)(\rho-|S|-1)\geq 3\rho+1,$$
contrary to $3\rho\geq N$. Hence $S=\emptyset$, so $G$ has at least two odd components, and every component of $G$ has at least $\rho+1$ vertices. As $3\rho\geq N$, the graph $G$ has exactly two components $O_1$ and $O_2$, and both are odd.

Let $j\in[2]$ and $u\in O_j$. As $|O_{3-j}|\geq\rho+1$ and $3\rho\geq N$, we have $|O_j\setminus\{u\}|\leq N-\rho-2\leq 2\rho-2$, so every vertex of $O_j\setminus\{u\}$ has at least $\rho-1\geq|O_j\setminus\{u\}|/2$ neighbors in $O_j\setminus\{u\}$. Hence $G[O_j\setminus\{u\}]$ has a perfect matching by Lemma~\ref{lem:matching}~\ref{matching:d}.
\end{proof}

Lemma~\ref{lem:matching-two} implies the following for an odd number of vertices.

\begin{lemma}\label{lem:matching-odd}
Let $G$ be a graph on an odd number $N$ of vertices with $\delta(G)\geq N/3+1$ and $\alpha(G)<\delta(G)-1$. Let $U'$ be the set of vertices $v$ such that $G-v$ has a perfect matching. Then $|U'|\geq\delta(G)-1$, and any two vertices of $V(G)\setminus U'$ have at least $3\delta(G)-N-1$ common neighbors.
\end{lemma}

\begin{proof}
Let $\rho=\delta(G)-1$. We may assume that $U'\neq V(G)$. Let $v_0\notin U'$. The graph $G-v_0$ has $N-1$ vertices, minimum degree at least $\rho$, independence number less than $\rho$ and no perfect matching. Lemma~\ref{lem:matching-two} therefore applies, and $G-v_0$ has exactly two components $O_1$ and $O_2$ with the properties stated there. Each of them has more than $\rho$ vertices, as $G-v_0$ has minimum degree at least $\rho$. As $v_0$ has a neighbor, we may assume that it has a neighbor $w_0\in O_1$. Then $O_2\subseteq U'$, so $|U'|\geq\rho$. Indeed, for $v'\in O_2$, the edge $v_0w_0$ together with perfect matchings of $G[O_1\setminus\{w_0\}]$ and $G[O_2\setminus\{v'\}]$ is a perfect matching of $G-v'$ (see Figure~\ref{fig:parity}). In the same way, $O_1\subseteq U'$ if $v_0$ also has a neighbor in $O_2$.

\begin{figure}[ht]
\centering
\begin{tikzpicture}[scale=0.95]
\begin{scope}
\draw[part] (0,0) ellipse (1.05cm and 1.4cm);
\draw[part] (3,0) ellipse (1.05cm and 1.4cm);
\node at (-0.95,-1.45) {$O_1$};
\node at (3.95,-1.45) {$O_2$};
\node[vtx] (a1) at (-0.45,-0.8) {};
\node[vtx] (a2) at (0.45,-0.8) {};
\node[vtx] (a3) at (-0.45,-0.1) {};
\node[vtx] (a4) at (0.45,-0.1) {};
\node[vtx,label=left:{$w_0$}] (w0) at (0.25,0.8) {};
\node[vtx] (b1) at (2.55,-0.8) {};
\node[vtx] (b2) at (3.45,-0.8) {};
\node[vtx] (b3) at (2.55,-0.1) {};
\node[vtx] (b4) at (3.45,-0.1) {};
\node[vtx,label=right:{$v'$}] (v1) at (2.75,0.8) {};
\node[delvtx,label=above:{$v_0$}] (v0) at (1.5,1.9) {};
\draw (a1)--(a2) (a3)--(a4) (b1)--(b2) (b3)--(b4);
\draw[dashed] (v0)--(w0);
\end{scope}
\begin{scope}[xshift=6.4cm]
\draw[part] (0,0) ellipse (1.05cm and 1.4cm);
\draw[part] (3,0) ellipse (1.05cm and 1.4cm);
\node at (-0.95,-1.45) {$O_1$};
\node at (3.95,-1.45) {$O_2$};
\node[redvtx] (a1) at (-0.45,-0.8) {};
\node[redvtx] (a2) at (0.45,-0.8) {};
\node[redvtx] (a3) at (-0.45,-0.1) {};
\node[redvtx] (a4) at (0.45,-0.1) {};
\node[redvtx,label=left:{$w_0$}] (w0) at (0.25,0.8) {};
\node[redvtx] (b1) at (2.55,-0.8) {};
\node[redvtx] (b2) at (3.45,-0.8) {};
\node[redvtx] (b3) at (2.55,-0.1) {};
\node[redvtx] (b4) at (3.45,-0.1) {};
\node[delvtx,label=right:{$v'$}] (v1) at (2.75,0.8) {};
\node[redvtx,label=above:{$v_0$}] (v0) at (1.5,1.9) {};
\draw[rededge] (a1)--(a2) (a3)--(a4) (b1)--(b2) (b3)--(b4) (v0)--(w0);
\end{scope}
\end{tikzpicture}
\caption{The two odd components $O_1$ and $O_2$ of $G-v_0$ (left), and a perfect matching of $G-v'$ in red (right). On each side, the white vertex is deleted.}
\label{fig:parity}
\end{figure}
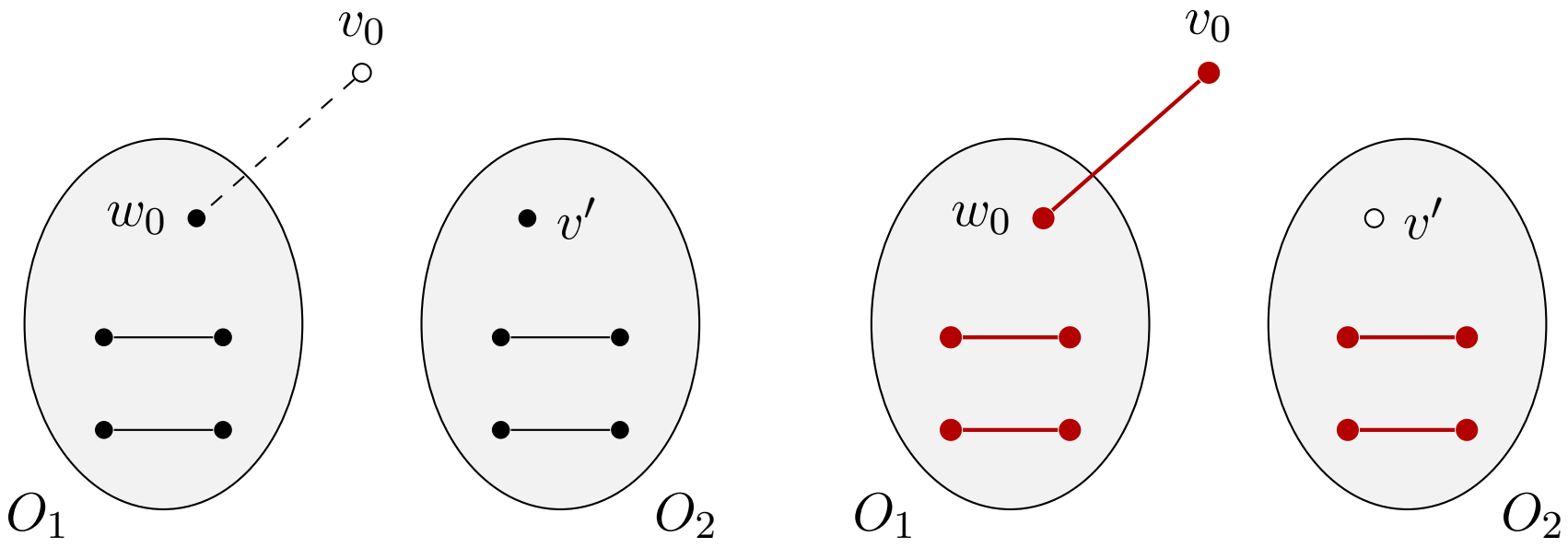

Now let $w\neq v_0$ be a vertex outside $U'$. Then $w\in O_1$ as $O_2\subseteq U'$. We have $O_1\not\subseteq U'$ as $w\in O_1\setminus U'$, and hence all neighbors of $v_0$ lie in $O_1$. As $|O_1|\leq N-1-\rho$ and the at least $\rho$ neighbors of $w$ in $G-v_0$ lie in $O_1$, the vertex $w$ has at most $N-1-2\rho$ non-neighbors in $O_1$, including itself. Hence the vertices $v_0$ and $w$ have at least $d(v_0)-(N-1-2\rho)\geq 3\rho-N+2$ common neighbors.
\end{proof}

\begin{claim}\label{claim:few-tutte}
Let $r'=2$ and $|B|\geq 2m-1$, and let $U\subseteq B'$ be a set of even size with $|B\setminus U|\leq\omega n$. If $G[U]$ has no perfect matching, then there are $u\in B$ and distinct $v,w\in N(u)\cap U$ with $|N(v)\cap N(w)\cap B|\leq\omega n$.
\end{claim}

\begin{proof}
Let $\rho=|U|/2-\omega n$. As $|U|\geq|B|-\omega n\geq 2m-1-\omega n$, we have $\delta(G[U])\geq|U|-m\geq\rho$ by~\eqref{eq:few-miss}. Moreover, $\rho\geq m-\nu n/4\geq n/(2(d+1))$ as $\omega\ll\nu\ll 1/(d+1)$. In particular, $3\rho\geq 2\rho+2\omega n=|U|$, and $\alpha(G[U])<\rho$ by Claim~\ref{claim:few-partition}~\ref{it:few-dense}. Thus Lemma~\ref{lem:matching-two} applies to $G[U]$ with $N=|U|$, and $G[U]$ has exactly two components $O_1$ and $O_2$.

Let $B_1$ be the set of vertices of $B$ with a neighbor in $O_1$. Every vertex of $O_1$ has a neighbor in $O_1$, as $\rho>0$, and so lies in $B_1$. Moreover, a vertex of $O_1$ is nonadjacent to all vertices of $B\setminus B_1$, so $|B\setminus B_1|\leq m-1$ by~\eqref{eq:few-miss}, and $|B_1|\geq m$ as $|B|\geq 2m-1$. Let $w$ be a vertex of $O_2$. Then $w$ has no neighbor in $O_1$, so $w\notin B_1$. It has a neighbor $u\in B_1$ by~\eqref{eq:few-miss}, as $|B_1|\geq m$. Let $v\in O_1$ be a neighbor of $u$. A common neighbor of $v$ and $w$ in $B$ does not lie in $U$, as $O_1$ and $O_2$ are distinct components of $G[U]$. Therefore $|N(v)\cap N(w)\cap B|\leq|B\setminus U|\leq\omega n$. This proves the claim.
\end{proof}

\begin{claim}\label{claim:few-odd}
Let $r'=2$, and let $U\subseteq B$ be a set of size $2N'+1$ with $N'\geq m-\omega n$. Let $U'$ be the set of vertices $v'\in U$ such that $G[U\setminus\{v'\}]$ has a perfect matching. Then $|U'|>n/(2(d+1))$, and any two vertices of $U\setminus U'$ have at least $n/(2(d+1))$ common neighbors in $U$.
\end{claim}

\begin{proof}
Let $\rho=\delta(G[U])-1$, so that $\rho\geq|U|-m-1\geq N'-\omega n$ by~\eqref{eq:few-miss}. As $N'\geq m-\omega n$ and $\omega\ll\nu,1/(d+1)$, we have $3\rho\geq|U|$ and $\rho\geq m-\nu n/4$, so $\alpha(G[U])<\rho$ by Claim~\ref{claim:few-partition}~\ref{it:few-dense}. Lemma~\ref{lem:matching-odd} now implies that $|U'|\geq\rho>n/(2(d+1))$, and any two vertices of $U\setminus U'$ have at least $3(\rho+1)-|U|-1\geq N'-3\omega n\geq n/(2(d+1))$ common neighbors in $U$.
\end{proof}

\subsection{A clique factor of \texorpdfstring{$G-D$}{G-D}}\label{subsec:few-factor}
Let $N$ and $f_1,\dots,f_\ell,f_B$ be as in~\ref{G:factor}, and write $f=f_1+\dots+f_\ell+f_B$, so that $n=(d+1)N+f$ and $f\leq\mu n\leq\omega^3n$. We use the letters $a$ and $b$ for elements of $[\ell]\cup\{B\}$. We also write $A_B=B$. In this notation, the size condition~\eqref{eq:few-size} says that $N+f_a\geq\min\{m,|A_a|\}$ for every $a\in[\ell]$, and also for $a=B$ if $r'=1$.

We call a copy of $K_{d+1}$ in $G$ \emph{balanced} if it has one vertex in each $A_i$ and $r'$ vertices in $B$. Most copies of $K_{d+1}$ in the factor will be balanced. Let $\mathcal{J}$ be the set of $a\in[\ell]\cup\{B\}$ such that every balanced copy has exactly one vertex in $A_a$, that is, $\mathcal{J}=[\ell]$ if $r'\geq 2$ and $\mathcal{J}=[\ell]\cup\{B\}$ if $r'=1$. Let
$$c_i=|A_i|-N-f_i\quad\text{for }i\leq\ell\qquad\text{and}\qquad c_B=|B|-r'N-f_B.$$
Thus $c_a$ is the number of vertices left in $A_a$ after deleting $f_a$ vertices, minus the number of vertices that $N$ balanced copies of $K_{d+1}$ would use in $A_a$. Let $p_a=\max\{c_a,0\}$ for $a\in[\ell]\cup\{B\}$. For $a\in\mathcal{J}$, the size condition~\eqref{eq:few-size} of~\ref{G:factor} implies $c_a\leq|A_a|-\min\{m,|A_a|\}=\max\{|A_a|-m,0\}$. Hence
\begin{equation}\label{eq:few-pt}
p_a\leq\max\{|A_a|-m,0\}\quad\text{for every }a\in\mathcal{J}.
\end{equation}
As $|B|+\sum_{i\leq\ell}|A_i|=n=(d+1)N+f$, we have
\begin{equation}\label{eq:few-sumdelta}
c_B+\sum_{i\leq\ell}c_i=0.
\end{equation}

\begin{figure}[ht]
\centering
\begin{tikzpicture}[scale=1]
\draw[part] (0,0) rectangle (1.8,3.6);
\draw[part] (2.3,0) rectangle (4.1,3.6);
\draw[part] (4.6,0) rectangle (7.6,3.6);
\node at (0.9,-0.35) {$A_1$};
\node at (3.2,-0.35) {$A_2$};
\node at (6.1,-0.35) {$B$};
\node[vtx] (b1) at (0.9,3.0) {};
\node[vtx] (b2) at (3.2,2.2) {};
\node[vtx] (b3) at (5.4,3.1) {};
\node[vtx] (b4) at (6.8,2.3) {};
\draw (b1)--(b2) (b1)--(b3) (b1)--(b4) (b2)--(b3) (b2)--(b4) (b3)--(b4);
\node[redvtx] (s1) at (0.5,0.5) {};
\node[redvtx] (s2) at (1.3,1.4) {};
\node[redvtx] (s3) at (3.2,0.7) {};
\node[redvtx] (s4) at (6.1,0.9) {};
\draw[rededge] (s1)--(s2) (s1)--(s3) (s1)--(s4) (s2)--(s3) (s2)--(s4) (s3)--(s4);
\end{tikzpicture}
\caption{The sets $A_1$, $A_2$ and $B$ for $d=3$ and $\ell=2$, with a balanced copy of $K_4$ (black) and a $(1,B)$-copy (red).}
\label{fig:ab-copy}
\end{figure}
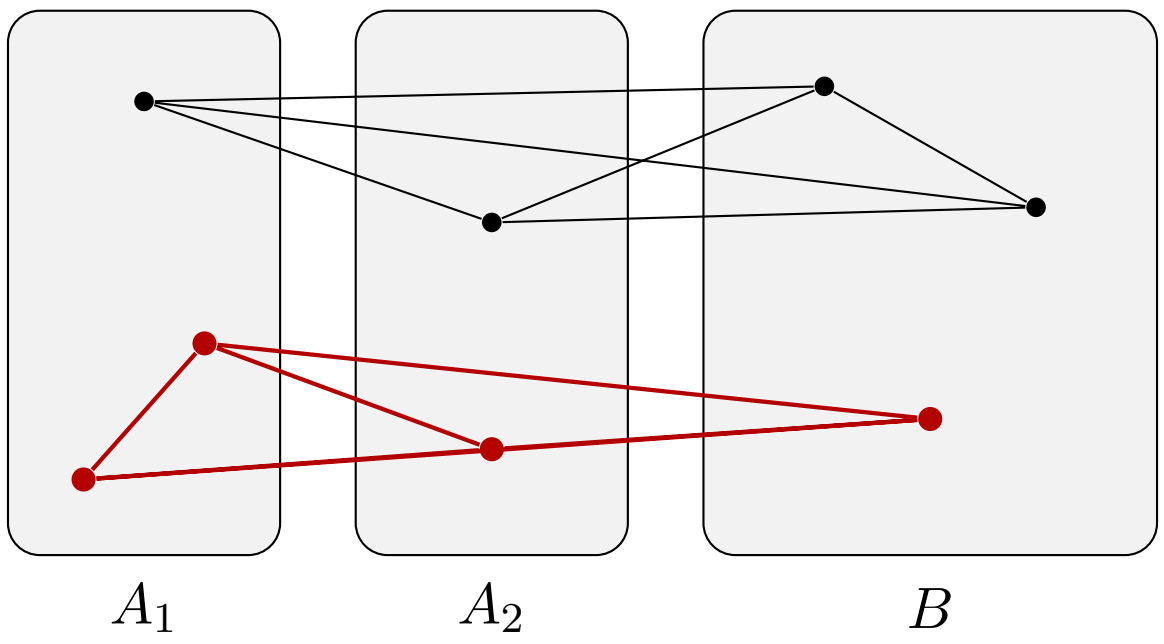

To remove the differences $c_a$, we use copies of $K_{d+1}$ of the following kind. For distinct $a,b\in[\ell]\cup\{B\}$, we call a copy of $K_{d+1}$ in $G$ an \emph{$(a,b)$-copy} if it has one vertex more than a balanced copy in $A_a$, one vertex fewer in $A_b$, and as many vertices as a balanced copy in each remaining set among $A_1,\dots,A_\ell,B$ (see Figure~\ref{fig:ab-copy}). Thus it has two vertices in $A_a$ when $a\in[\ell]$ and none in $A_b$ when $b\in[\ell]$. It has $r'+1$ vertices in $B$ when $a=B$, and $r'-1$ vertices in $B$ when $b=B$.

The proof of~\ref{G:factor} has five steps.
\begin{enumerate}[label=\upshape\arabic*.,nosep]
\item We reserve matchings for the $(a,b)$-copies. If $r'=2$, we may also reserve some vertices of one copy of $K_{d+1}$ in $G$, which we complete in Step 4. We call it the \emph{parity copy}. The reserved vertices form the set $W_0$. We fix a vertex set $D$ as in~\ref{G:factor} only after this step, so $W_0$ does not depend on $D$.
\item We choose a balanced copy of $K_{d+1}$ for each bad vertex of $B$ outside $W_0\cup D$.
\item We choose the $(a,b)$-copies.
\item If $r'=2$, we complete the parity copy, so that the unused vertices of $B$ have a perfect matching.
\item We cover the rest of $G-D$.
\end{enumerate}

The next claim gives the pairs $(a,b)$ for which we choose an $(a,b)$-copy.

\begin{claim}\label{claim:few-L}
There is a sequence $\mathcal{L}$ of pairs $(a_1,b_1),\dots,(a_{j^*},b_{j^*})$ of elements of $[\ell]\cup\{B\}$, where $a_j\neq b_j$ for every $j$ and a pair may occur several times, with
\begin{equation}\label{eq:few-jstar}
j^*\leq 3(d+1)\omega^2n
\end{equation}
and with the following properties.
\begin{enumerate}[label=\upshape(K\arabic*)]
\item\label{it:few-L-diff} $|\{j:a_j=a\}|-|\{j:b_j=a\}|=c_a$ for every $a\in[\ell]\cup\{B\}$.
\item\label{it:few-L-first} $|\{j:a_j=a\}|=p_a$ for every $a\in\mathcal{J}$.
\end{enumerate}
Moreover, if $r'\geq 2$, then every pair of $\mathcal{L}$ is $(i,B)$ or $(B,i)$ for some $i\leq\ell$.
\end{claim}

\begin{proof}
Let $q_a=\max\{-c_a,0\}$ for $a\in[\ell]\cup\{B\}$.
\begin{itemize}
\item If $r'\geq 2$, then $\mathcal{L}$ consists of the pair $(i,B)$ taken $p_i$ times and the pair $(B,i)$ taken $q_i$ times, for every $i\leq\ell$. Here $B$ is a first entry $\sum_iq_i$ times and a second entry $\sum_ip_i$ times, and $\sum_iq_i-\sum_ip_i=c_B$ by~\eqref{eq:few-sumdelta}.
\item If $r'=1$, then $\sum_ap_a=\sum_aq_a=:j^*$ by~\eqref{eq:few-sumdelta}. Let $a_1,\dots,a_{j^*}$ be a sequence in which each $a$ appears exactly $p_a$ times, and $b_1,\dots,b_{j^*}$ a sequence in which each $b$ appears exactly $q_b$ times. Since $p_a\geq 1$ implies $q_a=0$, we have $a_j\neq b_j$ for every $j$.
\end{itemize}
It remains to bound $j^*$. If $r'\geq 2$, then $j^*=\sum_{i\leq\ell}(p_i+q_i)$. If $r'=1$, then $j^*=q_B+\sum_{i\leq\ell}q_i$ and $q_B=\max\{\sum_{i\leq\ell}c_i,0\}\leq\sum_{i\leq\ell}p_i$ by~\eqref{eq:few-sumdelta}. Thus in both cases $j^*\leq\sum_{i\leq\ell}|c_i|$, and~\eqref{eq:few-jstar} follows from Claim~\ref{claim:few-partition}~\ref{it:few-sizes}, as $|c_i|\leq\big||A_i|-m\big|+|m-N|+f_i$, $0\leq m-N\leq f+1$ and $f\leq\mu n$. This proves the claim.
\end{proof}

\parhead{Step 1: reserving vertices.}
If $a\in\mathcal{J}$, then an $(a,b)$-copy has exactly two vertices in $A_a$, and they are adjacent. For every $a\in\mathcal{J}$ with $p_a\geq 1$, we first reserve a matching for these pairs. We do this before $D$ is fixed, as otherwise $D$ might contain an end of every edge inside $A_a$. Fix such an $a$. Let $G_a=G[A_a]$ if $a\in[\ell]$, and recall that $G_B$ is defined before Claim~\ref{claim:few-partition}. Then
$$p_a\leq|A_a|-m\leq\delta(G_a)\qquad\text{and}\qquad 2p_a\leq 2j^*\leq\frac{n}{2(d+1)}\leq|A_a|.$$
The first holds by~\eqref{eq:few-pt}, as $p_a\geq 1$, and by Claim~\ref{claim:few-partition}~\ref{it:few-Gmin}. The second holds by~\ref{it:few-L-first}, \eqref{eq:few-jstar} and Claim~\ref{claim:few-partition}~\ref{it:few-sizes}. Hence, by Lemma~\ref{lem:matching}~\ref{matching:d}, the graph $G_a$ has a matching $\mathcal{M}_a$ with $p_a$ edges, and we reserve its vertices. This is the first of the two places, described in Section~\ref{sec:outline-b}, where we need the exact minimum degree, as~\ref{it:few-Gmin} comes from~\eqref{eq:few-miss}. Note that every edge of $\mathcal{M}_B$ has at most one bad end, as $G_B$ has no edge between two bad vertices. For all other $a$, we let $\mathcal{M}_a$ be empty for now.

If $r'\neq 2$, there is no parity copy. Now let $r'=2$, so that $\ell=d-1$ and only the matchings $\mathcal{M}_i$ with $i\leq\ell$ are reserved. In Step 5, the unused vertices of $B$ need a perfect matching. By Lemma~\ref{lem:matching-two}, such a matching exists unless these vertices span exactly two components, both of odd size. When $|B|\geq 2m-1$, Claim~\ref{claim:few-tutte}, whose proof is the second place where we need the exact minimum degree, gives a vertex of $B$ adjacent to both components. We therefore reserve some vertices of the parity copy now, so that neither $D$ nor the copies chosen in Steps~2 and~3 contain them. We use one of the following two types of parity copy. If neither applies, there is no parity copy, and we will see in Step 5 that none is needed.
\begin{enumerate}[label=\upshape(R\arabic*)]
\item\label{it:few-R1} There is an $i\in[\ell]$ with $|A_i|>m$. The parity copy is an $(i,B)$-copy. As $r'=2$, it has exactly one vertex in $B$, and its two vertices in $A_i$ will be the ends of an edge $uu'$ of $\mathcal{M}_i$. If $p_i\geq 1$, we take any edge $uu'$ of $\mathcal{M}_i$. If $p_i=0$, then $\mathcal{M}_i$ is empty, and $\delta(G[A_i])\geq|A_i|-m\geq 1$ by Claim~\ref{claim:few-partition}~\ref{it:few-Gmin}, so $G[A_i]$ has an edge $uu'$. In this case, we reserve $u$ and $u'$, let $\mathcal{M}_i=\{uu'\}$, and add the pairs $(i,B)$ and $(B,i)$ to $\mathcal{L}$. This does not change the differences in~\ref{it:few-L-diff}. In both cases, exactly $|\mathcal{M}_i|\geq 1$ pairs of $\mathcal{L}$ have $i$ as their first entry, and these pairs are $(i,B)$, as $r'=2$. The parity copy is used for one of these pairs.
\item\label{it:few-R2} Every set $A_i$ has at most $m$ vertices, and there are $u\in B$ and distinct $v,w\in N(u)\cap B'$ with $|N(v)\cap N(w)\cap B|\leq\omega n$. The parity copy is a balanced copy whose two vertices in $B$ are $u$ and one of $v$ and $w$. We will see in Step 4 that one of them can be the second vertex of the parity copy in $B$. As $p_i=0$ for every $i\leq\ell$ by~\eqref{eq:few-pt}, no vertex is reserved yet, and we reserve $u$, $v$ and $w$.
\end{enumerate}
The set $W_0$ of all vertices reserved so far has at most $2j^*+3\leq\omega n/2$ vertices by~\eqref{eq:few-jstar}. From now on, let $D\subseteq V\setminus W_0$ be as in~\ref{G:factor}.

At every moment, let $W$ be the set of vertices of $G$ which are already used or reserved, together with $D$. We will apply Claim~\ref{claim:few-greedy} and~\eqref{eq:few-Kr} with this set $W$, so we need $|W|\leq\omega n$. Before Step 5, we choose at most one copy of $K_{d+1}$ for each bad vertex and one for each of the original $j^*$ pairs of $\mathcal{L}$. We also choose at most two further copies, for the two pairs that~\ref{it:few-R1} may add to $\mathcal{L}$ or for the parity copy of~\ref{it:few-R2}. Moreover, all reserved vertices lie in these copies, except one vertex of $\{v,w\}$ in~\ref{it:few-R2}. Therefore, by Claim~\ref{claim:few-partition}~\ref{it:few-bad} and~\eqref{eq:few-jstar},
\begin{equation}\label{eq:few-used}
|W|\leq\omega^3n+(d+1)\Big(\frac{\omega n}{4(d+1)}+3(d+1)\omega^2n+2\Big)+1\leq\omega n
\end{equation}
at every moment before Step 5, as $1/n\ll\omega\ll 1/(d+1)$.

\parhead{Step 2: covering bad vertices.}
As long as there is a bad vertex $v\in B\setminus W$, we choose a balanced copy of $K_{d+1}$ containing $v$, as in~\cite[Lemma~6.14]{GHH23}. We can do this by Claim~\ref{claim:few-greedy} with $U=\{v\}$, $s=r'-1$ and $I=[\ell]$. After this step, every bad vertex of $B$ lies in $W$.

\parhead{Step 3: choosing the $(a,b)$-copies.}
In case~\ref{it:few-R1}, the parity copy is the copy of one pair $(i,B)$. For each other pair $(a,b)$ of $\mathcal{L}$, we choose an $(a,b)$-copy as follows. If $a\in\mathcal{J}$, we let $T$ be an edge of $\mathcal{M}_a$ which we have not used before and which is not the edge $uu'$ of~\ref{it:few-R1}. If $a=B$ and $r'\geq 2$, we let $T$ be a copy of $K_{r'+1}$ given by~\eqref{eq:few-Kr}. In each case, $T$ has one vertex more in $A_a$ than a balanced copy. We apply Claim~\ref{claim:few-greedy} with $U=T$, $I=[\ell]\setminus\{a,b\}$ and
$$s=\begin{cases}0&\text{if }a=B,\\ r'-1&\text{if }a\in[\ell]\text{ and }b=B,\\ r'&\text{otherwise.}\end{cases}$$
 It is easy to check that $T$ and the $s+|I|$ vertices given by the claim form an $(a,b)$-copy. For every $a\in\mathcal{J}$, exactly $|\mathcal{M}_a|$ pairs of $\mathcal{L}$ have $a$ as their first entry. Every edge of $\mathcal{M}_a$ is therefore used by exactly one of these copies or by the parity copy.

We now count the vertices left for Step 5. After Step 3, all copies of $K_{d+1}$ chosen before Step 5 are fixed, except that the parity copy, if there is one, is not yet completed. Let $N_0$ be the number of these copies, including the parity copy, and set $N'=N-N_0$. The number of $(a,b)$-copies among them minus the number of $(b,a)$-copies, summed over all $b$, is $c_a$ for each $a\in[\ell]\cup\{B\}$ by~\ref{it:few-L-diff}. Thus these copies use $c_a$ more vertices of $A_a$ than $N_0$ balanced copies would use. For $i\leq\ell$, let $A^*_i$ be the set of vertices of $A_i\setminus D$ which are not used once the parity copy is completed, and let $B^*$ be the set of such vertices of $B\setminus D$. We have
$$|A^*_i|=|A_i|-f_i-N_0-c_i=N'\quad\text{for every }i\leq\ell\qquad\text{and}\qquad|B^*|=|B|-f_B-r'N_0-c_B=r'N'.$$

The $N_0$ copies have $(d+1)N_0\leq|W|\leq\omega n$ vertices once the parity copy is completed, by~\eqref{eq:few-used}. Moreover, $N\geq(n-\omega^3n)/(d+1)$ and $(d+1)m\leq n+1$. Therefore
\begin{equation}\label{eq:few-Nprime}
N'\geq m-\omega n\geq\frac{n}{2(d+1)}.
\end{equation}

\parhead{Step 4: completing the parity copy.}
Suppose that $r'=2$ and that there is a parity copy. It needs exactly one more vertex $v'$ of $B$, and we choose $v'$ so that the unused vertices of $B$ have a perfect matching. Let
$$U^\circ=\begin{cases}B\setminus W&\text{in~\ref{it:few-R1}},\\(B\setminus W)\cup\{v,w\}&\text{in~\ref{it:few-R2}}.\end{cases}$$ Recall that every bad vertex of $B$ lies in $W$ after Step 2, and that $v$ and $w$ are not bad. Hence $U^\circ$ contains no bad vertex. We will choose $v'$ in $U^\circ$. Then $B^*=U^\circ\setminus\{v'\}$, so $|U^\circ|=2N'+1$. Let $U'$ be the set of vertices $v'\in U^\circ$ such that $G[U^\circ\setminus\{v'\}]$ has a perfect matching. We apply Claim~\ref{claim:few-odd} with $U=U^\circ$, as $N'\geq m-\omega n$ by~\eqref{eq:few-Nprime}. Thus $|U'|>n/(2(d+1))$, and any two distinct vertices of $U^\circ\setminus U'$ have at least $n/(2(d+1))$ common neighbors in $U^\circ$.

In~\ref{it:few-R1}, at most $10\omega n<n/(2(d+1))$ vertices of $B$ are nonadjacent to $u$ or to $u'$ by Claim~\ref{claim:few-partition}~\ref{it:few-Amiss}, so we can choose $v'\in U'$ adjacent to $u$ and $u'$. In~\ref{it:few-R2}, the vertices $v$ and $w$ have at most $\omega n<n/(2(d+1))$ common neighbors in $B$, so one of them lies in $U'$. We choose $v'\in\{v,w\}\cap U'$. Then the other vertex of $\{v,w\}$ lies in $B^*$.

As $v'$ is not bad, we complete the parity copy by Claim~\ref{claim:few-greedy} with $s=0$. We take
$$(U,I)=\begin{cases}(\{u,u',v'\},[\ell]\setminus\{i\})&\text{in~\ref{it:few-R1}},\\(\{u,v'\},[\ell])&\text{in~\ref{it:few-R2}}.\end{cases}$$

\parhead{Step 5: covering the rest.}
We find a $K_{r'}$-factor of $G[B^*]$ and extend it to the sets $A^*_i$ by Lemma~\ref{lem:extend-factor}. After Step 4, $B^*$ contains no bad vertex, as every bad vertex of $B$ lies in $W$ after Step 2, and $v$ and $w$ of~\ref{it:few-R2} are not bad.

We now show that $G[B^*]$ has a $K_{r'}$-factor. If $r'=1$, this is trivial. If $r'\geq 3$, this is Claim~\ref{claim:few-factor}, by~\eqref{eq:few-Nprime}. It remains to treat $r'=2$. If there is a parity copy, then $B^*=U^\circ\setminus\{v'\}$, and $G[B^*]$ has a perfect matching by the choice of $v'$. Otherwise~\ref{it:few-R1} does not hold, and so every set $A_i$ with $i\leq\ell=d-1$ has at most $m$ vertices. Thus
$$|B|\geq n-(d-1)m\geq 2m-1,\qquad|B^*|=2N'\qquad\text{and}\qquad|B\setminus B^*|\leq\omega n,$$
by $(d+1)m\leq n+1$ and~\eqref{eq:few-used}. These are the conditions of Claim~\ref{claim:few-tutte} with $U=B^*$. If $G[B^*]$ had no perfect matching, the claim would show that~\ref{it:few-R2} holds, a contradiction.

In all cases, $G[B^*]$ has a $K_{r'}$-factor with $N'$ cliques. As $B^*$ contains no bad vertex, every vertex of $B^*$ has at most $5\omega n$ non-neighbors in $A^*_i$ for all $i$. Every vertex of $A^*_i$ has at most $5\omega n$ non-neighbors in $B^*$ and in $A^*_j$ for $j\neq i$, by Claim~\ref{claim:few-partition}~\ref{it:few-Amiss}. We have $5\omega n<N'/(2(d+1))$ by~\eqref{eq:few-Nprime} and $\omega\ll 1/(d+1)$, and so we can apply Lemma~\ref{lem:extend-factor} with $t=r'$, with $N'$ in place of $N$, and with $V_0=B^*$ and $V_i=A^*_i$. We obtain a $K_{d+1}$-factor of $G[A^*_1\cup\dots\cup A^*_\ell\cup B^*]$ with $N'$ copies of $K_{d+1}$. Together with the $N_0$ copies chosen before, these $N'$ copies form a $K_{d+1}$-factor of $G-D$, as they are disjoint, $N'+N_0=N$ and $(d+1)N=n-|D|$. This proves~\ref{G:factor} and completes the proof of Lemma~\ref{lem:few-G}.
\qed

\clearpage
\parttitle{Part II. Graphs of large maximum degree}

\section{Outline of Part~II}\label{sec:outline-l}

Let $H$ and $F$ be as in Theorem~\ref{thm:main}. We write $V=V(F)$, $d_1=\Delta(H)$ and $d_2=\Delta(F)$, so that $d_1d_2\leq(1-\eps)n$. A bijection $\pi:V(H)\to V$ places each vertex $x$ at $\pi(x)$, and we call an edge $xy$ of $H$ a conflict if $\pi(x)\pi(y)$ is an edge of $F$. We fix the images of most vertices in a bounded number of random rounds, as in the R\"odl nibble~\cite{Rod85}. Then we place the remaining small fraction of the vertices by rotations of three images, as Kaul, Kostochka and Yu~\cite{KKY08} do. The main new idea is that in each round every vertex which is not yet fixed becomes fixed with exactly the same probability, while no conflict arises among the fixed vertices. 

\begin{figure}[ht]
\centering
\tikzset{gedge/.style={green!50!black,thick},
  vset/.style={draw=black!55,fill=black!10},
  cone/.style={fill=green!50!black,fill opacity=0.13,draw=none}}
\begin{tikzpicture}[scale=0.85]
\draw[part] (-0.15,-0.1) rectangle (1.15,3.9);
\draw[part] (1.85,-0.1) rectangle (3.45,3.9);
\node at (0.5,-0.45) {$V(H)$};
\node at (2.65,-0.45) {$V$};
\node[redvtx] (r1) at (0.2,3.3) {};
\node[redvtx] (r2) at (0.2,2.7) {};
\node[redvtx] (r3) at (0.2,2.1) {};
\node[redvtx] (r4) at (0.2,1.2) {};
\node[redvtx] (r5) at (0.2,0.4) {};
\node[vtx,label=above:{$z$}] (w1) at (0.85,2.7) {};
\node[vtx] (w2) at (0.85,0.8) {};
\draw (w1)--(r1) (w1)--(r2) (w1)--(r3) (w2)--(r4) (w2)--(r5);
\node[vtx,label=above:{$\pi(z)$}] (y1) at (2.2,2.7) {};
\node[vtx] (y2) at (2.2,0.8) {};
\node[vtx,label=right:{$u$}] (u) at (2.8,1.75) {};
\draw[fedge] (u)--(y1) (u)--(y2);
\draw[dashed] (w1)--(y1) (w2)--(y2);
\node at (1.65,-1.05) {(a)};
\end{tikzpicture}\hfill
\begin{tikzpicture}[scale=0.85]
\draw[part] (-0.65,-0.1) rectangle (1.1,3.9);
\draw[part] (1.9,-0.1) rectangle (4.25,3.9);
\node at (0.22,-0.45) {$V(H)$};
\node at (3.07,-0.45) {$V$};
\fill[cone] (0.5,3.25)--(2.36,2.85)--(2.36,0.75)--cycle;
\fill[cone] (2.5,3.25)--(0.64,2.25)--(0.64,0.15)--cycle;
\draw[vset] (0.36,1.8) ellipse (0.3 and 1.05);
\draw[vset] (0.64,1.2) ellipse (0.3 and 1.05);
\draw[black!55] (0.36,1.8) ellipse (0.3 and 1.05);
\draw[vset] (2.36,1.8) ellipse (0.3 and 1.05);
\node[vtx,label=above:{$x$}] (x) at (0.5,3.25) {};
\node[vtx,label=above:{$u$}] (u) at (2.5,3.25) {};
\node[vtx,label={[label distance=10pt]left:{$z$}}] (z) at (0.5,1.5) {};
\node[vtx,label={[label distance=6pt]right:{$\pi(z)$}}] (pz) at (2.4,1.5) {};
\node[vtx,black!45] (a1) at (0.3,2.45) {};
\node[vtx,black!45] (b1) at (2.3,2.45) {};
\node[vtx,black!45] (a2) at (0.3,1.0) {};
\node[vtx,black!45] (b2) at (2.3,1.0) {};
\draw[dashed,black!45] (a1)--(b1) (a2)--(b2);
\draw[dashed] (x)--(u) (z)--(pz);
\draw[gedge] (x)--(pz) (z)--(u);
\node at (1.8,-1.05) {(b)};
\end{tikzpicture}\hfill
\begin{tikzpicture}[scale=0.85]
\draw[part] (-0.65,-0.1) rectangle (1.1,3.9);
\draw[part] (1.9,-0.1) rectangle (4.25,3.9);
\node at (0.22,-0.45) {$V(H)$};
\node at (3.07,-0.45) {$V$};
\fill[cone] (0.5,3.25)--(2.5,2.55)--(2.5,1.65)--cycle;
\fill[cone] (2.5,3.25)--(0.5,1.1)--(0.5,0.2)--cycle;
\draw[vset] (0.5,2.1) ellipse (0.33 and 0.45);
\draw[vset] (2.5,2.1) ellipse (0.33 and 0.45);
\draw[vset] (0.5,0.65) ellipse (0.33 and 0.45);
\draw[vset] (2.5,0.65) ellipse (0.33 and 0.45);
\node[vtx,label=above:{$x$}] (x) at (0.5,3.25) {};
\node[vtx,label=above:{$u$}] (u) at (2.5,3.25) {};
\node[vtx,label={[label distance=8pt]left:{$z_1$}}] (z1) at (0.5,2.1) {};
\node[vtx,label={[label distance=8pt]right:{$\pi(z_1)$}}] (pz1) at (2.5,2.1) {};
\node[vtx,label={[label distance=8pt]left:{$z_2$}}] (z2) at (0.5,0.65) {};
\node[vtx,label={[label distance=8pt]right:{$\pi(z_2)$}}] (pz2) at (2.5,0.65) {};
\draw[dashed] (x)--(u) (z1)--(pz1) (z2)--(pz2);
\draw[gedge] (x)--(pz1) (z1)--(pz2) (z2)--(u);
\node at (1.8,-1.05) {(c)};
\end{tikzpicture}
\caption{(a) The red vertices cannot be placed at the vertex $u\in V$. (b) The swap of Sauer and Spencer and (c) the rotation of Kaul, Kostochka and Yu, for a vertex $x$ in a conflict and $u=\pi(x)$. A green edge $yw$ means that $y$ can be placed at $w$, and the green cones join $x$ to the vertices at which it can be placed and $u$ to the vertices that can be placed at it. In all figures that show $H$ and $F$, dashed lines join a vertex to its image, the edges of $H$ are black and those of $F$ are blue.}
\label{fig:count}
\end{figure}
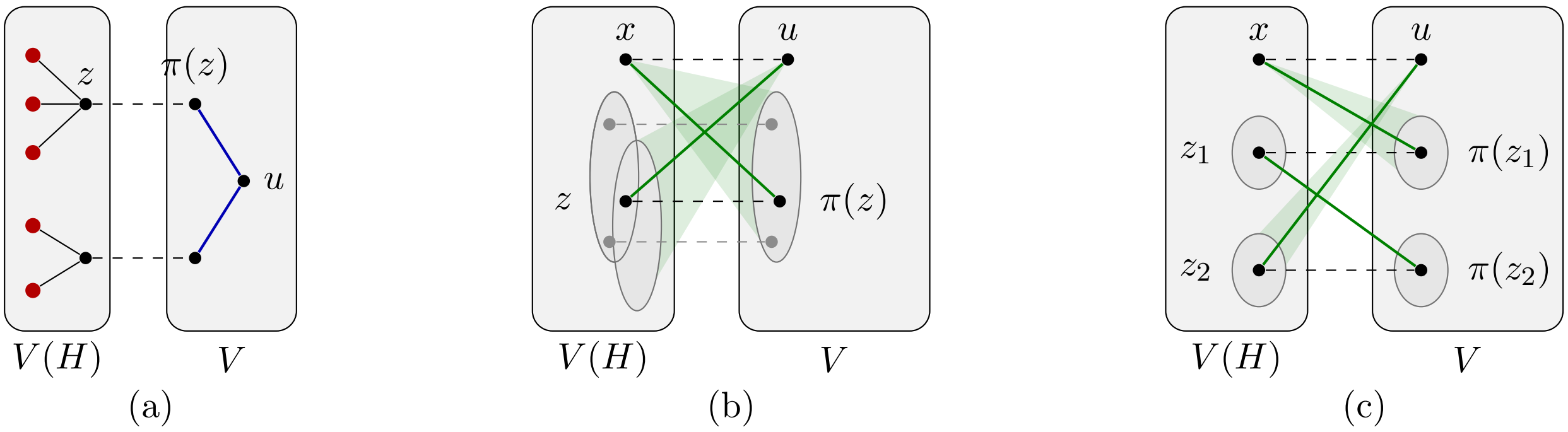

For a bijection $\pi$, we say that a vertex $x$ can be placed at $u\in V$ if no neighbor of $x$ is placed by $\pi$ at a neighbor of $u$. The bipartite graph of these pairs $xu$ has minimum degree at least $\eps n$. Indeed, at most $d_2$ vertices are placed at neighbors of $u$, and each of them has at most $d_1$ neighbors. Hence all but at most $d_1d_2\leq(1-\eps)n$ vertices can be placed at $u$ (see Figure~\ref{fig:count}(a)). In the same way, there are at least $\eps n$ vertices of $V$ at which a given vertex can be placed. The bijection $\pi$ is a packing exactly when every pair $x\pi(x)$ is an edge of this graph. But this graph depends on $\pi$.

For a vertex $x$ in a conflict, consider the vertices $z$ such that $x$ can be placed at $\pi(z)$, and the vertices $z$ which can be placed at $\pi(x)$. If $\eps>1/2$, then each of these two sets has more than $n/2$ vertices. A slightly finer count then yields a vertex $z$ in both such that the swap of the images of $x$ and $z$ reduces the number of conflicts (Figure~\ref{fig:count}(b)). This is the proof of Sauer and Spencer~\cite{SS78}.

For small $\eps$, the two sets may have only about $\eps n$ vertices each, and then they need not meet. Kaul, Kostochka and Yu~\cite{KKY08} also rotate three images, so that $x$ goes to $\pi(z_1)$, $z_1$ to $\pi(z_2)$ and $z_2$ to $\pi(x)$ (Figure~\ref{fig:count}(c)). For this we need that some $z_1$ in the first set can be placed at $\pi(z_2)$ for some $z_2$ in the second. A random bipartite graph of density $\eps$ typically has such an edge between any two sets of $\eps n$ vertices. But we know only the minimum degree of our graph, and, more crucially, the graph can change with every swap and every rotation.

The plan is to fix the images of most vertices first, at random. This does not improve the counting bound illustrated in Figure~\ref{fig:count}(a) for the remaining vertices. But then, whatever the images of the remaining vertices, the fixed vertices alone decide whether $x$ can be placed at $u$, apart from a small fraction of the pairs $xu$.

Suppose that the images of the vertices of a set $A$ are fixed and that no conflict has both endpoints in $A$. At the start $A=\emptyset$. Let $X=V(H)\setminus A$ be the set of vertices which are not yet fixed, and let $U=\pi(X)$ and $h=|X|$. The \emph{candidacy graph} $L$ is the bipartite graph with parts $X$ and $U$ whose edges are the pairs $xu$ such that no neighbor of $x$ in $A$ is placed at a neighbor of $u$. It does not depend on how we place the vertices of $X$. For a bijection $\varphi:X\to U$, let $L_\varphi$ be the subgraph of $L$ of the pairs $xu$ such that $x$ can be placed at $u$ when $\varphi$ places the vertices of $X$. We choose the outcome of each round so that the following two properties hold.
\begin{enumerate}[label=\upshape(P\arabic*)]
\item\label{item:out-P1} For every bijection $\varphi:X\to U$, every vertex has degree at least $\eps h/2$ in $L_\varphi$.
\item\label{item:out-P2} For all $S\subseteq X$ and $T\subseteq U$, the number of edges of $L$ between $S$ and $T$ is at least $(\eps/2)|S||T|$ minus a small constant times $h^2$.
\end{enumerate}

We stop the rounds when $h$ is about $2cn$, for a constant $c$ much smaller than $\eps$. The root mean square of the degrees in $H[X]$ is then $O(cd_1)$, and that of the degrees in $F[U]$ is $O(cd_2)$. Hence, by the Cauchy--Schwarz inequality and as $d_1d_2\leq n$, for every $\varphi$ the graph $L_\varphi$ misses only $O(ch^2)$ edges of $L$. Thus, by~\ref{item:out-P2}, every $L_\varphi$ has many edges between any two sets of more than $\eps h/4$ vertices, and by~\ref{item:out-P1} the two sets for a rotation are larger than this. As this holds for every $\varphi$, it does not matter that the graph $L_{\varphi}$ changes for different $\varphi$, and we complete the packing by rotations (Lemma~\ref{lem:last-step}).

\parhead{One round.}
In a round, we place the vertices which are not yet fixed by a new uniformly random bijection from $X$ to $U$, and we call a vertex $x\in X$ conflict-free if it lies in no conflict. If we fix only conflict-free vertices at their images, then no conflict arises among the fixed vertices. However, if we fixed all conflict-free vertices, then $x$ would be fixed at $u$ with probability $Q(x,u)/h$, where $Q(x,u)$ is the probability that $x$ is conflict-free given that $x$ is placed at $u$. This probability depends on $x$ and $u$. Vertices which are rarely conflict-free, such as vertices of large degree, would be fixed less often. We therefore fix a conflict-free vertex $x$ placed at $u$ only with probability $R(x,u)/Q(x,u)$, for a matrix $R$ with $0\leq R\leq Q$ which we choose. Then $Q$ cancels (Lemma~\ref{lem:random-step}), and
$$\Pr[x\text{ is fixed at }u]=\frac1h\cdot Q(x,u)\cdot\frac{R(x,u)}{Q(x,u)}=\frac{R(x,u)}{h}.$$

We choose $R$ with all row sums and all column sums equal to $\gamma h$ for a constant $\gamma>0$, so that $R/(\gamma h)$ is doubly stochastic. Then each vertex of $X$ becomes fixed with probability exactly $\gamma$, and each vertex of $U$ becomes the image of a fixed vertex with probability exactly $\gamma$.

Equal row and column sums are not enough for pairs of vertices. A pair $yv$ with $y\in X$ and $v\in U$ remains an edge of the candidacy graph after the round only if no neighbor of $y$ becomes fixed at a neighbor of $v$. The expected number of neighbors of $y$ which become fixed at neighbors of $v$ is $1/h$ times the sum of $R$ over $(N_H(y)\cap X)\times(N_F(v)\cap U)$. For example, split $X$ and $U$ into halves $X_1,X_2$ and $U_1,U_2$, and let $R$ be $2\gamma$ on $X_1\times U_1$ and on $X_2\times U_2$ and zero elsewhere. All row and column sums are $\gamma h$, but if the neighbors of $y$ in $X$ lie in $X_1$ and those of $v$ in $U_1$, then this expected number is twice what $\gamma J$ gives, where $J$ is the all-ones matrix. Here $R-\gamma J$ has spectral norm $\gamma h$, as large as that of $\gamma J$. We therefore also need $R$ to be close to $\gamma J$ in spectral norm.

Our matrix $R$ is zero on the non-edges of $L$, as $Q$ is. On the edges of $L$, the matrix $Q$ is at least a positive constant as long as $h\geq cn$. The reason is that the at most $d_1$ neighbors of $x$ in $X$ can be placed one at a time, each at a neighbor of $u$ with probability at most about $d_2/h$, and $d_1d_2/h\leq1/c$.

We therefore take $R$ to be the product of this positive lower bound and a matrix with entries in $[0,1]$ which is zero on the non-edges of $L$ and has all row and column sums equal and positive. Up to scaling, such a matrix is a fractional perfect matching of $L$. By~\ref{item:out-P1}, the graph $L$ has minimum degree at least $\eps h/2$. This alone does not ensure that one exists. With~\ref{item:out-P1} and~\ref{item:out-P2} together, there is one with all row and column sums $\eps h/4$ which is close to the constant matrix $(\eps/4)J$ in spectral norm (Lemma~\ref{lem:doubly-stochastic}). Thus $\gamma$ is $\eps/4$ times the lower bound on $Q$. It is very small, but it depends only on $\eps$ and $c$, and so does the number of rounds. We prove the lemma by the regularity lemma and an augmenting argument as for matchings.

\parhead{The bounds~\ref{item:out-J1} and~\ref{item:out-J2}.}
After $j$ rounds, about $\mu n$ vertices are not yet fixed, where $\mu=(1-\gamma)^j$. Let $K_A$ be the matrix whose entry $K_A(x,u)$ is the number of neighbors of $x$ in $A$ which are placed at neighbors of $u$. Heuristically, suppose that the fixed vertices were a uniformly random set of vertices placed by a uniformly random bijection. Then each vertex $y$ of $H$ would have about $\mu d_H(y)$ neighbors in $X$. The entry $K_A(x,u)$ would have expectation about $(1-\mu)D(x,u)$, where $D(x,u)=d_H(x)d_F(u)/n$. At single vertices these numbers are not concentrated, as the maximum degrees may be as small as the constant $d_0$. We keep the two statements only on average, in the following forms, where we simplify the constants (see Section~\ref{sec:proof-main}).
\begin{enumerate}[label=\upshape(J\arabic*)]
\item\label{item:out-J1} $\frac1n\sum_{y\in V(H)}\big(|N_H(y)\cap X|-\mu d_H(y)\big)^4=O(d_1^2)$, and similarly for $F$, with $U$ and $d_2$ in place of $X$ and $d_1$.
\item\label{item:out-J2} $\|K_A-(1-\mu)D\|\leq\theta n$ in spectral norm, for a small constant $\theta$.
\end{enumerate}

The bound~\ref{item:out-J1} implies~\ref{item:out-P1}. Indeed, the at most $d_2$ vertices placed at neighbors of $u$ have together at most about $\mu d_1d_2$ neighbors in $X$, up to the sum of the differences in~\ref{item:out-J1} for these vertices. Here $\mu d_1d_2\leq(1-\eps)\mu n$, and $\mu n$ is about $h$. H\"older's inequality bounds the sum of these differences by about $n/d_1^{1/4}$. This is much smaller than $\eps h$ as $d_1\geq d_0$. With squares in place of the fourth powers we would only obtain about $n$. We obtain~\ref{item:out-P2} from~\ref{item:out-J2} as in the expander mixing lemma, since $K_A(x,u)\geq1$ for every pair $xu$ which is not an edge of $L$ and the entries of $D$ are at most $1-\eps$ (Lemma~\ref{lem:good}).

Both bounds hold again after a round, for a suitable outcome of the round (Lemma~\ref{lem:round}). For~\ref{item:out-J1}, every vertex of $X$ is fixed with the same probability $\gamma$. The expected number of neighbors of $y$ which are not yet fixed then decreases exactly by the factor $1-\gamma$, as $\mu$ does. Hence the differences in~\ref{item:out-J1} shrink by the factor $1-\gamma$ in expectation. After taking fourth roots in~\ref{item:out-J1}, the fluctuation which the round adds is at most $\gamma$ times the bound, so the bound holds again.

For~\ref{item:out-J2}, note that in a round $K_A$ grows by $K_Y$, where $Y$ is the set of the vertices fixed in this round. As $x$ is fixed at $u$ with probability $R(x,u)/h$, the expectation of $K_Y$ is $R/h$ multiplied from both sides by parts of the adjacency matrices of $H$ and $F$. If $R$ were $\gamma J$, then by~\ref{item:out-J1} this expectation would be close to $\gamma\mu D$, the amount by which $(1-\mu)D$ changes in a round. Equal row and column sums alone do not imply this. In the example above, the expectation of $K_Y(y,v)$ is twice what $\gamma J$ gives. Our $R$ is zero on the non-edges of $L$, so it can be far from $\gamma J$ entrywise. It is close to $\gamma J$ in spectral norm, and this is enough, as we use~\ref{item:out-J2} only to obtain~\ref{item:out-P2}.

The adjacency matrices have spectral norm at most $d_1$ and $d_2$, so the expectation changes by at most $d_1d_2\|R-\gamma J\|/h$ in spectral norm when we replace $\gamma J$ by $R$. By Lemma~\ref{lem:doubly-stochastic}, this change is at most a small constant times $n$. The lemma needs the error in~\ref{item:out-P2} before the round to be much smaller than this constant, so the error $\theta$ in~\ref{item:out-J2} must grow by a large factor in every round. This is possible as the number of rounds is bounded.

\parhead{Concentration.}
The fluctuations of a round add errors of order at most $n/d_0^{1/4}$ in~\ref{item:out-J2}. Here we use again that both maximum degrees are at least the large constant $d_0$. For these fluctuations, bounds on fourth moments and Markov's inequality suffice, since~\ref{item:out-J1} and~\ref{item:out-J2} are bounds for all vertices together.

The difficulty is that the vertices are not fixed independently. A swap of the images of two vertices of $X$ moves only $O(1/c)$ vertices into or out of $Y$ on average. But it may move up to about $2\min\{d_1,d_2\}$ vertices, and this bound is too large for a bounded differences inequality. We use a theorem of Huang and Tropp~\cite{HT21}, a matrix version of the Efron--Stein inequality for fourth moments, in which the changes need to be small only on average (Lemma~\ref{lem:moment}).

\parhead{Organization of Part~II.}
In Section~\ref{sec:prelim-l}, we introduce notation and state three lemmas. We use these lemmas in Section~\ref{sec:proof-main} to prove Theorem~\ref{thm:main}, and we prove them in Sections~\ref{sec:doubly-stochastic}, \ref{sec:random-step} and~\ref{sec:last-step}, respectively. A reader who accepts Lemma~\ref{lem:random-step} may skip Section~\ref{sec:random-step} and \appB{}. The fixing probabilities themselves have a short elementary proof in Subsection~\ref{subsec:Q-S1}.

\section{Notation and three lemmas}\label{sec:prelim-l}

We use the notation and the $\ll$ convention of Section~\ref{sec:intro}. For a bipartite graph $L$ with parts $X$ and $U$ and sets $S\subseteq X$ and $T\subseteq U$, we write $e_L(S,T)$ for the number of edges of $L$ between $S$ and $T$. We write $\one_L$ for the $X\times U$ matrix with $\one_L(x,u)=1$ if $xu$ is an edge of $L$ and $\one_L(x,u)=0$ otherwise.

Throughout, $H$ and $F$ are graphs on $n$ vertices, with $V=V(F)$. Let $\pi:V(H)\to V$ be a bijection. An edge $xy$ of $H$ is called a \emph{conflict} of $\pi$ if $\pi(x)\pi(y)$ is an edge of $F$. The bijection $\pi$ is a packing of $H$ and $F$ if and only if it has no conflict.

We consider real matrices whose rows are indexed by a subset of $V(H)$ and whose columns are indexed by a subset of $V$. For such a matrix $M$ and sets $S$ and $T$ of row and column indices, we write $M(S,T)=\sum_{x\in S,\,u\in T}M(x,u)$. For a real function $f$ and a set $S$, we write $f(S)=\sum_{s\in S}f(s)$. We write $\|M\|$ for the spectral norm of $M$, $\|f\|$ for the Euclidean norm of a vector $f$, $J$ for the all-ones matrix whose size is clear from the context, and $\one_S$ for the indicator vector of a set $S$. In order to count conflicts with a given set of vertices, we use the following matrix.

\begin{definition}
For a bijection $\pi:V(H)\to V$ and $A\subseteq V(H)$, let $K^{\pi}_A$ be the $V(H)\times V$ matrix given by
$$K^{\pi}_A(x,u)=\left|N_H(x)\cap A\cap \pi^{-1}\big(N_F(u)\big)\right|.$$
\end{definition}

That is, $K^{\pi}_A(x,u)$ is the number of neighbors $z\in A$ of $x$ such that $xz$ would be a conflict if we placed $x$ at $u$ and $z$ at $\pi(z)$. Let $J_{y,u}=\one_{N_H(y)}\one_{N_F(u)}^{\top}$ be the $V(H)\times V$ matrix with ones on $N_H(y)\times N_F(u)$ and zeros elsewhere. Each $z\in A$ adds one to $K^{\pi}_A$ on the block $N_H(z)\times N_F(\pi(z))$, and we have
\begin{equation}\label{eq:K-Y}
K^{\pi}_A=\sum_{z\in A}J_{z,\pi(z)}.
\end{equation}

In our proof, we split the vertices of $H$ into a set $A$ of \emph{fixed} vertices and the set $X$ of the remaining vertices. The fixed vertices keep their images, and the images of the vertices of $X$ may still change. For a bijection $\pi:V(H)\to V$ and a set $X\subseteq V(H)$, we always write $A=V(H)\setminus X$, $U=\pi(X)$, $h=|X|$ and $K_A=K^{\pi}_A$. The following graph has an edge $xu$ when $x\in X$ can be placed at $u$ without a conflict with a vertex of $A$.

\begin{definition}\label{def:candidacy-graph}
Let $\pi:V(H)\to V$ be a bijection and let $X\subseteq V(H)$. The \emph{candidacy graph} of $(\pi,X)$ is the bipartite graph $L$ with parts $X$ and $U$ whose edges are the pairs $xu$ with $K_A(x,u)=0$.
\end{definition}

\begin{figure}[ht]
\centering
\begin{tikzpicture}[scale=0.9]
\draw[part] (0,0) rectangle (3,4.6);
\draw[part] (5.6,0) rectangle (8.6,4.6);
\draw (0,2.6)--(3,2.6);
\draw (5.6,2.6)--(8.6,2.6);
\node at (0.4,4.2) {$A$};
\node at (8.1,4.2) {$\pi(A)$};
\node at (0.4,2.2) {$X$};
\node at (8.2,2.2) {$U$};
\node at (1.5,-0.4) {$V(H)$};
\node at (7.1,-0.4) {$V$};
\node[vtx,label=above:{$z$}] (z) at (2.2,3.5) {};
\node[vtx,label=left:{$x$}] (x) at (1.3,1.6) {};
\node[vtx,label=left:{$z'$}] (zp) at (2.2,0.7) {};
\node[vtx,label=right:{$\pi(z)$}] (pz) at (6.6,3.5) {};
\node[vtx,label=right:{$u$}] (u) at (6.6,2.0) {};
\node[vtx,label=right:{$u'$}] (up) at (6.6,1.05) {};
\node[vtx,label=right:{$\varphi(z')$}] (pzp) at (6.6,0.35) {};
\draw[dashed] (z)--(pz) (zp)--(pzp);
\draw (x)--(z) (x)--(zp);
\draw[fedge] (pz)--(u) (up)--(pzp);
\draw[red!70!black,thick] (x)--(u) (x)--(up);
\end{tikzpicture}
\caption{Two kinds of conflict for a vertex $x\in X$. The red pair $xu$ is not an edge of $L$ because of the fixed neighbor $z$, and the red pair $xu'$ is an edge of $L$ but not of $L_\varphi$ because of the neighbor $z'\in X$.}
\label{fig:conflicts}
\end{figure}
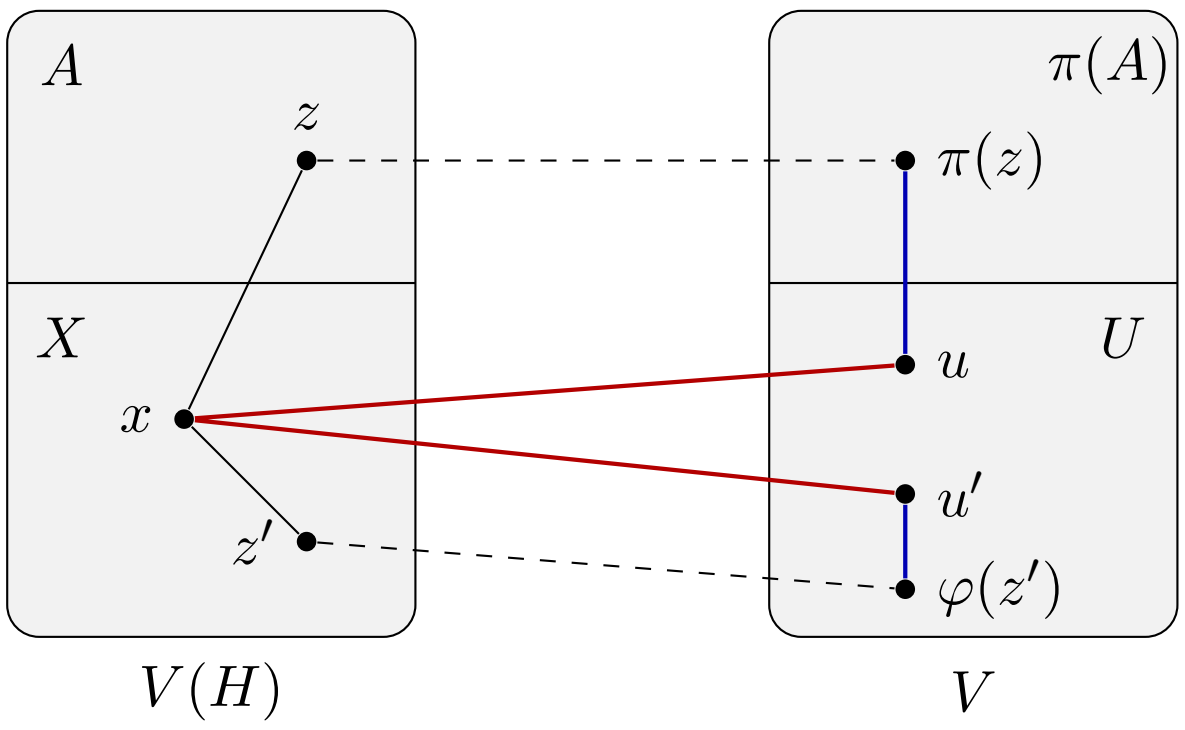

For $\pi$ and $X$ as above and a bijection $\varphi:X\to U$, we write $\pi_\varphi$ for the bijection $V(H)\to V$ which agrees with $\pi$ on $A$ and with $\varphi$ on $X$, and we write $K^{\varphi}_S=K^{\pi_\varphi}_S$ for $S\subseteq V(H)$ and $K^{\varphi}=K^{\varphi}_{V(H)}$. As $\pi_\varphi$ agrees with $\pi$ on $A$, we have
\begin{equation}\label{eq:conflict-identity}
K^{\varphi}=K_A+K^{\varphi}_X.
\end{equation}
Moreover, a vertex $x\in V(H)$ lies in exactly $K^{\varphi}(x,\pi_\varphi(x))$ conflicts of $\pi_\varphi$. In particular, a vertex $x\in X$ lies in no conflict of $\pi_\varphi$ if and only if $x\varphi(x)$ is an edge of $L$ and $K^{\varphi}_X(x,\varphi(x))=0$ (see Figure~\ref{fig:conflicts}). We call such a vertex $x$ \emph{conflict-free for $\varphi$}.

Our proof of Theorem~\ref{thm:main} uses three lemmas. The first lemma yields the matrix $R$ of Section~\ref{sec:outline-l}, up to a constant factor.

\begin{lemma}\label{lem:doubly-stochastic}
Let $0<\tau\ll\eta,\delta\leq 1$. Let $L$ be a bipartite graph with parts $X$ and $U$ of size $h\geq 1$ and minimum degree at least $\delta h$ such that
\begin{equation}\label{eq:L-lower-bound}
e_L(S,T)\geq \delta|S||T|-\tau h^2\qquad\text{for all $S\subseteq X$ and $T\subseteq U$.}
\end{equation}
Then there is an $X\times U$ matrix $R$ with $0\leq R\leq\one_L$ entrywise, all row sums and all column sums equal to $\delta h/2$, and $\|R-(\delta/2)J\|\leq\eta h$.
\end{lemma}

The matrix $2R/(\delta h)$ is doubly stochastic.

\begin{figure}[ht]
\centering
\begin{tikzpicture}[scale=0.9]
\draw[part] (0,0) rectangle (3,4.6);
\draw[part] (5.6,0) rectangle (8.6,4.6);
\draw (0,2.6)--(3,2.6);
\draw (5.6,2.6)--(8.6,2.6);
\node at (0.4,4.2) {$A$};
\node at (8.1,4.2) {$\pi(A)$};
\node at (0.4,2.2) {$X$};
\node at (8.2,2.2) {$U$};
\node at (1.5,-0.4) {$V(H)$};
\node at (7.1,-0.4) {$V$};
\draw[redpart] (0.3,0.3) rectangle (1.6,1.5);
\draw[redpart] (7.0,0.3) rectangle (8.3,1.5);
\node at (0.6,0.6) {$Y$};
\node at (8.0,0.6) {$W$};
\node[redvtx] (v1) at (1.15,1.0) {};
\node[redvtx] (wv1) at (7.45,1.0) {};
\draw[dashed] (v1)--(wv1);
\node[vtx,label=above:{$z$}] (w) at (2.3,3.5) {};
\node[vtx,label=above:{$\pi(z)$}] (pw) at (6.3,3.5) {};
\draw[dashed] (w)--(pw);
\node[vtx,label=below:{$x$}] (u) at (2.3,1.8) {};
\node[vtx,label=below:{$\psi(x)$}] (pu) at (6.3,1.8) {};
\draw[dashed] (u)--(pu);
\draw (u)--(w);
\draw[fedge] (pu)--(pw);
\end{tikzpicture}
\caption{One round of the random process. The edge $xz$ is a conflict, so $x$ is not fixed, while the vertices $y\in Y$ (red), which are conflict-free and have $\xi_{y,\psi(y)}=1$, become fixed at their images, which form $W=\psi(Y)$.}
\label{fig:round}
\end{figure}
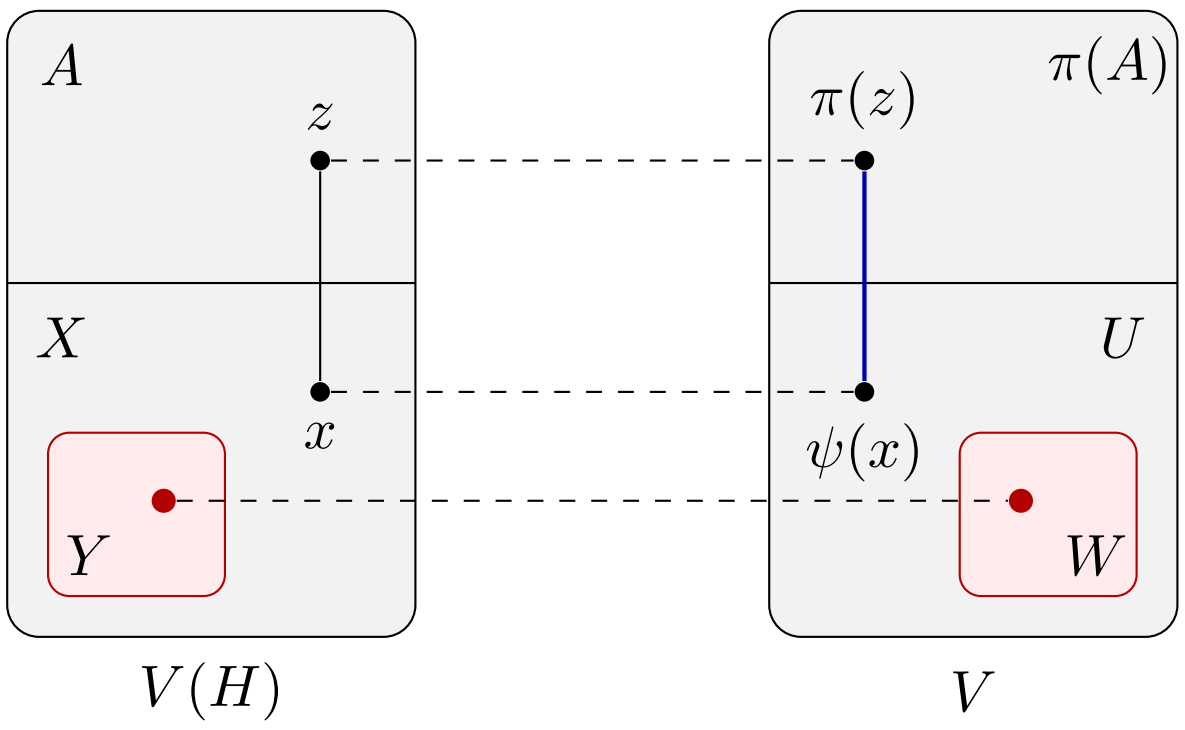

The second lemma is about the random step of one round (see Figure~\ref{fig:round}), which we define first.

\begin{definition}\label{def:random-step}
Let $\pi:V(H)\to V$ be a bijection and let $X\subseteq V(H)$. For $x\in X$ and $u\in U$, let $Q(x,u)$ be the probability that $x$ is conflict-free for a uniformly random bijection $\psi:X\to U$ conditioned on $\psi(x)=u$. Let $R$ be an $X\times U$ matrix with $0\leq R\leq Q$ entrywise. The \emph{random step with $R$} is the random pair $(\psi,\xi)$ chosen as follows.
\begin{enumerate}[label=\upshape(\roman*)]
\item $\psi:X\to U$ is a uniformly random bijection.
\item $\xi=(\xi_{x,u}: x\in X,\ u\in U)$ consists of independent random variables $\xi_{x,u}\in\{0,1\}$, independent of $\psi$, with $\Pr[\xi_{x,u}=1]=R(x,u)/Q(x,u)$, where $0/0=0$.
\end{enumerate}
The pair $(\psi,\xi)$ determines the set
$$Y=\{x\in X: x\text{ is conflict-free for $\psi$ and }\xi_{x,\psi(x)}=1\},$$
its image $W=\psi(Y)$ and the matrix $K_Y=K^{\psi}_Y$.
\end{definition}

In a round of the process, the vertices of $Y$ become fixed at their images under $\psi$. They are conflict-free for $\psi$, so no conflict of $\pi_\psi$ has an endpoint in $Y$. Only the variables $\xi_{x,\psi(x)}$ affect $Y$, but we take one variable for every pair $(x,u)$ so that $\xi$ is independent of $\psi$.

\begin{lemma}\label{lem:random-step}
Let $0<1/C\ll 1/\rho\leq 1$. Let $H$ and $F$ be graphs on $n$ vertices, and let $d_1\geq\Delta(H)$ and $d_2\geq\Delta(F)$ be positive integers. Let $\pi:V(H)\to V$ be a bijection and let $X\subseteq V(H)$ be a set of size $h$ with $d_1+d_2\leq h/3$ and $d_1d_2\leq\rho h$. Then the following holds.
\begin{enumerate}[label=\upshape(Q1)]
\item\label{item:Q} $Q(x,u)\geq e^{-3\rho/2}$ for every edge $xu$ of the candidacy graph of $(\pi,X)$.
\end{enumerate}
Moreover, let $R$ be an $X\times U$ matrix with $0\leq R\leq Q$ entrywise, and let $Y$, $W$ and $K_Y$ be given by the random step $(\psi,\xi)$ with $R$ (Definition~\ref{def:random-step}). Then the following hold for all $x\in X$, $u\in U$ and all functions $f:X\to\mathbb{R}$ and $f':U\to\mathbb{R}$.
\begin{enumerate}[label=\upshape(S\arabic*)]
\item\label{item:S1} $\Pr[x\in Y\text{ and }\psi(x)=u]=R(x,u)/h$.
\item\label{item:S2} $\E[\|K_Y-\E K_Y\|^4]\leq Cn^4/\min\{d_1,d_2\}$.
\item\label{item:S3} $\E[(f(Y)-\E f(Y))^4]\leq C\|f\|^4$ and $\E[(f'(W)-\E f'(W))^4]\leq C\|f'\|^4$.
\end{enumerate}
\end{lemma}

In Lemma~\ref{lem:random-step}, \ref{item:Q} is the lower bound on $Q$ and \ref{item:S1} is the formula for $\Pr[x\text{ is fixed at }u]$ of Section~\ref{sec:outline-l}, and \ref{item:S2} and~\ref{item:S3} are the concentration bounds. For example, if $y\in V(H)$, $v\in V$, and $f$ and $f'$ are the indicators of $N_H(y)\cap X$ and $N_F(v)\cap U$, then $f(Y)$ and $f'(W)$ are the numbers of neighbors of $y$ that become fixed and of neighbors of $v$ that become images of fixed vertices. If the vertices of $X$ were put into $Y$ independently of each other, then the first bound in~\ref{item:S3} would hold with $C=1$.

The last lemma is used at the end of the process.

\begin{definition}\label{def:L-phi}
Let $H'$ and $F'$ be graphs on $h$ vertices, and let $L$ be a bipartite graph with parts $V(H')$ and $V(F')$. For a bijection $\varphi:V(H')\to V(F')$, let $L_\varphi$ be the spanning subgraph of $L$ of the edges $xu$ with $N_{H'}(x)\cap\varphi^{-1}(N_{F'}(u))=\emptyset$.
\end{definition}

The edges of $L_\varphi$ are the pairs of $L$ which have no conflict with the vertices placed by $\varphi$.

\begin{lemma}\label{lem:last-step}
Let $\delta>0$, let $H'$ and $F'$ be graphs on $h$ vertices with $\Delta(H')+1\leq\delta^2h/8$, and let $L$ be a bipartite graph with parts $V(H')$ and $V(F')$. Suppose that for every bijection $\varphi:V(H')\to V(F')$, the following hold.
\begin{enumerate}[label=\upshape(L\arabic*)]
\item\label{item:L1} Every vertex has degree at least $\delta h$ in $L_\varphi$.
\item\label{item:L2} $e_{L_\varphi}(S,T)\geq(\delta/2)|S||T|$ for all $S\subseteq V(H')$ and $T\subseteq V(F')$ with $|S|,|T|>\delta h/2$.
\end{enumerate}
Then there is a packing $\varphi$ of $H'$ and $F'$ with $x\varphi(x)\in E(L)$ for every $x\in V(H')$.
\end{lemma}

We will apply Lemma~\ref{lem:last-step} with $H'=H[X]$, $F'=F[U]$ and the candidacy graph $L$ (see Figure~\ref{fig:conflicts}).

\section{Proof of Theorem~\ref{thm:main}}\label{sec:proof-main}

After each round of the process, we have a bijection and a set of vertices which are not yet fixed, and the bounds~\ref{item:out-J1} and~\ref{item:out-J2} of Section~\ref{sec:outline-l} hold for them. We first show that these bounds imply the hypotheses of Lemma~\ref{lem:doubly-stochastic}. Then we carry out one round. Finally, we carry out $k$ rounds and apply Lemma~\ref{lem:last-step}.

Let $\eps\in(0,1)$ and $\delta=\eps/2$. We choose constants with
\begin{equation}\label{eq:constants}
0<1/d_0\ll\theta_0\ll\theta_1\ll\dots\ll\theta_k\ll\gamma,c\ll\delta\leq 1.
\end{equation}
Here $\gamma$ and $k$ are not chosen separately. They are given by $c$ and $\delta$ as
$$\gamma=e^{-3/(2c)}\delta/2,\qquad\mu_j=(1-\gamma)^j,\qquad k=\min\{j:\mu_j\leq 2c\},$$
and $\gamma$ is small when $c$ is small.

In each of the $k$ rounds, every vertex which is not yet fixed becomes fixed with probability $\gamma$. The fourth-moment bound~\ref{item:S3} lets us choose an outcome in which close to a $\gamma$ fraction of them become fixed, so after $j$ rounds about $\mu_jn$ vertices are not yet fixed. The value of $\gamma$ is the average entry $\delta/2$ of the matrix from Lemma~\ref{lem:doubly-stochastic} times the lower bound $e^{-3/(2c)}$ from~\ref{item:Q} with $\rho=1/c$. After $j$ rounds, the error in spectral norm in~\ref{item:out-J2} is at most $\theta_jn$.

\subsection{Good pairs}

From now on, let $H$ and $F$ be as in Theorem~\ref{thm:main}, with $d_0$ chosen above, and let $d_1=\Delta(H)$ and $d_2=\Delta(F)$, so that $d_1d_2\leq(1-\eps)n=(1-2\delta)n$. As $d_1,d_2\geq d_0$, we have
\begin{equation}\label{eq:degree-small}
d_1,d_2\leq n/d_0\qquad\text{and}\qquad n\geq d_0^2.
\end{equation}
We regard $d_H$ and $d_F$ as vectors in $\mathbb{R}^{V(H)}$ and $\mathbb{R}^{V}$, and let
$$D=\frac{1}{n}\,d_Hd_F^{\top}.$$
Since the entries of $d_H$ and $d_F$ are at most $d_1$ and $d_2$, we have $D(S,T)\leq (1-2\delta)|S||T|$ for all $S\subseteq V(H)$ and $T\subseteq V$.

For $y\in V(H)$ and $v\in V$, we write $a_X(y)=d_H(y,X)$ and $b_U(v)=d_F(v,U)$. For a vector $f$, we write $\|f\|_4^4$ for the sum of the fourth powers of its entries. We set $\lambda_i=n^{1/4}d_i^{1/2}/\theta_k$ for $i=1,2$.

\begin{definition}
For $0\leq j\leq k$, a pair $(\pi,X)$ of a bijection $\pi:V(H)\to V$ and a set $X\subseteq V(H)$ of size $h$ is \emph{$j$-good} if every conflict of $\pi$ has an endpoint in $X$, $|h-\mu_jn|\leq\theta_jn$, and the following hold.
\begin{enumerate}[label=\upshape(J\arabic*)]
\item\label{item:G1} $\|a_X-\mu_jd_H\|_4\leq \lambda_1$ and $\|b_U-\mu_jd_F\|_4\leq \lambda_2$.
\item\label{item:G2} $\|K_A-(1-\mu_j)D\|\leq \theta_jn$.
\end{enumerate}
\end{definition}

As $\lambda_i^4=nd_i^2/\theta_k^4$, the first bound of~\ref{item:G1} says that
$$\frac1n\sum_{y\in V(H)}\big(a_X(y)-\mu_jd_H(y)\big)^4\leq\frac{d_1^2}{\theta_k^4},$$
which is the bound~\ref{item:out-J1} of Section~\ref{sec:outline-l} with the constant $\theta_k^{-4}$, and the second bound gives the corresponding estimate for $F$. By the choice of $k$, we have $\mu_{k-1}>2c$. As $\gamma\leq\delta/2\leq 1/4$, it follows that $\mu_j\geq\mu_k=(1-\gamma)\mu_{k-1}\geq 3c/2$. Thus, for a $j$-good pair, we have $h\geq(\mu_j-\theta_j)n\geq cn$, as $\theta_j\ll c$ by~\eqref{eq:constants}. We have $\|f\|\leq n^{1/4}\|f\|_4$ for every vector $f$ with $n$ entries, by the Cauchy--Schwarz inequality. Hence~\ref{item:G1} also implies
\begin{equation}\label{eq:G1-norm}
\|a_X-\mu_jd_H\|\leq \frac{\sqrt{nd_1}}{\theta_k}\qquad\text{and}\qquad\|b_U-\mu_jd_F\|\leq \frac{\sqrt{nd_2}}{\theta_k}.
\end{equation}

In the next lemma, we prove precise forms of~\ref{item:out-P1} and~\ref{item:out-P2} of Section~\ref{sec:outline-l} for a $j$-good pair. For a bijection $\varphi:X\to U$, we write $L_\varphi$ for the graph of Definition~\ref{def:L-phi} with $H'=H[X]$, $F'=F[U]$ and the candidacy graph $L$ of $(\pi,X)$.

\begin{lemma}\label{lem:good}
Let $(\pi,X)$ be a $j$-good pair with $|X|=h$ and candidacy graph $L$. Then the following hold.
\begin{enumerate}[label=\upshape(P\arabic*)]
\item\label{item:good-places} For every bijection $\varphi:X\to U$, every vertex has degree at least $\delta h$ in $L_\varphi$.
\item\label{item:good-density} $e_L(S,T)\geq \delta|S||T|-\theta_jnh$ for all $S\subseteq X$ and $T\subseteq U$.
\end{enumerate}
\end{lemma}

\begin{proof}
We first prove~\ref{item:good-places}. Let $\varphi:X\to U$ be a bijection. The edges of $L_\varphi$ are the edges $xu$ of $L$ with $K^{\varphi}_X(x,u)=0$, and~\eqref{eq:conflict-identity} implies that they are exactly the pairs $xu$ with $K^{\varphi}(x,u)=0$. Let $u\in U$ and let $S=\pi_\varphi^{-1}(N_F(u))$, a set of at most $d_2$ vertices. The vertices $x\in X$ which are not adjacent to $u$ in $L_\varphi$ are those with a neighbor in $S$, and there are at most $\sum_{z\in S}a_X(z)$ of them. By H\"older's inequality in the form $\sum_{z\in S}f(z)\leq|S|^{3/4}\|f\|_4$ for $f=a_X-\mu_jd_H$, we have
\begin{align*}
\sum_{z\in S}a_X(z)&\leq\mu_j\sum_{z\in S}d_H(z)+|S|^{3/4}\|a_X-\mu_jd_H\|_4\overset{\text{\ref{item:G1}}}{\leq}\mu_jd_1d_2+d_2^{3/4}\lambda_1\\
&\leq(1-2\delta)\mu_jn+\frac{n}{\theta_k d_0^{1/4}}\leq(1-2\delta)h+\theta_jn+\frac{n}{\theta_k d_0^{1/4}}\overset{\eqref{eq:constants}}{\leq}(1-\delta)h,
\end{align*}
where we used $d_2^{3/4}\lambda_1=n^{1/4}(d_1d_2)^{3/4}/(\theta_kd_1^{1/4})$ and, in the last inequality, $h\geq cn$. Hence $u$ has degree at least $\delta h$ in $L_\varphi$.

Now let $x\in X$, and let $T=\pi_\varphi(N_H(x))$, a set of at most $d_1$ vertices. The vertices $u\in U$ which are not adjacent to $x$ in $L_\varphi$ are those with a neighbor in $T$, and there are at most $\sum_{v\in T}b_U(v)$ of them. We exchange the roles of $H$ and $F$, and the same calculation shows that this sum is at most $(1-\delta)h$. This proves~\ref{item:good-places}.

For~\ref{item:good-density}, let $S\subseteq X$ and $T\subseteq U$. If a pair $xu$ with $x\in S$ and $u\in T$ is not an edge of $L$, then $K_A(x,u)\geq 1$. Thus there are at most $K_A(S,T)$ such pairs. Since $|M(S,T)|\leq\|M\|\sqrt{|S||T|}$ for every matrix $M$,~\ref{item:G2} implies that $|(K_A-(1-\mu_j)D)(S,T)|\leq\theta_jn\sqrt{|S||T|}\leq\theta_jnh$, and so
$$K_A(S,T)\leq (1-\mu_j)D(S,T)+\theta_jnh\leq (1-2\delta)(1-\mu_j)|S||T|+\theta_jnh.$$
As $1-(1-2\delta)(1-\mu_j)\geq 2\delta$, this proves~\ref{item:good-density}.
\end{proof}

\subsection{One round}

\begin{lemma}\label{lem:round}
Let $0\leq j<k$ and let $(\pi,X)$ be a $j$-good pair. Then there is a $(j+1)$-good pair $(\pi',X')$.
\end{lemma}

\begin{proof}
We obtain a random pair by using Lemmas~\ref{lem:doubly-stochastic} and~\ref{lem:random-step}, and we choose an outcome in which four estimates hold. Then we check that the resulting pair is $(j+1)$-good.

\parhead{The random step.}
Let $L$ be the candidacy graph of $(\pi,X)$. We check the hypotheses of Lemma~\ref{lem:random-step} with $\rho=1/c$ and $C=(\gamma/\theta_k)^4/8$. We have $1/C\ll 1/\rho$ by~\eqref{eq:constants}, $d_1+d_2\leq h/3$ by~\eqref{eq:degree-small} and $h\geq cn$, and $d_1d_2\leq n\leq h/c=\rho h$. Let $Q$ be the matrix of Definition~\ref{def:random-step}.

The main step is to find a matrix $R$ with $0\leq R\leq Q$ such that all its row and column sums equal $\gamma h$ and $R$ is close to $\gamma J$ in spectral norm. For this, we apply Lemma~\ref{lem:doubly-stochastic} to $L$ with $\eta=\theta_{j+1}/4$ and $\tau=\theta_j/c$. Since $L_\varphi\subseteq L$ for every bijection $\varphi:X\to U$, the graph $L$ has minimum degree at least $\delta h$ by Lemma~\ref{lem:good}~\ref{item:good-places}. As $\theta_jn\leq(\theta_j/c)h$, Lemma~\ref{lem:good}~\ref{item:good-density} implies that the graph $L$ satisfies~\eqref{eq:L-lower-bound}. Hence, by~\eqref{eq:constants}, Lemma~\ref{lem:doubly-stochastic} yields an $X\times U$ matrix $R'$.

Let $R=e^{-3/(2c)}R'$. Then $0\leq R\leq e^{-3/(2c)}\one_L\leq Q$ entrywise by~\ref{item:Q}. Moreover, all row sums and all column sums of $R$ are equal to $e^{-3/(2c)}\delta h/2=\gamma h$, and
\begin{equation}\label{eq:round-R}
\|R-\gamma J\|=e^{-3/(2c)}\|R'-(\delta/2)J\|\leq \theta_{j+1}h/4.
\end{equation}
We take the random step $(\psi,\xi)$ with this matrix $R$, and obtain $Y$, $W$ and $K_Y$ (see Figure~\ref{fig:round}).

\parhead{Four estimates.}
By~\ref{item:S1} and the row and column sums of $R$, we have
$$\Pr[x\in Y]=\sum_{u\in U}\frac{R(x,u)}{h}=\gamma\qquad\text{and}\qquad\Pr[u\in W]=\sum_{x\in X}\frac{R(x,u)}{h}=\gamma$$
for $x\in X$ and $u\in U$. For $y\in V(H)$ and $v\in V$, we write
$$\zeta_1(y)=|N_H(y)\cap Y|-\gamma\, a_X(y)\qquad\text{and}\qquad\zeta_2(v)=|N_F(v)\cap W|-\gamma\, b_U(v).$$
Then $\E\zeta_1(y)=\E\zeta_2(v)=0$ and $\E|Y|=\gamma h$. We have
\begin{alignat*}{2}
\E[\zeta_1(y)^4]&\leq Cd_1^2,&\qquad \E[\zeta_2(v)^4]&\leq Cd_2^2,\\
\E[(|Y|-\gamma h)^4]&\leq Ch^2\leq Cn^2,&\qquad \E[\|K_Y-\E K_Y\|^4]&\leq Cn^4/d_0.
\end{alignat*}
The first two bounds follow from~\ref{item:S3} with $f$ and $f'$ the indicators of $N_H(y)\cap X$ and $N_F(v)\cap U$. The third follows from~\ref{item:S3} with $f\equiv 1$, and the last follows from~\ref{item:S2}, as $d_1,d_2\geq d_0$.

We choose an outcome in which the following four estimates hold.
\begin{enumerate}[label=\upshape(E\arabic*)]
\item\label{item:E1} $\|\zeta_1\|_4\leq \gamma\lambda_1$.
\item\label{item:E2} $\|\zeta_2\|_4\leq \gamma\lambda_2$.
\item\label{item:E3} $\big||Y|-\gamma h\big|\leq (\gamma/\theta_k)\sqrt{n}$.
\item\label{item:E4} $\|K_Y-\E K_Y\|\leq (\gamma/\theta_k)n/d_0^{1/4}$.
\end{enumerate}
Such an outcome exists. Since $C=(\gamma/\theta_k)^4/8$, Markov's inequality for the fourth powers shows that each of~\ref{item:E1}--\ref{item:E4} fails with probability at most $1/8$, so all four hold with probability at least $1/2$. For example, $\E[\|\zeta_1\|_4^4]\leq Cnd_1^2$, and~\ref{item:E1} fails only if $\|\zeta_1\|_4^4>8Cnd_1^2$. We use~\ref{item:E1} and~\ref{item:E2} for~\ref{item:G1} of the new pair, \ref{item:E3} for the condition on its size, and~\ref{item:E4} for~\ref{item:G2}.

\parhead{The new pair.}
Let $\pi'=\pi_\psi$ and $X'=X\setminus Y$. Every conflict of $\pi'$ has an endpoint in $X'$. Indeed, no vertex of $Y$ lies in a conflict of $\pi'$. Moreover, $\pi'$ agrees with $\pi$ on $A$, and every conflict of $\pi$ has an endpoint in $X$. Hence no conflict of $\pi'$ has both endpoints in $A$. For the pair $(\pi',X')$, we have $A'=A\cup Y$, $U'=\pi'(X')=U\setminus W$ and $h'=h-|Y|$. Then
$$|h'-\mu_{j+1}n|\leq\big||Y|-\gamma h\big|+(1-\gamma)|h-\mu_jn|\overset{\text{\ref{item:E3}}}{\leq}(\gamma/\theta_k)\sqrt{n}+\theta_jn\overset{\eqref{eq:degree-small}}{\leq}\frac{n}{\theta_k d_0}+\theta_jn\overset{\eqref{eq:constants}}{\leq}\theta_{j+1}n.$$

\parhead{Checking \ref{item:G1}.}
Since $a_{X'}(y)=a_X(y)-|N_H(y)\cap Y|$ and $\mu_{j+1}=(1-\gamma)\mu_j$, the definition of $\zeta_1(y)$ yields
$$a_{X'}(y)-\mu_{j+1}d_H(y)=(1-\gamma)\big(a_X(y)-\mu_jd_H(y)\big)-\zeta_1(y).$$
By the triangle inequality for the norm $\|\cdot\|_4$, we obtain
$$\|a_{X'}-\mu_{j+1}d_H\|_4\leq(1-\gamma)\|a_X-\mu_jd_H\|_4+\|\zeta_1\|_4\overset{\text{\ref{item:G1},\,\ref{item:E1}}}{\leq}(1-\gamma)\lambda_1+\gamma\lambda_1=\lambda_1.$$
We exchange the roles of $H$ and $F$ and of $Y$ and $W$, and the same argument with~\ref{item:E2} shows that the second inequality of~\ref{item:G1} holds for $(\pi',X')$.

\parhead{Checking \ref{item:G2}.}
We have $K_{A'}=K_A+K_Y$, since $\pi'$ agrees with $\pi$ on $A$ and $A\cap Y=\emptyset$. As $(1-\mu_j)+\gamma\mu_j=1-\mu_{j+1}$, we can write
$$K_{A'}-(1-\mu_{j+1})D=\big(K_A-(1-\mu_j)D\big)+\big(K_Y-\E K_Y\big)+\big(\E K_Y-\gamma\mu_jD\big).$$
The first term has norm at most $\theta_jn$ by~\ref{item:G2} for $(\pi,X)$. The second term has norm at most $n/(\theta_kd_0^{1/4})$ by~\ref{item:E4} and $\gamma\leq 1$.

It remains to bound the third term. Let $\one_H$ and $\one_F$ be the $V(H)\times X$ and $U\times V$ submatrices of the adjacency matrices of $H$ and $F$, respectively. By~\eqref{eq:K-Y} and~\ref{item:S1}, we have
$$\E K_Y=\sum_{x\in X,\,u\in U}\Pr[x\in Y\text{ and }\psi(x)=u]\,J_{x,u}=\frac{1}{h}\sum_{x\in X,\,u\in U}R(x,u)J_{x,u}=\one_H\,\frac{R}{h}\,\one_F.$$
Since $\one_HJ\one_F=a_Xb_U^{\top}$, we have
$$\E K_Y=\frac{\gamma}{h}a_Xb_U^{\top}+\one_H\,\frac{R-\gamma J}{h}\,\one_F.$$
The adjacency matrices of $H$ and $F$ have norm at most $d_1$ and $d_2$, so $\|\one_H\|\leq d_1$ and $\|\one_F\|\leq d_2$. Hence the term $\one_H(R-\gamma J)\one_F/h$ has norm at most $d_1d_2\theta_{j+1}/4\leq \theta_{j+1}n/4$ by~\eqref{eq:round-R}.

For the term $(\gamma/h)a_Xb_U^{\top}$, we have
$$\frac{\gamma}{h}a_Xb_U^{\top}-\gamma\mu_jD=\frac{\gamma}{h}\Big((a_X-\mu_jd_H)b_U^{\top}+\mu_jd_H(b_U-\mu_jd_F)^{\top}\Big)+\gamma\mu_j\frac{\mu_jn-h}{hn}\,d_Hd_F^{\top}.$$
Note that
$$\|b_U\|\leq d_2\sqrt{n},\qquad\|d_H\|\leq d_1\sqrt{n}\qquad\text{and}\qquad\|d_F\|\leq d_2\sqrt{n}.$$ As $d_1,d_2\geq d_0$ and $d_1d_2\leq n$, we have $d_2\sqrt{d_1}=d_1d_2/\sqrt{d_1}\leq n/\sqrt{d_0}$, and similarly $d_1\sqrt{d_2}\leq n/\sqrt{d_0}$. Using these bounds, $d_1d_2\leq n$, $h\geq cn$ and $|h-\mu_jn|\leq\theta_jn$, we obtain
$$\left\|\frac{\gamma}{h}a_Xb_U^{\top}-\gamma\mu_jD\right\|\overset{\eqref{eq:G1-norm}}{\leq}\frac{2}{c\theta_k\sqrt{d_0}}\,n+\frac{\theta_j}{c}\,n\overset{\eqref{eq:constants}}{\leq}\frac{\theta_{j+1}}{4}\,n.$$
Therefore $\|\E K_Y-\gamma\mu_jD\|\leq\theta_{j+1}n/2$. The bounds $\theta_jn$ and $n/(\theta_kd_0^{1/4})$ on the other two terms are at most $\theta_{j+1}n/4$ each by~\eqref{eq:constants}, and so $\|K_{A'}-(1-\mu_{j+1})D\|\leq\theta_{j+1}n$.
Thus $(\pi',X')$ is $(j+1)$-good.
\end{proof}

\subsection{Completing the proof}

\begin{proof}[Proof of Theorem~\ref{thm:main}]
Let $\pi_0:V(H)\to V$ be any bijection. Then $(\pi_0,V(H))$ is a $0$-good pair, since $\mu_0=1$, $h=n$ and $A=\emptyset$. We apply Lemma~\ref{lem:round} $k$ times and obtain a $k$-good pair $(\pi,X)$.

Let $L$ be the candidacy graph of $(\pi,X)$. We apply Lemma~\ref{lem:last-step} to the graphs $H[X]$ and $F[U]$, the graph $L$ and the constant $\delta$. It is easy to see from~\eqref{eq:constants},~\eqref{eq:degree-small} and $h\geq cn$ that $\Delta(H[X])+1\leq \delta^2h/8$.

Let $\varphi:X\to U$ be a bijection. Then~\ref{item:L1} holds by Lemma~\ref{lem:good}~\ref{item:good-places}. Recall that the edges of $L_\varphi$ are the edges $xu$ of $L$ with $K^{\varphi}_X(x,u)=0$. In order to show~\ref{item:L2}, we prove that $L_\varphi$ misses only a small fraction of the edges of $L$. For this, we bound $K^{\varphi}_X(X,U)$.

The number $K^{\varphi}_X(X,U)$ counts the triples $(x,z,u)$ in which $z\in X$, $x$ is a neighbor of $z$ in $X$ and $u$ is a neighbor of $\varphi(z)$ in $U$. Counting them by $z$ and using the Cauchy--Schwarz inequality, we obtain
$$K^{\varphi}_X(X,U)=\sum_{z\in X}a_X(z)\,b_U(\varphi(z))\leq\Big(\sum_{z\in X}a_X(z)^2\Big)^{1/2}\Big(\sum_{u\in U}b_U(u)^2\Big)^{1/2}.$$
By the triangle inequality for the restrictions to $X$ of the vectors $\mu_kd_H$ and $a_X-\mu_kd_H$, we have
$$\Big(\sum_{z\in X}a_X(z)^2\Big)^{1/2}\,\overset{\eqref{eq:G1-norm}}{\leq}\mu_kd_1\sqrt{h}+\frac{\sqrt{nd_1}}{\theta_k}\overset{\eqref{eq:constants}}{\leq}3cd_1\sqrt{h},$$
where the last inequality also uses $\mu_k\leq 2c$, $n\leq h/c$ and $d_1\geq d_0$. Similarly $(\sum_{u\in U}b_U(u)^2)^{1/2}\leq 3cd_2\sqrt{h}$. As $d_1d_2\leq n\leq h/c$, we obtain
\begin{equation}\label{eq:conflict-sum}
K^{\varphi}_X(X,U)\leq 9c^2d_1d_2h\leq 9ch^2.
\end{equation}

Now let $S\subseteq X$ and $T\subseteq U$ with $|S|,|T|>\delta h/2$. If an edge $xu$ of $L$ is not an edge of $L_\varphi$, then $K^{\varphi}_X(x,u)\geq 1$. Hence, by Lemma~\ref{lem:good}~\ref{item:good-density} and~\eqref{eq:conflict-sum}, we have
$$e_{L_\varphi}(S,T)\geq \delta|S||T|-\theta_knh-9ch^2\geq (\delta/2)|S||T|.$$
The second inequality holds by~\eqref{eq:constants}, since $|S|,|T|>\delta h/2$ and $h\geq cn$. This proves~\ref{item:L2}.

As the bijection $\varphi$ was arbitrary, Lemma~\ref{lem:last-step} yields a bijection $\varphi^*:X\to U$ which is a packing of $H[X]$ and $F[U]$ such that $x\varphi^*(x)$ is an edge of $L$ for every $x\in X$. The bijection $\pi_{\varphi^*}$ is a packing of $H$ and $F$. Indeed, for $x\in X$, the pair $x\varphi^*(x)$ is an edge of $L$, and $K^{\varphi^*}_X(x,\varphi^*(x))=0$ as $\varphi^*$ has no conflict. These two facts imply that $x$ lies in no conflict of $\pi_{\varphi^*}$, as we noted after~\eqref{eq:conflict-identity}. Moreover, an edge of $H$ with both endpoints in $A$ is not a conflict of $\pi_{\varphi^*}$, since $\pi_{\varphi^*}$ agrees with $\pi$ on $A$ and every conflict of $\pi$ has an endpoint in $X$. Hence $\pi_{\varphi^*}$ has no conflict. This completes the proof of Theorem~\ref{thm:main}.
\end{proof}

\section{Doubly stochastic matrices on \texorpdfstring{$L$}{L}}\label{sec:doubly-stochastic}

In this section, we prove Lemma~\ref{lem:doubly-stochastic}. First, we find a matrix $R_0$ with entries in $[0,1]$ and supported on $E(L)$. Its sum on each rectangle $S\times T$ is close to $(\delta/2)|S||T|$ (Claim~\ref{claim:matrix-R0}). For this, we use Szemer\'edi's regularity lemma and only the lower bounds~\eqref{eq:L-lower-bound}. Second, we scale down each row and each column of $R_0$ whose sum is larger than $\delta h/2$. Third, we find a matrix $R$ close to $R_0$ in $\ell_1$-norm with each row sum and each column sum equal to $\delta h/2$. Finally, as the entries of $R$ are bounded and its sums on rectangles are still close to those of $(\delta/2)J$, we obtain a bound on the spectral norm of $R-(\delta/2)J$.

Throughout this section, $X$ and $U$ are sets of size $h$ and all matrices are $X\times U$ matrices. For a matrix $M$, we write $\|M\|_1=\sum_{x,u}|M(x,u)|$.

\begin{proof}[Proof of Lemma~\ref{lem:doubly-stochastic}]
We choose $\beta$ with $0<\tau\ll\beta\ll\eta,\delta\leq 1$. Let $h$ and $L$ be as in the statement.

\parhead{The matrix $R_0$.}
We first prove the following claim.

\begin{claim}\label{claim:matrix-R0}
There is a matrix $R_0$ with $0\leq R_0\leq \one_L$ entrywise and
\begin{equation}\label{eq:R0-cut}
|(R_0-(\delta/2)J)(S,T)|\leq 2\beta h^2\qquad\text{for all $S\subseteq X$ and $T\subseteq U$.}
\end{equation}
\end{claim}

\begin{proof}
Let $\sigma=\beta/3$. We apply Szemer\'edi's regularity lemma~\cite{Sze78} (see~\cite{KS96}) with $\sigma/4$ to $L$, as a graph on $X\cup U$, with a partition that refines $\{X,U\}$. We obtain a number $q$, which depends only on $\beta$, such that if $h>q$, then there are disjoint nonempty sets $X_1,\dots,X_s\subseteq X$ and $U_1,\dots,U_t\subseteq U$ with $s,t\leq q$ for which the following hold. The sets $X_0=X\setminus(X_1\cup\dots\cup X_s)$ and $U_0=U\setminus(U_1\cup\dots\cup U_t)$ have size at most $\sigma h$, and $\sum|X_i||U_j|\leq\sigma h^2$, where the sum is over the pairs $(X_i,U_j)$ that are not $\sigma$-regular. For $h\leq q$, we take singletons, since every pair of singletons is $\sigma$-regular.

We define $R_0$ on each block $X_i\times U_j$ with $i,j\geq 1$. Let $p_{ij}=d_L(X_i,U_j)$. If $(X_i,U_j)$ is $\sigma$-regular and $p_{ij}\geq\delta/2$, let $R_0=(\delta/(2p_{ij}))\one_L$ on $X_i\times U_j$, and otherwise let $R_0=0$ there. On the rows of $X_0$ and the columns of $U_0$, let $R_0=0$. Then $0\leq R_0\leq\one_L$.

Let $S\subseteq X$ and $T\subseteq U$, and let $S_i=S\cap X_i$ and $T_j=T\cap U_j$. All entries of $R_0-(\delta/2)J$ lie in $[-1,1]$, so the rows of $X_0$ and the columns of $U_0$ contribute at most $2\sigma h^2$ to $|(R_0-(\delta/2)J)(S,T)|$, and the pairs that are not $\sigma$-regular contribute at most $\sigma h^2$. If $p_{ij}<\delta/2$, then $R_0=0$ on $X_i\times U_j$ and $(\delta/2)|X_i||U_j|<\tau h^2$ by~\eqref{eq:L-lower-bound}, so these at most $q^2$ pairs contribute at most $q^2\tau h^2\leq\sigma h^2$, as $\tau\ll\beta$.

Now let $(X_i,U_j)$ be $\sigma$-regular with $p_{ij}\geq\delta/2$. If $|S_i|>\sigma|X_i|$ and $|T_j|>\sigma|U_j|$, then
$$|(R_0-(\delta/2)J)(S_i,T_j)|=\frac{\delta}{2p_{ij}}\,|d_L(S_i,T_j)-p_{ij}|\,|S_i||T_j|\leq\sigma|X_i||U_j|.$$
Otherwise $|(R_0-(\delta/2)J)(S_i,T_j)|\leq|S_i||T_j|\leq\sigma|X_i||U_j|$. The $\sigma$-regular pairs with $p_{ij}\geq\delta/2$ therefore contribute at most $\sigma h^2$. Altogether, $|(R_0-(\delta/2)J)(S,T)|\leq5\sigma h^2\leq2\beta h^2$. This proves the claim.
\end{proof}

Let $R_0$ be given by Claim~\ref{claim:matrix-R0}.

\parhead{Scaling down.}
We first make each row sum and each column sum at most $\delta h/2$. Let $S^*\subseteq X$ and $T^*\subseteq U$ be the sets of rows and of columns of $R_0$ with sum larger than $\delta h/2$. Let $\alpha_x=\delta h/(2R_0(x,U))$ for $x\in S^*$ and $\alpha_x=1$ otherwise, and define $\alpha'_u$ in the same way with the column sums $R_0(X,u)$ and the set $T^*$. Let $R_1(x,u)=R_0(x,u)\min\{\alpha_x,\alpha'_u\}$ for all $x$ and $u$. It is easy to check that $0\leq R_1\leq R_0$ and that no row or column sum of $R_1$ exceeds $\delta h/2$.

Note that $(1-\alpha_x)R_0(x,U)=R_0(x,U)-\delta h/2$ for $x\in S^*$, and similarly for $\alpha'_u$. As $1-\min\{\alpha_x,\alpha'_u\}\leq (1-\alpha_x)+(1-\alpha'_u)$, we obtain
\begin{align}
\|R_0-R_1\|_1&\leq \sum_{x\in S^*}\left(R_0(x,U)-\frac{\delta h}{2}\right)+\sum_{u\in T^*}\left(R_0(X,u)-\frac{\delta h}{2}\right)\notag\\
&=(R_0-(\delta/2)J)(S^*,U)+(R_0-(\delta/2)J)(X,T^*)\overset{\eqref{eq:R0-cut}}{\leq}4\beta h^2.\label{eq:scale-l1}
\end{align}

\parhead{Exact row and column sums.}
We now find a matrix $R$ close to $R_0$ with all row sums and all column sums equal to $\delta h/2$. The argument is like the augmenting path proof for matchings. Let $\mathcal{P}$ be the set of matrices $R'$ with $0\leq R'\leq \one_L$ entrywise and with all row sums and all column sums at most $\delta h/2$. As $\mathcal{P}$ is compact and contains $R_1$, we can choose $R\in\mathcal{P}$ that maximizes $R(X,U)-\|R-R_0\|_1/4$. As $R_1\in\mathcal{P}$ and $R_1(X,U)=R_0(X,U)-\|R_0-R_1\|_1$, the choice of $R$ implies
$$R(X,U)-\frac{\|R-R_0\|_1}{4}\geq R_1(X,U)-\frac{\|R_1-R_0\|_1}{4}=R_0(X,U)-\frac{5}{4}\|R_1-R_0\|_1.$$
We rearrange the last display and use $R(X,U)\leq\delta h^2/2$ to obtain
\begin{equation}\label{eq:R-l1}
\begin{split}
\|R-R_0\|_1&\leq 4\big(R(X,U)-R_0(X,U)\big)+5\|R_1-R_0\|_1\\
&\leq 4\big(\delta h^2/2-R_0(X,U)\big)+5\|R_1-R_0\|_1\overset{\eqref{eq:R0-cut},\,\eqref{eq:scale-l1}}{\leq}28\beta h^2.
\end{split}
\end{equation}

We show that every row sum and every column sum of $R$ equals $\delta h/2$. As $R\in\mathcal{P}$, it suffices to show that $R(X,U)=\delta h^2/2$. Suppose to the contrary that $R(X,U)<\delta h^2/2$. Since $R(X,U)$ is the sum of the $h$ row sums and also the sum of the $h$ column sums, there are $x\in X$ with $R(x,U)<\delta h/2$ and $v\in U$ with $R(X,v)<\delta h/2$. We want to augment along a walk $xuyv$ of $L$ (see Figure~\ref{fig:augment}). Let
$$T_x=\{u\in N_L(x):R(x,u)<1\}\qquad\text{and}\qquad S_v=\{y\in N_L(v):R(y,v)<1\}.$$
The number of $u\in N_L(x)$ with $R(x,u)=1$ is at most $R(x,U)<\delta h/2$. As $x$ has degree at least $\delta h$ in $L$, we have $|T_x|>\delta h/2$. In the same way, $|S_v|>\delta h/2$. Then
$$R(S_v,T_x)\geq R_0(S_v,T_x)-\|R-R_0\|_1\overset{\eqref{eq:R0-cut},\,\eqref{eq:R-l1}}{\geq}\frac{\delta}{2}|S_v||T_x|-30\beta h^2\geq \left(\frac{\delta^3}{8}-30\beta\right)h^2>0,$$
where the last inequality holds since $\beta\ll\delta$. Hence there are $y\in S_v$ and $u\in T_x$ with $R(y,u)>0$.

\begin{figure}[ht]
\centering
\begin{tikzpicture}[scale=0.9]
\draw[part] (0,0) rectangle (2.6,4.4);
\draw[part] (5.4,0) rectangle (8.0,4.4);
\node at (1.3,-0.4) {$X$};
\node at (6.7,-0.4) {$U$};
\draw[redpart] (5.7,2.4) rectangle (7.7,4.1);
\node at (7.25,3.75) {$T_x$};
\draw[redpart] (0.3,0.3) rectangle (2.3,2.0);
\node at (0.75,0.65) {$S_v$};
\node[vtx,label=left:{$x$}] (x) at (1.7,3.5) {};
\node[vtx,label=above:{$y$}] (y) at (1.7,1.2) {};
\node[vtx,label=above:{$u$}] (u) at (6.3,3.0) {};
\node[vtx,label=right:{$v$}] (v) at (6.3,0.8) {};
\draw[thick] (x)--node[above,sloped]{$+t$}(u);
\draw[thick] (y)--node[below right,pos=0.6]{$-t$}(u);
\draw[thick] (y)--node[below,sloped]{$+t$}(v);
\end{tikzpicture}
\caption{The augmenting walk $xuyv$ in $L$, with the changes of the entries of $R$.}
\label{fig:augment}
\end{figure}
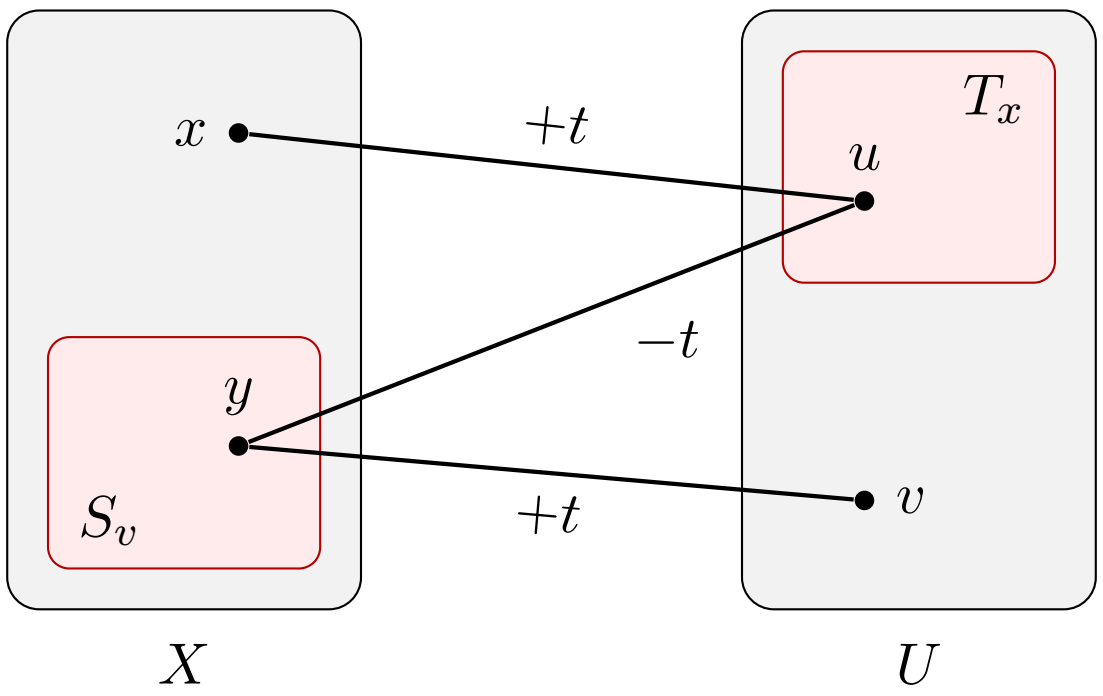

We now augment along the walk $xuyv$ to find a matrix in $\mathcal{P}$ with a larger sum of entries. Let $t>0$ be smaller than $1-R(x,u)$, $R(y,u)$, $1-R(y,v)$, $\delta h/2-R(x,U)$ and $\delta h/2-R(X,v)$. We obtain a matrix $R'$ from $R$ by adding $t$ to the entry $(x,u)$, subtracting $t$ from the entry $(y,u)$ and adding $t$ to the entry $(y,v)$. The row sum of $x$ and the column sum of $v$ increase by $t$, and all other row and column sums do not change. By the choice of $t$, it is easy to check that $R'\in\mathcal{P}$. Moreover, $R'(X,U)=R(X,U)+t$ and $\|R'-R_0\|_1\leq\|R-R_0\|_1+3t$, a contradiction to the choice of $R$, since $t>3t/4$.

\parhead{Spectral norm.}
It remains to show that $\|R-(\delta/2)J\|\leq\eta h$. Let $B=R-(\delta/2)J$. Then all entries of $B$ lie in $[-1,1]$, and $|B(S,T)|\leq 30\beta h^2$ for all $S\subseteq X$ and $T\subseteq U$ by~\eqref{eq:R0-cut} and~\eqref{eq:R-l1}. For $f\in[-1,1]^X$ and $f'\in[-1,1]^U$, the absolute value of $f^{\top}Bf'$ is largest at vectors with entries $\pm 1$, since $f^{\top}Bf'$ is linear in $f$ and in $f'$. For such vectors, let $S_\pm=\{x\in X:f(x)=\pm1\}$ and $T_\pm=\{u\in U:f'(u)=\pm1\}$. Then
$$f^{\top}Bf'=B(S_+,T_+)-B(S_+,T_-)-B(S_-,T_+)+B(S_-,T_-),$$
and so $|f^{\top}Bf'|\leq4\cdot30\beta h^2=120\beta h^2$ for all $f\in[-1,1]^X$ and $f'\in[-1,1]^U$.

As in the proof that every eigenvalue of a graph is at most its maximum degree in absolute value, we look at a largest coordinate of an eigenvector. Let $f\in\mathbb{R}^X$ be an eigenvector of the symmetric matrix $BB^{\top}$ for its largest eigenvalue $\|B\|^2$. We scale $f$ so that all its entries lie in $[-1,1]$ and $|f(y)|=1$ for some $y\in X$. Let $f'\in\mathbb{R}^U$ be the row of $y$ in $B$, so $f'(u)=B(y,u)$. Its entries also lie in $[-1,1]$. We apply the bound on $|f^{\top}Bf'|$ above to this $f$ and to $f'$, and obtain
$$\|B\|^2=|(BB^{\top}f)(y)|=|f^{\top}Bf'|\leq 120\beta h^2.$$
Hence $\|B\|\leq\sqrt{120\beta}\,h\leq\eta h$, since $\beta\ll\eta$. This completes the proof of Lemma~\ref{lem:doubly-stochastic}.
\end{proof}

\section{One random step}\label{sec:random-step}

We prove Lemma~\ref{lem:random-step}. We first prove \ref{item:Q} and \ref{item:S1} by short computations, and then bound the fourth moments in \ref{item:S2} and \ref{item:S3}.

For \ref{item:S2} and \ref{item:S3}, we use a Markov process on the values of $(\psi,\xi)$, where $\xi$ is the family of all variables $\xi_{x,u}$. In each jump of the process, two images of $\psi$ are swapped or one variable $\xi_{x,u}$ is resampled.
A theorem of Huang and Tropp (Lemma~\ref{lem:moment}) bounds a fourth moment by the carr\'e du champ. The carr\'e du champ is a weighted sum of the squared changes under the jumps. The theorem holds if the process is reversible and satisfies a Poincar\'e inequality (Lemma~\ref{lem:poincare}). In the sums of~\ref{item:S3} and in $K_Y$, a swap changes only the terms of the two vertices whose images are swapped and of the vertices which enter or leave $Y$ (Subsection~\ref{subsec:swap}). Lemma~\ref{lem:carre-bound} bounds the carr\'e du champ by a sum over $X$ with a random weight for each vertex. We apply it to a symmetric matrix formed from $K_Y$ for~\ref{item:S2} and to the sums for~\ref{item:S3}. Each of these weights has second moment $O(\rho^4)$ (Lemma~\ref{lem:weight-moment}).

Throughout this section, we fix $\rho$, $H$, $F$, $d_1$, $d_2$, $\pi$, $X$ and $R$ as in Lemma~\ref{lem:random-step}, with the notation of Definition~\ref{def:random-step}. All constants implied by $O(\cdot)$ in this section are absolute.
Recall that $|X|=|U|=h$, $d_1+d_2\leq h/3$ and $d_1d_2\leq\rho h$. The last bound says that a vertex $x\in X$ has $O(\rho)$ conflicts with other vertices of $X$ in expectation, since each of its at most $d_1$ neighbors in $X$ is placed at a neighbor of $\psi(x)$ with probability at most $d_2/(h-1)$.

\subsection{Proofs of \texorpdfstring{\ref{item:Q}}{(Q1)} and \texorpdfstring{\ref{item:S1}}{(S1)}}\label{subsec:Q-S1}

Let $\psi:X\to U$ be a bijection and $x\in X$, and let
$$N_\psi(x)=N_H(x)\cap\psi^{-1}(N_F(\psi(x))).$$
As $K^{\psi}_X(x,\psi(x))=|N_\psi(x)|$, the definition of a conflict-free vertex shows that
\begin{equation}\label{eq:conflict-free}
x \text{ is conflict-free for $\psi$} \quad\text{if and only if}\quad x\psi(x)\in E(L) \text{ and } N_\psi(x)=\emptyset.
\end{equation}

\parhead{Proof of \ref{item:Q}.}
Let $xu$ be an edge of $L$, and let $\psi:X\to U$ be a uniformly random bijection.
Let $y_1,\dots,y_a$ be the neighbors of $x$ in $X$, so that $a\leq d_1$.
Note that by~\eqref{eq:conflict-free}, conditioned on $\psi(x)=u$, the vertex $x$ is conflict-free for $\psi$ if and only if $\psi(y_i)\notin N_F(u)$ for every $i\in[a]$.
For $0\leq i\leq a-1$, conditioned on $\psi(x)=u$ and on any values of $\psi(y_1),\dots,\psi(y_i)$ outside $N_F(u)$, the image $\psi(y_{i+1})$ is uniform among the elements of $U$ other than $u$ and these $i$ images. There are at least $h-d_1$ such elements, and at most $d_2$ of them lie in $N_F(u)$.
Multiplying the conditional probabilities and using $\log(1-z)\geq -z/(1-z)$ for $0\leq z<1$, we obtain
$$Q(x,u)\geq\Big(1-\frac{d_2}{h-d_1}\Big)^{d_1}\geq\exp\Big(-\frac{d_1d_2}{h-d_1-d_2}\Big)\geq e^{-3\rho/2},$$
where the last inequality holds since $d_1+d_2\leq h/3$ and $d_1d_2\leq\rho h$.

\parhead{Proof of \ref{item:S1}.}
Let $x\in X$ and $u\in U$.
As $\Pr[\psi(x)=u]=1/h$ and $\xi_{x,u}$ is independent of $\psi$, we have $\Pr[x\in Y\text{ and }\psi(x)=u]=Q(x,u)\Pr[\xi_{x,u}=1]/h=R(x,u)/h$. The last equality also holds if $Q(x,u)=0$, as $0\leq R\leq Q$.
This proves \ref{item:S1}.

\subsection{What a swap changes}\label{subsec:swap}

For~\ref{item:S2} and~\ref{item:S3}, we need to know how $Y$ changes when we swap the images of two vertices of $X$. For example, the number of neighbors of a vertex of $H$ which become fixed is one of the sums $f(Y)$ in~\ref{item:S3}, and a swap changes it only through the vertices which enter or leave $Y$. Let $I_x=\one[x\in Y]$ for $x\in X$. By the definition of $Y$, we have
\begin{equation}\label{eq:indicator}
I_x=\one[x\text{ is conflict-free for $\psi$}]\cdot\xi_{x,\psi(x)}.
\end{equation}
Recall that $J_{y,u}$ is the $V(H)\times V$ matrix with ones on $N_H(y)\times N_F(u)$ and zeros elsewhere. As $\pi_\psi(y)=\psi(y)$ for $y\in Y$, we can see from~\eqref{eq:K-Y} that
\begin{equation}\label{eq:K-sum}
K_Y=\sum_{y\in X} I_y J_{y,\psi(y)}.
\end{equation}

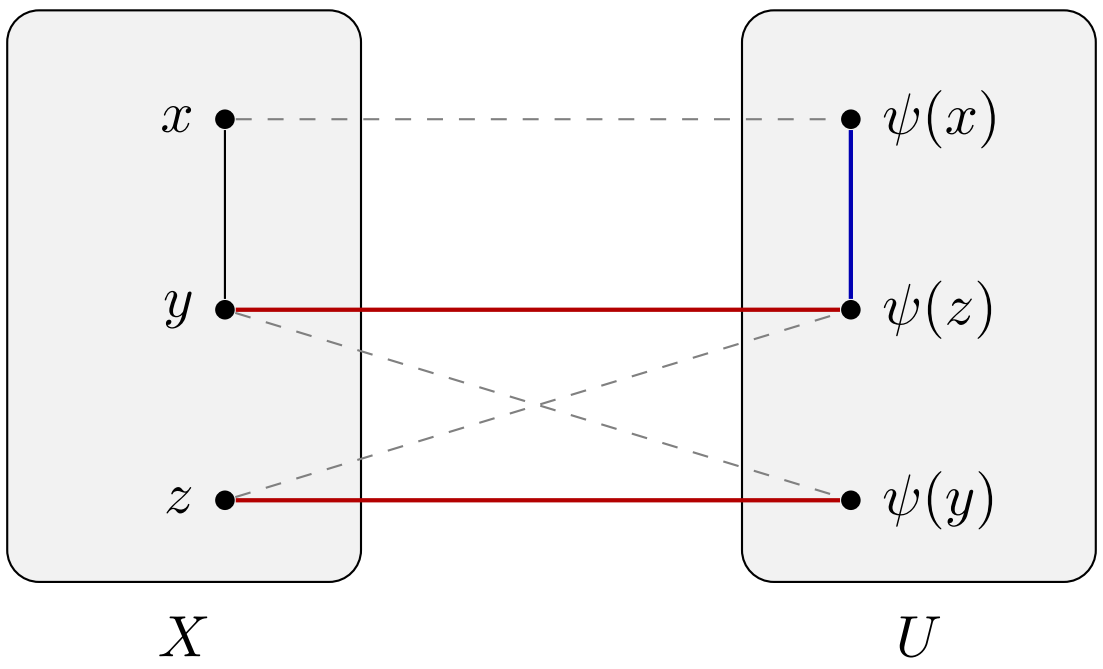
\begin{figure}[ht]
\centering
\begin{tikzpicture}[scale=0.9]
\draw[part] (0,0) rectangle (2.6,4.2);
\draw[part] (5.4,0) rectangle (8.0,4.2);
\node at (1.3,-0.4) {$X$};
\node at (6.7,-0.4) {$U$};
\node[vtx,label=left:{$x$}] (x) at (1.6,3.4) {};
\node[vtx,label=left:{$y$}] (y) at (1.6,2.0) {};
\node[vtx,label=left:{$z$}] (z) at (1.6,0.6) {};
\node[vtx,label=right:{$\psi(x)$}] (px) at (6.2,3.4) {};
\node[vtx,label=right:{$\psi(z)$}] (pz) at (6.2,2.0) {};
\node[vtx,label=right:{$\psi(y)$}] (py) at (6.2,0.6) {};
\draw[dashed,black!50] (x)--(px) (y)--(py) (z)--(pz);
\draw[red!70!black,thick] (y)--(pz) (z)--(py);
\draw (x)--(y);
\draw[fedge] (px)--(pz);
\end{tikzpicture}
\caption{A swap of $y$ and $z$, with the new images in red. As $\psi(z)$ is a neighbor of $\psi(x)$, the swap makes $xy$ a conflict, so $x\in T(y,z)$.}
\label{fig:swap}
\end{figure}

Let $y,z\in X$ be distinct and let $x\in X\setminus\{y,z\}$. The swap of $y$ and $z$ leaves $\psi(x)$ and $\xi$ unchanged, so by~\eqref{eq:conflict-free} and~\eqref{eq:indicator} it can change $I_x$ only if it changes $N_\psi(x)$. As only $y$ and $z$ get new images, $N_\psi(x)$ can change only if $x$ is adjacent in $H$ to $y$ or $z$ and $\psi(x)$ is adjacent in $F$ to $\psi(y)$ or $\psi(z)$ (see Figure~\ref{fig:swap}). The swap can therefore change $I_x$ only for $x$ in the set
$$T(y,z)=\{y,z\}\cup\Big(\big(N_H(y)\cup N_H(z)\big)\cap\psi^{-1}\big(N_F(\psi(y))\cup N_F(\psi(z))\big)\Big).$$
As $f(Y)=\sum_{x\in X}I_xf(x)$ and $f'(W)=\sum_{x\in X}I_xf'(\psi(x))$, the swap can change only the terms of the vertices of $T(y,z)$ in these sums and, by~\eqref{eq:K-sum}, in $K_Y$.

\subsection{A Markov process and the moment inequality}

We first define reversibility, the carr\'e du champ and the Poincar\'e inequality.

\begin{definition}\label{def:markov}
Let $\Omega$ be a finite set and $\Pr$ a probability measure on $\Omega$.
Consider a continuous-time Markov process on $\Omega$ with jump rates $\kappa(\omega,\omega')\geq 0$.
We use only the rates $\kappa(\omega,\omega')$ as weights of the ordered pairs $(\omega,\omega')$, and we never run the process.
The process is \emph{reversible} with respect to $\Pr$ if $\Pr(\omega)\kappa(\omega,\omega')=\Pr(\omega')\kappa(\omega',\omega)$ for all $\omega,\omega'\in\Omega$.
The \emph{carr\'e du champ} of a function $\Phi$ from $\Omega$ to the $m\times m$ real symmetric matrices is the function $\Gamma(\Phi)$ on $\Omega$ given by
\begin{equation}\label{eq:carre-du-champ}
\Gamma(\Phi)(\omega)=\frac{1}{2}\sum_{\omega'\in\Omega}\kappa(\omega,\omega')\big(\Phi(\omega')-\Phi(\omega)\big)^2\qquad\text{for }\omega\in\Omega.
\end{equation}
We write $\E$ for the expectation with respect to $\Pr$, and $\operatorname{Var}(f)=\E[(f-\E f)^2]$ for a real function $f$ on $\Omega$.
The process satisfies a \emph{Poincar\'e inequality with constant $1$} if $\operatorname{Var}(f)\leq\E\Gamma(f)$ for every function $f:\Omega\to\mathbb{R}$.
\end{definition}

Thus $\Gamma(\Phi)(\omega)$ measures how much $\Phi$ changes per unit time when the process starts at $\omega$. Each jump from $\omega$ contributes its squared change, weighted by half its rate. By the Poincar\'e inequality, a real function $f$ with small $\E\Gamma(f)$ is close to its expectation in mean square.

For example, let $\mathcal{G}$ be an $r$-regular graph on $\Omega$ with $|\Omega|\geq2$ and adjacency matrix $A_{\mathcal G}$, let $\Pr$ be uniform, and let $\kappa(\omega,\omega')=\kappa_0$ if $\omega\omega'\in E(\mathcal G)$ and $\kappa(\omega,\omega')=0$ otherwise, where $\kappa_0>0$. Then
$$|\Omega|\,\E\Gamma(f)=\kappa_0\sum_{\omega\omega'\in E(\mathcal G)}\big(f(\omega)-f(\omega')\big)^2=\kappa_0\big(r\|f\|^2-f^{\top}A_{\mathcal G}f\big),$$
so the Poincar\'e inequality with constant $1$ holds if and only if the second largest eigenvalue of $A_{\mathcal G}$ is at most $r-1/\kappa_0$.

We need the following lemma. Informally, the lemma is a matrix version of the Efron--Stein inequality for fourth moments. As in that inequality, the changes need to be small only on average.

\begin{lemma}\label{lem:moment}
Consider a Markov process on a finite set $\Omega$ which is reversible with respect to a probability measure $\Pr$ and satisfies a Poincar\'e inequality with constant $1$.
Let $\Phi$ be a function from $\Omega$ to the $m\times m$ real symmetric matrices.
Then $\E\tr[(\Phi-\E \Phi)^4]\leq 64\,\E\tr[\Gamma(\Phi)^2]$.
\end{lemma}

Lemma~\ref{lem:moment} is the fourth-moment case of~\cite[Theorem~7.1]{HT21}, with the same constant. Huang and Tropp state their theorem for general Markov processes, with the carr\'e du champ defined by a limit. For finite $\Omega$, we give a short direct proof in \appB{}. We now define our Markov process.

\begin{definition}\label{def:our-process}
Recall that $|X|=|U|=h$, and let $\Psi$ be the set of bijections from $X$ to $U$.
Let $\Omega=\Psi\times\{0,1\}^{X\times U}$, and let $\Pr$ be the product of the uniform measure on $\Psi$ and the distributions of the variables $\xi_{x,u}$, that is, the distribution of $(\psi,\xi)$.
For $\omega=(\psi,\xi)\in\Omega$ and distinct $y,z\in X$, let $\omega^{yz}=(\psi^{yz},\xi)$, where $\psi^{yz}$ is obtained from $\psi$ by swapping the images of $y$ and $z$.
For $x\in X$, $u\in U$ and $\iota\in\{0,1\}$, let $\omega^{x,u,\iota}$ be obtained from $\omega$ by setting the coordinate $\xi_{x,u}$ to $\iota$.
Our Markov process on $\Omega$ has the jump rates
$$\kappa(\omega,\omega^{yz})=\frac1h\quad\text{for }\{y,z\}\in\tbinom{X}{2}\qquad\text{and}\qquad\kappa(\omega,\omega^{x,u,\iota})=\Pr[\xi_{x,u}=\iota]$$
for $x\in X$, $u\in U$ and $\iota\in\{0,1\}$ with $\omega^{x,u,\iota}\neq\omega$, and all other jump rates are $0$.
\end{definition}

In words, for each pair of distinct vertices of $X$, the process swaps their images at rate $1/h$, and it resamples each variable $\xi_{x,u}$ from its distribution at rate $1$. We regard $I_x$, $Y$, $W$ and $K_Y$ as functions of $\omega=(\psi,\xi)\in\Omega$.

We write $\Delta_{yz}\Phi(\omega)=\Phi(\omega^{yz})-\Phi(\omega)$ and $\Delta_{x,u,\iota}\Phi(\omega)=\Phi(\omega^{x,u,\iota})-\Phi(\omega)$.
By \eqref{eq:carre-du-champ},
\begin{equation}\label{eq:Gamma-parts}
\Gamma(\Phi)=\Gamma_\psi(\Phi)+\Gamma_\xi(\Phi),
\end{equation}
where
$$\Gamma_\psi(\Phi)=\frac{1}{2h}\sum_{\{y,z\}\in\binom{X}{2}}(\Delta_{yz}\Phi)^2 \qquad\text{and}\qquad
\Gamma_\xi(\Phi)=\frac{1}{2}\sum_{x,u,\iota}\Pr[\xi_{x,u}=\iota]\,(\Delta_{x,u,\iota}\Phi)^2.$$

\begin{lemma}\label{lem:poincare}
Let $X$ and $U$ be sets of the same size $h\geq 1$, and let the variables $\xi_{x,u}$ for $x\in X$ and $u\in U$ have arbitrary distributions on $\{0,1\}$.
Then the Markov process of Definition~\ref{def:our-process} for these sets and variables is reversible with respect to $\Pr$ and satisfies a Poincar\'e inequality with constant $1$.
\end{lemma}

For the swaps alone, Lemma~\ref{lem:poincare} says that the random transposition walk, which picks two vertices of $X$ independently and uniformly at random and swaps their images, has spectral gap at least $2/h$. The bound $2/h$ follows from the computation of the whole spectrum of the walk by Diaconis and Shahshahani~\cite{DS81}. Since the variables $\xi_{x,u}$ are independent coordinates, their resampling adds one term for each of them, by the Efron--Stein inequality. We give a direct proof of Lemma~\ref{lem:poincare} in \appB{}.

\subsection{The carr\'e du champ}

In this subsection and the next, we prove one moment bound. In Subsection~\ref{subsec:S2-S3}, we deduce \ref{item:S2} and \ref{item:S3} from this bound. For real symmetric matrices, $M\preceq M'$ means that $M'-M$ is positive semidefinite. For $x\in X$ and $u\in U$, let $Z_{x,u}$ be a fixed real symmetric $m\times m$ matrix, and let $G_x$ and $G'_u$ be fixed positive semidefinite $m\times m$ matrices with $Z_{x,u}^2\preceq G_x+G'_u$. Let $\Phi=\sum_{x\in X}I_xZ_{x,\psi(x)}$. We will show that
\begin{equation}\label{eq:moment-general}
\E\tr[(\Phi-\E \Phi)^4]=O(\rho^4)\bigg(\tr\Big[\Big(\sum_{x\in X}G_x\Big)^2\Big]+\tr\Big[\Big(\sum_{u\in U}G'_u\Big)^2\Big]\bigg).
\end{equation}

The matrix $Z_{x,u}$ is the term that a vertex $x$ adds to $\Phi$ if $x\in Y$ and $\psi(x)=u$. For \ref{item:S3}, $Z_{x,u}$ is $f(x)$ or $f'(u)$, and $\Phi$ is $f(Y)=\sum_{x\in Y}f(x)$ or $f'(W)=\sum_{u\in W}f'(u)$. For \ref{item:S2}, $\Phi$ is a symmetric matrix made from $K_Y$.

For distinct $y,z\in X$, let $\ell(y,z)=2+|T(y,z)|$, with $T(y,z)$ as in Subsection~\ref{subsec:swap}. For $x\in X$, let
$$\nu_x=1+\frac1h\sum_{\{y,z\}\in\binom X2:\,x\in T(y,z)}\ell(y,z).$$
Each pair $\{y,z\}$ with $x\in T(y,z)$ contributes $\ell(y,z)/h$ to $\nu_x$. In Lemma~\ref{lem:carre-bound}, $\ell(y,z)$ bounds the number of terms we add or remove when we swap the images of $y$ and $z$. The factor $1/h$ is the rate of the swap, and the term $1$ is for resampling. Like $T(y,z)$ and $\ell(y,z)$, the weights $\nu_x$ depend only on $\psi$. We omit $\psi$ from the notation.

The proof of~\eqref{eq:moment-general} has the following three steps.
\begin{align*}
\E\tr[(\Phi-\E\Phi)^4]&\leq64\,\E\tr[\Gamma(\Phi)^2]&&\text{(Lemmas~\ref{lem:moment} and~\ref{lem:poincare})},\\
\Gamma(\Phi)&\preceq\sum_{x\in X}\nu_x\big(G_x+G'_{\psi(x)}\big)&&\text{(Lemma~\ref{lem:carre-bound})},\\
\E[\nu_x^2\mid\psi(x)=u]&=O(\rho^4)&&\text{(Lemma~\ref{lem:weight-moment})}.
\end{align*}
We first deduce~\eqref{eq:moment-general} from these estimates, and then prove the two bounds involving $\nu_x$.

\parhead{Proof of~\eqref{eq:moment-general}.}
Let $x\in X$ and $u\in U$. Taking expectations in the conditional bound of Lemma~\ref{lem:weight-moment} yields $\E[\nu_x^2]=O(\rho^4)$. As $\Pr[\psi(y)=u]=1/h$ for $y\in X$, we also have
$$\E[\nu_{\psi^{-1}(u)}^2]=\frac1h\sum_{y\in X}\E[\nu_y^2\mid\psi(y)=u]=O(\rho^4).$$
Together with the Cauchy--Schwarz inequality, these bounds imply that
\begin{equation}\label{eq:weight-product}
\E[\nu_x\nu_y]=O(\rho^4)\qquad\text{and}\qquad\E\big[\nu_{\psi^{-1}(u)}\nu_{\psi^{-1}(v)}\big]=O(\rho^4)\qquad\text{for all $x,y\in X$ and $u,v\in U$.}
\end{equation}

For positive semidefinite matrices $M\preceq M'$, we have
\begin{equation}\label{eq:trace-order}
\tr M'^2-\tr M^2=\tr\big((M'-M)(M'+M)\big)\geq 0,
\end{equation}
since the trace of a product of two positive semidefinite matrices is nonnegative. Let $M_1=\sum_{x\in X}\nu_xG_x$ and $M_2=\sum_{x\in X}\nu_xG'_{\psi(x)}=\sum_{v\in U}\nu_{\psi^{-1}(v)}G'_v$. Lemma~\ref{lem:carre-bound} and \eqref{eq:trace-order} imply that $\tr[\Gamma(\Phi)^2]\leq\tr[(M_1+M_2)^2]\leq 2\tr M_1^2+2\tr M_2^2$. As $\tr(G_xG_y)\geq 0$, \eqref{eq:weight-product} yields
$$\E\tr M_1^2=\sum_{x,y\in X}\E[\nu_x\nu_y]\tr(G_xG_y)=O(\rho^4)\tr\Big[\Big(\sum_{x\in X}G_x\Big)^2\Big],$$
and in the same way for $M_2$. Now \eqref{eq:moment-general} follows from Lemmas~\ref{lem:moment} and~\ref{lem:poincare}.

We now prove the bound on $\Gamma(\Phi)$.

\begin{lemma}\label{lem:carre-bound}
Let $Z_{x,u}$ for $x\in X$ and $u\in U$ be fixed real symmetric $m\times m$ matrices, and let $G_x$ and $G'_u$ be fixed positive semidefinite $m\times m$ matrices with $Z_{x,u}^2\preceq G_x+G'_u$. Let $\Phi=\sum_{x\in X}I_xZ_{x,\psi(x)}$. Then, for every $\omega=(\psi,\xi)\in\Omega$,
$$\Gamma(\Phi)\preceq\sum_{x\in X}\nu_x\big(G_x+G'_{\psi(x)}\big).$$
\end{lemma}

\begin{proof}
Let $\omega=(\psi,\xi)\in\Omega$.
We will use the following matrix form of the Cauchy--Schwarz inequality. For real symmetric $m\times m$ matrices $M_1,\dots,M_s$,
\begin{equation}\label{eq:loewner}
\Big(\sum_{i=1}^s M_i\Big)^2\preceq s\sum_{i=1}^s M_i^2.
\end{equation}
As for real numbers, the right side minus the left side is the positive semidefinite matrix $\sum_{i<j}(M_i-M_j)^2$.

\parhead{The swap part.}
Let $y,z\in X$ be distinct.
For $x\notin\{y,z\}$, the swap changes the term $I_xZ_{x,\psi(x)}$ of $\Phi$ only if $x\in T(y,z)$, and then by $\pm Z_{x,\psi(x)}$. The terms of $y$ and $z$ change from $I_y(\omega)Z_{y,\psi(y)}$ and $I_z(\omega)Z_{z,\psi(z)}$ to $I_y(\omega^{yz})Z_{y,\psi(z)}$ and $I_z(\omega^{yz})Z_{z,\psi(y)}$. Thus $\Delta_{yz}\Phi$ is a sum of at most ${(|T(y,z)|-2)+4=\ell(y,z)}$ terms of the form $\pm Z_{x,u}$ with $x\in T(y,z)$. When we bound the square of each term by $Z_{x,u}^2\preceq G_x+G'_u$, each of $G_y,G_z,G'_{\psi(y)},G'_{\psi(z)}$ occurs at most twice. Hence, by~\eqref{eq:loewner},
$$\big(\Delta_{yz}\Phi\big)^2\preceq2\ell(y,z)\sum_{x\in T(y,z)}\big(G_x+G'_{\psi(x)}\big).$$
If we sum over all pairs $\{y,z\}$ with the factor $1/(2h)$ and exchange the sums, then we obtain
$$\Gamma_\psi(\Phi)\preceq\sum_{x\in X}(\nu_x-1)\big(G_x+G'_{\psi(x)}\big).$$

\parhead{The resampling part.}
Let $x\in X$, $u\in U$ and $\iota\in\{0,1\}$.
By \eqref{eq:indicator}, the variable $\xi_{x,u}$ appears only in $I_x$, and only if $u=\psi(x)$.
Therefore $\Delta_{x,u,\iota}\Phi$ is $0$ if $u\neq\psi(x)$, and it is $0$ or $\pm Z_{x,\psi(x)}$ if $u=\psi(x)$.
As $\sum_{\iota}\Pr[\xi_{x,u}=\iota]=1$, this gives
$$\Gamma_\xi(\Phi)\preceq\frac{1}{2}\sum_{x\in X}\big(G_x+G'_{\psi(x)}\big).$$
Adding the two parts and using that $G_x+G'_{\psi(x)}$ is positive semidefinite and $(\nu_x-1)+1/2\leq\nu_x$, we obtain the lemma.
\end{proof}

\subsection{Moments of \texorpdfstring{$\nu_x$}{nu\_x}}\label{subsec:weights}

Throughout this subsection, $\psi$ is a uniformly random element of $\Psi$.
We first bound the second moment of $\ell(y,z)$. If we condition on the images of $y$, $z$ and at most three further vertices, then $\ell(y,z)$ is at most $7$ plus a hypergeometric random variable with expectation $O(\rho)$. The variance of this variable is at most its expectation, so the conditional second moment of $\ell(y,z)$ is $O(\rho^2)$. Then we bound the second moment of $\nu_x$. The vertex $x$ typically lies in $T(y,z)$ only for $O(\rho h)$ pairs $\{y,z\}$, so $\nu_x$ is typically $O(\rho^2)$. For two pairs $\{y,z\}$ and $\{y',z'\}$, the images of $x$, $y$, $z$, $y'$ and $z'$ determine whether $x$ lies in both $T(y,z)$ and $T(y',z')$. This is why we condition on up to five images.

\begin{lemma}\label{lem:conditioned-moment}
Let $y,z\in X$ be distinct and let $B\subseteq X$ contain $y,z$, with $|B|\leq5$. Conditioned on any values of $\psi$ on $B$, we have $\E[\ell(y,z)^2]=O(\rho^2)$.
\end{lemma}

\begin{proof}
We condition on the values of $\psi$ on $B$. The restriction of $\psi$ to $X\setminus B$ is then a uniformly random bijection onto $U\setminus\psi(B)$. Let
$$N=(N_H(y)\cup N_H(z))\cap(X\setminus B),\qquad N'=(N_F(\psi(y))\cup N_F(\psi(z)))\cap(U\setminus\psi(B))$$
and $t=|N\cap\psi^{-1}(N')|$. Then $\ell(y,z)\leq2+|B|+t\leq7+t$. We have $h-|B|\geq h/6$, as $h\geq3(d_1+d_2)\geq6$ and $|B|\leq5$. Since $|N|\leq2d_1$ and $|N'|\leq2d_2$, we obtain $\E t=|N||N'|/(h-|B|)\leq24d_1d_2/h\leq24\rho$. For distinct $a,b\in N$, the events $\psi(a)\in N'$ and $\psi(b)\in N'$ are negatively correlated, since $\psi(a)\neq\psi(b)$. Summing over the ordered pairs $(a,b)$, we obtain $\E[t(t-1)]\leq(\E t)^2$. Hence $\E[t^2]\leq(\E t)^2+\E t=O(\rho^2)$, as $\rho\geq1$, and therefore $\E[\ell(y,z)^2]\leq\E[(7+t)^2]=O(\rho^2)$.
\end{proof}

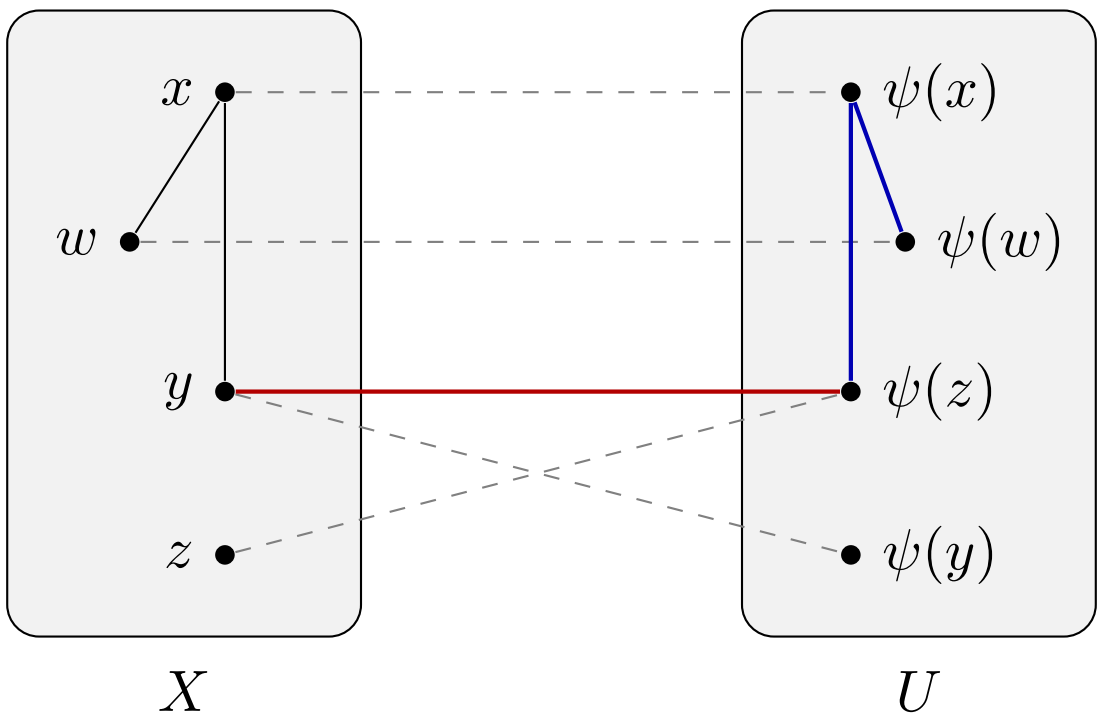
\begin{figure}[ht]
\centering
\begin{tikzpicture}[scale=0.9]
\draw[part] (0,0) rectangle (2.6,4.6);
\draw[part] (5.4,0) rectangle (8.0,4.6);
\node at (1.3,-0.4) {$X$};
\node at (6.7,-0.4) {$U$};
\node[vtx,label=left:{$x$}] (x) at (1.6,4.0) {};
\node[vtx,label=left:{$w$}] (w) at (0.9,2.9) {};
\node[vtx,label=left:{$y$}] (y) at (1.6,1.8) {};
\node[vtx,label=left:{$z$}] (z) at (1.6,0.6) {};
\node[vtx,label=right:{$\psi(x)$}] (u) at (6.2,4.0) {};
\node[vtx,label=right:{$\psi(w)$}] (pw) at (6.6,2.9) {};
\node[vtx,label=right:{$\psi(z)$}] (pz) at (6.2,1.8) {};
\node[vtx,label=right:{$\psi(y)$}] (py) at (6.2,0.6) {};
\draw[dashed,black!50] (x)--(u) (w)--(pw) (y)--(py) (z)--(pz);
\draw (x)--(w);
\draw (x)--(y);
\draw[fedge] (u)--(pw);
\draw[fedge] (u)--(pz);
\draw[red!70!black,thick] (y)--(pz);
\end{tikzpicture}
\caption{The pairs $\{y,z\}$ with $x\in T(y,z)$, besides those containing $x$. A pair can contain a vertex $w$ of $N_\psi(x)$, or it can be a pair $\{y,z\}$ with $y\in N_H(x)$ and $\psi(z)\in N_F(\psi(x))$, as the red line shows.}
\label{fig:swap-pairs}
\end{figure}

\begin{lemma}\label{lem:weight-moment}
For all $x\in X$ and $u\in U$, we have $\E[\nu_x^2\mid\psi(x)=u]=O(\rho^4)$.
\end{lemma}

\begin{proof}
Fix $x\in X$ and $u\in U$, and write $\E'$ for expectation conditioned on $\psi(x)=u$. Let $m_x$ be the number of pairs $\{y,z\}\in\binom X2$ with $x\in T(y,z)$.
There are at most $h-1$ pairs containing $x$ and at most $(h-1)|N_\psi(x)|$ pairs containing a vertex of $N_\psi(x)$. Every remaining pair $\{y,z\}$ with $x\in T(y,z)$ has one endpoint in $N_H(x)$, and the image of the other endpoint lies in $N_F(u)$, since an endpoint with both properties would lie in $N_\psi(x)$. There are at most $d_1d_2\leq\rho h$ such pairs (see Figure~\ref{fig:swap-pairs}). Thus, by~\eqref{eq:loewner} with $s=3$,
$$m_x^2\leq\big(h+h|N_\psi(x)|+\rho h\big)^2\leq3\big(h^2+h^2|N_\psi(x)|^2+\rho^2h^2\big).$$
As $N_\psi(x)\subseteq T(x,z)$ for every $z\in X\setminus\{x\}$, we have $|N_\psi(x)|\leq\ell(x,z)$. Applying Lemma~\ref{lem:conditioned-moment} with $B=\{x,z\}$, we obtain $\E'[|N_\psi(x)|^2]=O(\rho^2)$, and hence $\E'[m_x^2]=O(\rho^2h^2)$.

By the definition of $\nu_x$,
$$(\nu_x-1)^2=\frac{1}{h^2}\sum_{\{y,z\},\{y',z'\}\in\binom{X}{2}}\one[x\in T(y,z)]\,\one[x\in T(y',z')]\,\ell(y,z)\,\ell(y',z').$$
For each term, we condition on the images of the at most five vertices in $\{x,y,z,y',z'\}$. These images determine both indicators $\one[x\in T(y,z)]$ and $\one[x\in T(y',z')]$. Using Lemma~\ref{lem:conditioned-moment} with $B=\{x,y,z,y',z'\}$ and the conditional Cauchy--Schwarz inequality, we can bound the conditional expectation of $\ell(y,z)\ell(y',z')$ by $O(\rho^2)$. Summing over the choices of both pairs, we obtain $\E'[(\nu_x-1)^2]=O(\rho^2\,\E'[m_x^2]/h^2)=O(\rho^4)$. As $\rho\geq1$, the same bound holds for $\E'[\nu_x^2]$.
\end{proof}

\subsection{Proofs of \texorpdfstring{\ref{item:S2}}{(S2)} and \texorpdfstring{\ref{item:S3}}{(S3)}}\label{subsec:S2-S3}

We now choose $Z_{x,u}$, $G_x$ and $G'_u$ in~\eqref{eq:moment-general}. We start with \ref{item:S3}, where all matrices are $1\times1$.

\parhead{Proof of \ref{item:S3}.}
Let $f:X\to\mathbb{R}$ and $f':U\to\mathbb{R}$. We apply~\eqref{eq:moment-general} to $f(Y)=\sum_{x\in X}I_xf(x)$ and $f'(W)=\sum_{x\in X}I_xf'(\psi(x))$ with the $1\times 1$ matrices
$$Z_{x,u}=f(x),\quad G_x=f(x)^2,\quad G'_u=0\qquad\text{and}\qquad Z_{x,u}=f'(u),\quad G_x=0,\quad G'_u=f'(u)^2,$$
respectively. As $1/C\ll 1/\rho$, this proves both bounds in~\ref{item:S3}.

\parhead{Proof of \ref{item:S2}.}
As $K_Y$ is not symmetric, we use its Hermitian dilation. For a $V(H)\times V$ matrix $M$, its \emph{Hermitian dilation} $\mathcal{D}(M)$ is the symmetric matrix with rows and columns indexed by the disjoint union of $V(H)$ and $V$ given by
$$\mathcal{D}(M)=\begin{pmatrix}0&M\\ M^{\top}&0\end{pmatrix}.$$
The map $\mathcal{D}$ is linear, and by block multiplication, we have $\mathcal{D}(M)^2=\operatorname{diag}(MM^{\top},M^{\top}M)$, where $\operatorname{diag}(\cdot,\cdot)$ is the block diagonal matrix with the given diagonal blocks, indexed by $V(H)$ and $V$. Hence $\tr[\mathcal{D}(M)^4]=2\tr[(MM^{\top})^2]\geq 2\|M\|^4$, by the cyclicity of the trace and since $\|M\|^2$ is the largest eigenvalue of $MM^{\top}$.

Recall that $J_{y,v}=\one_{N_H(y)}\one_{N_F(v)}^{\top}$. For $y\in V(H)$ and $v\in V$, let
\begin{alignat*}{2}
\Pi_y&=\one_{N_H(y)}\one_{N_H(y)}^{\top},&\qquad G_y&=\operatorname{diag}(d_2\Pi_y,0),\\
\Pi'_v&=\one_{N_F(v)}\one_{N_F(v)}^{\top},&\qquad G'_v&=\operatorname{diag}(0,d_1\Pi'_v).
\end{alignat*}
As $d_F(v)\leq d_2$ and $d_H(y)\leq d_1$, we have
$$\mathcal{D}(J_{y,v})^2=\operatorname{diag}\big(J_{y,v}J_{y,v}^{\top},\ J_{y,v}^{\top}J_{y,v}\big)=\operatorname{diag}\big(d_F(v)\Pi_y,\ d_H(y)\Pi'_v\big)\preceq G_y+G'_v.$$
By \eqref{eq:K-sum}, $\Phi=\mathcal{D}(K_Y)$ has the form of Lemma~\ref{lem:carre-bound} with $Z_{x,u}=\mathcal{D}(J_{x,u})$ and these matrices $G_x$ and $G'_u$. Moreover $\Phi-\E \Phi=\mathcal{D}(K_Y-\E K_Y)$, and so $\|K_Y-\E K_Y\|^4\leq\tr[(\Phi-\E \Phi)^4]$.

Since $\tr(\Pi_x\Pi_y)=|N_H(x)\cap N_H(y)|^2$, and as a vertex $z$ lies in $N_H(x)\cap N_H(y)$ if and only if $x,y\in N_H(z)$,
\begin{align*}
\tr\Big[\Big(\sum_{x\in X}\Pi_x\Big)^2\Big]&\leq\sum_{x,y\in V(H)}|N_H(x)\cap N_H(y)|^2\leq d_1\sum_{x,y\in V(H)}|N_H(x)\cap N_H(y)|\\
&=d_1\sum_{z\in V(H)}d_H(z)^2\leq nd_1^3,
\end{align*}
and in the same way $\tr[(\sum_{u\in U}\Pi'_u)^2]\leq nd_2^3$. Hence
$$\tr\Big[\Big(\sum_{x\in X}G_x\Big)^2\Big]\leq nd_1^3d_2^2\qquad\text{and}\qquad\tr\Big[\Big(\sum_{u\in U}G'_u\Big)^2\Big]\leq nd_1^2d_2^3.$$
As $d_1+d_2\leq 2\max\{d_1,d_2\}=2d_1d_2/\min\{d_1,d_2\}$ and $d_1d_2\leq\rho h\leq\rho n$, we obtain from~\eqref{eq:moment-general} that
$$\E[\|K_Y-\E K_Y\|^4]=O\big(\rho^4\,n(d_1d_2)^2(d_1+d_2)\big)=O\Big(\frac{\rho^7\,n^4}{\min\{d_1,d_2\}}\Big).$$
As $1/C\ll 1/\rho$, this proves \ref{item:S2} and completes the proof of Lemma~\ref{lem:random-step}.
\qed

\section{Packing the remaining vertices}\label{sec:last-step}

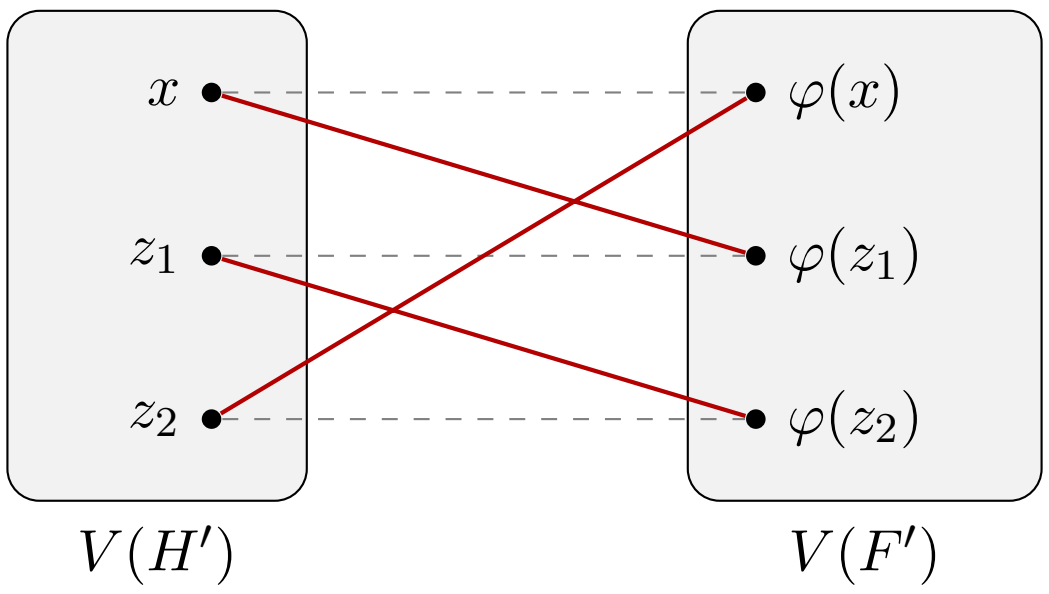
\begin{figure}[ht]
\centering
\begin{tikzpicture}[scale=0.9]
\draw[part] (0,0) rectangle (2.2,3.6);
\draw[part] (5,0) rectangle (7.6,3.6);
\node at (1.1,-0.4) {$V(H')$};
\node at (6.3,-0.4) {$V(F')$};
\node[vtx,label=left:{$x$}] (a1) at (1.5,3) {};
\node[vtx,label=left:{$z_1$}] (a2) at (1.5,1.8) {};
\node[vtx,label=left:{$z_2$}] (a3) at (1.5,0.6) {};
\node[vtx,label=right:{$\varphi(x)$}] (b1) at (5.5,3) {};
\node[vtx,label=right:{$\varphi(z_1)$}] (b2) at (5.5,1.8) {};
\node[vtx,label=right:{$\varphi(z_2)$}] (b3) at (5.5,0.6) {};
\draw[dashed,black!50] (a1)--(b1) (a2)--(b2) (a3)--(b3);
\draw[red!70!black,thick] (a1)--(b2) (a2)--(b3) (a3)--(b1);
\end{tikzpicture}
\caption{The rotation in the proof of Lemma~\ref{lem:last-step}. The bijection $\varphi'$ (red) places $x$, $z_1$ and $z_2$ at $\varphi(z_1)$, $\varphi(z_2)$ and $\varphi(x)$, and the red pairs are edges of $L_\varphi$.}
\label{fig:triangle}
\end{figure}

Recall that Lemma~\ref{lem:last-step} gives a packing along the edges of $L$ if $H'$ has small maximum degree and, for every bijection $\varphi$, the graph $L_\varphi$ has minimum degree at least $\delta h$ and many edges between any two large sets. We prove it by rotating the images of three vertices (see Figure~\ref{fig:triangle}), as Kaul, Kostochka and Yu~\cite{KKY08} do. For a bijection $\varphi:V(H')\to V(F')$, let $r(\varphi)$ be the number of vertices $y\in V(H')$ such that $y$ lies in a conflict of $\varphi$ or $y\varphi(y)$ is not an edge of $L$. It suffices to show that $r(\varphi)=0$ whenever $\varphi$ minimizes $r$.

\begin{proof}[Proof of Lemma~\ref{lem:last-step}]
Let $\varphi$ be a bijection such that $r(\varphi)$ is minimal, and suppose that $r(\varphi)>0$. Let $x$ be a vertex counted in $r(\varphi)$.

Recall that $xu\in E(L_\varphi)$ means that $xu\in E(L)$ and that no $H'$-neighbor of $x$ is placed by $\varphi$ at an $F'$-neighbor of $u$. We look for vertices $z_1,z_2$ such that $x$, $z_1$ and $z_2$ are distinct and pairwise nonadjacent in $H'$, and $x\varphi(z_1)$, $z_1\varphi(z_2)$ and $z_2\varphi(x)$ are edges of $L_\varphi$ (see Figure~\ref{fig:triangle}).

We will choose $z_1$ from the set $S$ of $z\notin N_{H'}[x]$ with $x\varphi(z)\in E(L_\varphi)$, and $z_2$ from the set $S'$ of $z\notin N_{H'}[x]$ with $z\varphi(x)\in E(L_\varphi)$. Since $x$ and $\varphi(x)$ have degree at least $\delta h$ in $L_\varphi$ by~\ref{item:L1}, we have $\delta\leq 1$ and
$$|S|,|S'|\geq \delta h-(\Delta(H')+1)\geq \delta h-\delta^2h/8>\delta h/2,$$
so $e_{L_\varphi}(S,\varphi(S'))\geq(\delta/2)|S||S'|$ by~\ref{item:L2}. Since $|S'|>\delta h/2$ and $\delta^2h/4>\Delta(H')+1$, at most $(\Delta(H')+1)|S|<(\delta/2)|S||S'|$ pairs $(z_1,z_2)\in S\times S'$ have $z_2\in N_{H'}[z_1]$. Hence $L_\varphi$ has an edge $z_1\varphi(z_2)$ with $z_1\in S$ and $z_2\in S'\setminus N_{H'}[z_1]$. As also $z_1,z_2\notin N_{H'}[x]$, the vertices $x$, $z_1$ and $z_2$ are distinct and pairwise nonadjacent in $H'$.

Let $\varphi'$ agree with $\varphi$ outside $\{x,z_1,z_2\}$, and let $\varphi'(x)=\varphi(z_1)$, $\varphi'(z_1)=\varphi(z_2)$ and $\varphi'(z_2)=\varphi(x)$. For $z\in\{x,z_1,z_2\}$, we have $z\varphi'(z)\in E(L_\varphi)$, so $z\varphi'(z)\in E(L)$ and $\varphi$ places no $H'$-neighbor of $z$ at an $F'$-neighbor of $\varphi'(z)$. Since the $H'$-neighbors of $z$ lie outside $\{x,z_1,z_2\}$, the bijection $\varphi'$ places them where $\varphi$ does. Hence $x$, $z_1$ and $z_2$ lie in no conflict of $\varphi'$ and are not counted in $r(\varphi')$. Every vertex outside $\{x,z_1,z_2\}$ keeps its image, so every conflict of $\varphi'$ was already a conflict of $\varphi$. Hence every vertex counted in $r(\varphi')$ is also counted in $r(\varphi)$. As $x$ is counted in $r(\varphi)$ but not in $r(\varphi')$, we have $r(\varphi')<r(\varphi)$, a contradiction. This completes the proof of Lemma~\ref{lem:last-step}.
\end{proof}

\addtocontents{toc}{\protect\addvspace{12pt plus2pt}\protect\tocflush}
\section{Concluding remarks}\label{sec:concl}

We first discuss how sharp our results are, in Subsection~\ref{subsec:concl-b} with the notation of Part~I and in Subsection~\ref{sec:remarks} with that of Part~II. In the latter, we also discuss the number of packings and the size of $d_0$. In Subsection~\ref{subsec:open}, we discuss what remains open.

\subsection{Graphs of bounded maximum degree}\label{subsec:concl-b}

The bound $\delta(G)\geq(dn-1)/(d+1)$ of Lemma~\ref{lem:few}, and hence Theorem~\ref{thm:bec}, cannot be lowered by one, even for graphs $H$ with at most $d$ flexible vertices. We give examples for every $n$ such that $d+1$ divides $n$ or $n+1$, and for infinitely many $n$ in each other residue class modulo $d+1$. Let $a=\lceil n/(d+1)\rceil$. If $d+1$ divides $n$, let $H=aK_{d+1}$, and let $G$ be the complete $(d+1)$-partite graph with one part of size $a+1$, one part of size $a-1$ and all other parts of size $a$. If $d+1$ divides $n+1$, let $H=(a-1)K_{d+1}\cup K_d$, and let $G$ be the complete $(d+1)$-partite graph with one part of size $a+1$, two parts of size $a-1$ and all other parts of size $a$. In both cases $\alpha(H)=a$. Then
$$\delta(G)=n-a-1=\Big\lceil\frac{dn-1}{d+1}\Big\rceil-1,$$
and $G$ does not contain $H$, as its largest part would need an independent set of size $a+1$ in $H$.

For the other residue classes, there is a parity obstruction one below the bound. Let $n=(d+1)N+f$ with $1\leq f\leq d-1$ and $N$ odd, and let $H=NK_{d+1}\cup fK_1$. Let $G$ consist of two cliques of size $N$ and of $d-1$ independent sets, $f$ of them of size $N+1$ and the others of size $N$, with all edges between two of these $d+1$ sets except those between the two cliques. Then
$$\delta(G)=n-N-1=\Big\lceil\frac{dn-1}{d+1}\Big\rceil-1,$$
as $(dn-1)/(d+1)=n-N-(f+1)/(d+1)$. A copy of $K_{d+1}$ in $G$ has at most one vertex in each independent set, so it has at least two vertices in the cliques. As the two cliques have $2N$ vertices together, $N$ disjoint copies would each have exactly two vertices in the cliques. These two vertices lie in the same clique, as the cliques are not joined, so the copies would give a perfect matching of each clique. This is impossible, as $N$ is odd.

In Theorem~\ref{thm:flex}, where $H$ has at least $\mu n$ flexible vertices, the largest possible $\varepsilon$ is $\Theta(\mu)$ for fixed $d$. The proof gives $\varepsilon\geq c_d\mu$ for some $c_d>0$. Indeed, apart from conditions which depend only on $d$, the strongest condition on $\vartheta$ in Section~\ref{sec:hom} is the last inequality in the proof of Claim~\ref{claim:hom-average}. There the term $\mu/(16Md(d+1))$ from the set $S$, with $M=2(2d)^7$, must exceed the error and the margin $3\vartheta$, which together are at most $(d+5)\vartheta$. Hence $\vartheta$ may be a small multiple of $\mu$. In the proof of Theorem~\ref{thm:flex}, we set $\varepsilon=\vartheta/4$. On the other hand, let $H$ consist of $(1-\mu)n/(d+1)$ disjoint copies of $K_{d+1}$ and $\mu n/d$ disjoint copies of $K_d$, so that $\Delta(H)\leq d$ and exactly $\mu n$ vertices of $H$ are flexible. Let $G$ be the complete $(d+1)$-partite graph with one part of size $n/(d+1)+\varepsilon'n$ and $d$ parts of equal size, so that $\delta(G)=(d/(d+1)-\varepsilon')n$. An embedding puts at most one vertex of each copy into each part of $G$, so each part receives at most
$$(1-\mu)\frac{n}{d+1}+\frac{\mu n}{d}=\frac{n}{d+1}+\frac{\mu n}{d(d+1)}$$
vertices. As $G$ and $H$ both have $n$ vertices, every vertex of $G$ is used. Hence $G$ does not contain $H$ if $\varepsilon'>\mu/(d(d+1))$, up to rounding the numbers above.

\subsection{Graphs of large maximum degree}\label{sec:remarks}

The standard examples for Conjecture~\ref{conj:bec} show that Theorem~\ref{thm:main} is best possible in two ways. For positive integers $d$ and $s\leq n$ with $d+1$ dividing $n$, the graphs $(n/(d+1))K_{d+1}$ and $K_s\cup(n-s)K_1$ have maximum degrees $d$ and $s-1$. A packing of them places at most one vertex of each copy of $K_{d+1}$ on the clique $K_s$, so they do not pack if $(d+1)s>n$.

First, let $d_1,d_2\geq d_0$ be integers and $n=d_1(d_2+1)$. Then the graphs $H=K_{d_1+1}\cup(n-d_1-1)K_1$ and $F=(n/(d_2+1))K_{d_2+1}$ do not pack, but $\Delta(H)\Delta(F)=d_1d_2<n$. Theorem~\ref{thm:main} therefore fails with $\eps=0$ for every $d_0$.

Second, let $\eps\leq 1/2$ and $t=\lfloor 1/\eps\rfloor$. For large $n$ divisible by $t$, the graphs $H=(n/t)K_t$ and $F=K_s\cup(n-s)K_1$ with $s=\lfloor(1-\eps)n/(t-1)\rfloor+1$ do not pack, as $(1-\eps)t\geq t-1$ implies $s>n/t$. If $d_0\leq t-1$, they satisfy the hypotheses of Theorem~\ref{thm:main}, since $\Delta(H)\Delta(F)\leq(1-\eps)n$. So Theorem~\ref{thm:main} needs $d_0\geq t$, and we cannot drop the assumption that both maximum degrees are large. Conversely, $d_0=t$ suffices for large $n$, by Theorems~\ref{thm:main} and~\ref{thm:bec}, since $(1+1/t)(1-\eps)<1$. For $\eps>1/2$, no condition on the degrees is needed, by the theorem of Sauer and Spencer, as $\Delta(H)\Delta(F)\leq(1-\eps)n$ implies $2\Delta(H)\Delta(F)<n$.

The proof of Theorem~\ref{thm:main} shows that $H$ and $F$ have at least $n!e^{-C_\eps n}$ packings, where $C_\eps$ depends only on $\eps$. For this, we make all choices at random. In each round we take the random outcome in the proof of Lemma~\ref{lem:round} conditioned on the event that the four estimates~\ref{item:E1}--\ref{item:E4} hold. This event has probability at least $1/2$. To pack the remaining vertices, we start from a uniformly random bijection, consider the vertices $x$ of $X$ in a fixed order and choose the vertices $z_1,z_2$ of each rotation uniformly among $\Omega(h^2)$ pairs. Each packing arises with probability at most $e^{C_\eps n}/n!$. We omit the details.

We cannot replace the factor $e^{-C_\eps n}$ by $e^{-o(n)}$. Let $d_0+1$ divide $n$, $H=(n/(d_0+1))K_{d_0+1}$ and $F=K_s\cup(n-s)K_1$ with $s=\lfloor(1-\eps)n/d_0\rfloor+1$. For sufficiently large $n$, the graphs $H$ and $F$ satisfy the hypotheses of Theorem~\ref{thm:main}. However, a bijection is a packing only if it places at most one vertex of each copy on the clique, and a uniformly random bijection does this with probability $e^{-\Omega(n)}$.

The proof of Theorem~\ref{thm:main} gives a very large $d_0$, obtained by applying a tower function about $k$ times. Indeed, for $j<k$, our proof takes $1/\theta_j$ in~\eqref{eq:constants} to be a tower of height polynomial in $1/\theta_{j+1}$, because of the number of parts given by the regularity lemma in the proof of Claim~\ref{claim:matrix-R0}. Moreover, we may take $c=\delta^3/144$ with $\delta=\eps/2$, as the proof uses $c\ll\delta$ only in the inequality $\theta_k/c+9c\leq\delta^3/8$ at its end. Then $\gamma=e^{-3/(2c)}\delta/2$ is exponentially small in $1/c$, and hence the number $k$ of rounds is exponentially large in a power of $1/\eps$. With an iterative argument similar to the proof of the weak regularity lemma of Frieze and Kannan~\cite{FK99}, one can prove Claim~\ref{claim:matrix-R0} without the regularity lemma, with each $1/\theta_j$ only exponential in a power of $1/\theta_{j+1}$. Then $d_0$ is a tower of height about $k$.

\subsection{What remains open}\label{subsec:open}

For any sequence of counterexamples to Conjecture~\ref{conj:bec} with $n\to\infty$, Theorems~\ref{thm:bec} and~\ref{thm:main} imply that both maximum degrees tend to infinity and that their product is asymptotic to $n$. In the proof of Theorem~\ref{thm:main}, we use the factor $1-\eps$ to show that every $L_\varphi$ has minimum degree at least $\delta h$ and that the candidacy graph has many edges between large sets (Lemma~\ref{lem:good}~\ref{item:good-places} and~\ref{item:good-density}). The candidacy graph contains every $L_\varphi$, so it also has minimum degree at least $\delta h$. We need these bounds to find the matrix $R$ and to pack the remaining vertices. Under the hypothesis of Conjecture~\ref{conj:bec}, the minimum degree of $L_\varphi$ can already be $o(n)$ before the first round. Indeed, let $t\geq 2$ be an integer and $H=F=tK_{1,t}\cup tK_1$, so that $n=t^2+2t$ and $(t+1)^2=n+1$. Let $\varphi$ be a bijection which sends the $t$ centers of the stars of $H$ to the leaves of one star of $F$, with center $u$. Then no leaf of $H$ can be placed at $u$, so $u$ has degree at most $2t$ in $L_\varphi$.

Can we take $d_0$ of order $1/\eps$ in Theorem~\ref{thm:main} for every $n$? This would follow from Conjecture~\ref{conj:bec}.

For the Ore-type form, Csaba and Nagy-Gy\"orgy~\cite{CNG19} conjectured that $H$ and $F$ pack whenever $(\lfloor\sigma_2(H)\rfloor+1)(\Delta(F)+1)\leq n+1$, which is stronger than Conjecture~\ref{conj:ky} when $\sigma_2(H)$ is not an integer. For bounded integer values of $\sigma_2(H)$ and large $n$, their conjecture follows from Theorem~\ref{thm:ore}. For large $n$ and $\sigma_2(H)\geq 3$, the first open case is $\sigma_2(H)=7/2$, for graphs $H$ with a linear number of flexible vertices (see Subsection~\arxref{subsec:ore-half}{A.4}).

\parhead{Use of AI tools.}
The authors made extensive use of ChatGPT (OpenAI) and Claude (Anthropic) in developing the arguments and preparing the text and figures of this paper. The authors have verified all results and take full responsibility for the content of the paper.

\ifarxiv
\clearpage
\appendix

\section{The Ore-type form}\label{sec:app-ore}

In this appendix, we prove Theorem~\ref{thm:ore}. We also prove Corollary~\ref{cor:csaba} for graphs $H$ with $\sigma_2(H)\leq d$ and $\chi(H)\leq d$. We follow the proof of Theorem~\ref{thm:bec}.

Throughout this appendix, $s$ is the bound on $\sigma_2(H)$. We call the vertices of $H$ of degree larger than $\lfloor s\rfloor$ \emph{high}, and the other vertices \emph{low}. The high vertices form an independent set. As in Lemma~\ref{lem:process}, we map each high vertex that was not mapped in advance to a uniformly random cluster, independently of the other such vertices.

The main change is in Claim~\ref{claim:hom-average}, where the margin required by~\ref{L:hall} now comes from
\begin{itemize}
\item the flexible vertices as in Part~I, if $s$ is an integer and there are only a small number of high vertices;
\item the random clusters of the high neighbors, through Lemma~\ref{lem:list}, if $s$ is an integer and there are many high vertices;
\item these clusters and the extra $1/2$ in $s$, if $s$ is a half-integer.
\end{itemize}
We describe how to modify the construction in Section~\ref{sec:hom}. We use Lemma~\ref{lem:process} of Section~\ref{sec:process} and Proposition~\ref{prop:embed}, proved in Section~\ref{sec:flex}, without change. We also use Lemma~\ref{lem:few}, proved in Subsection~\ref{subsec:few-proof} using Section~\ref{sec:few}.

\subsection{Graphs with bounded \texorpdfstring{$\sigma_2$}{sigma2}}\label{subsec:ore-graphs}

Since $\sigma_2(H)$ is an integer or a half-integer, it is enough to consider $s\in\{d,d+1/2\}$ for an integer $d$.

\begin{lemma}\label{lem:ore}
Let $d\geq 1$ be an integer and $s\in\{d,d+1/2\}$, and let $H$ be a graph on $n$ vertices with $\sigma_2(H)\leq s$. Let $I$ be the set of high vertices of $H$. Then the following hold.
\begin{enumerate}[label=\upshape(I\arabic*)]
\item\label{ore:indep} $I$ is an independent set.
\item\label{ore:max} $\Delta(H)\leq 2d$.
\item\label{ore:nbr} Every neighbor of a high vertex has degree at most $2s-d-1$. That is, at most $d-1$ if $s=d$, and at most $d$ if $s=d+1/2$.
\item\label{ore:few} $|I|\leq|N_H(I)|$, where $N_H(I)$ is the set of vertices with a neighbor in $I$. In particular, $|I|\leq n/2$.
\end{enumerate}
\end{lemma}

\begin{proof}
Every edge $xy$ of $H$ satisfies $d_H(x)+d_H(y)\leq 2s\leq 2d+1$. It is easy to check that~\ref{ore:indep}--\ref{ore:nbr} follow from this. Finally, by~\ref{ore:indep} and~\ref{ore:nbr}, every vertex of $N_H(I)$ is low and has at most $d$ neighbors in $I$, while every high vertex has at least $d+1$ neighbors. This yields $(d+1)|I|\leq d|N_H(I)|$, and so~\ref{ore:few} holds, as $I\cap N_H(I)=\emptyset$.
\end{proof}

\subsection{Two cases and the proof of Theorem~\ref{thm:ore}}\label{subsec:ore-cases}

The proof has two cases, as in Part~I. In the first case, $s$ is a half-integer, or $s$ is an integer and $H$ has many flexible vertices.

\begin{theorem}\label{thm:flex-ore}
Let $d\geq 1$ be an integer and $s\in\{d,d+1/2\}$ with $s\geq 3/2$, and let $\mu\in(0,1]$. There exist $\varepsilon>0$ and $n_0$ such that every graph $G$ on $n\geq n_0$ vertices with $\delta(G)\geq(s/(s+1)-\varepsilon)n$ contains every $n$-vertex graph $H$ with $\sigma_2(H)\leq s$ which, if $s=d$, has at least $\mu n$ flexible vertices.
\end{theorem}

In the second case, $s=d\geq 2$ is an integer and $H$ has at most $\mu n$ flexible vertices, where $\mu$ is chosen as in Lemma~\ref{lem:few}. Then Lemma~\ref{lem:few} applies. We will prove Theorem~\ref{thm:flex-ore} in Subsection~\ref{subsec:ore-flex}.

\begin{proof}[Proof of Theorem~\ref{thm:ore}]
Since $2\sigma_2(H)$ is an integer and $(sn-1)/(s+1)$ is increasing in $s$, we may assume that $2s$ is an integer. If $s=1$, then $H$ consists of a matching and isolated vertices, and we have $\delta(G)\geq\lfloor n/2\rfloor$. Hence $G$ contains $H$ by Lemma~\ref{lem:matching}~\ref{matching:d}.

Let $s\geq 3/2$ and $d=\lfloor s\rfloor$. If $s=d$, choose $\mu\in(0,1]$ so that Lemma~\ref{lem:few} applies. Otherwise set $\mu=1$. Let $\varepsilon$ be given by Theorem~\ref{thm:flex-ore} with $d$, $s$ and $\mu$. For every sufficiently large $n$,
$$\delta(G)\geq\frac{sn-1}{s+1}\geq\Big(\frac{s}{s+1}-\varepsilon\Big)n.$$
By Theorem~\ref{thm:flex-ore}, $G$ contains $H$ unless $s=d$ and $H$ has fewer than $\mu n$ flexible vertices. In that case, $G$ contains $H$ by Lemma~\ref{lem:few}.
\end{proof}

\begin{corollary}\label{cor:csaba-ore}
Corollary~\ref{cor:csaba} holds with $\sigma_2(H)\leq d$ in place of $\Delta(H)\leq d$.
\end{corollary}

\begin{proof}
The proof of Corollary~\ref{cor:csaba} applies, with $\sigma_2(H)\leq d$ in place of $\Delta(H)\leq d$ and with Theorem~\ref{thm:flex-ore} for $s=d$ and $\mu=1$ in place of Theorem~\ref{thm:flex}.
\end{proof}

\subsection{Proof of Theorem~\ref{thm:flex-ore}}\label{subsec:ore-flex}

We first prove a lemma on the common neighborhood of $h$ independent uniformly random vertices of $R$ within a given set $T\subseteq V(R)$. We will apply it to the images of the high neighbors of a low vertex.

\begin{lemma}\label{lem:list}
Let $h\geq 0$ and $q\geq 1$ be integers and let $R$ be a graph on $k$ vertices with $\delta(R)\geq k-b$ and $b(h+q)\leq k$ for a real $b>0$. Let $i_1,\dots,i_h$ be independent uniformly random vertices of $R$, let $\emptyset\neq T\subseteq V(R)$, and write $L=T\cap N_R(i_1)\cap\dots\cap N_R(i_h)$. Then
$$\E\min\{\lceil|L|/b\rceil,q\}\geq q\min\Big\{\frac{\max\{|T|/b,1\}}{h+q},1\Big\}.$$
\end{lemma}

\begin{proof}
We argue by induction on $h$, and write $\rho=h+q$ and $\kappa=k/b$. For $h=0$, the bound follows from $\lceil|T|/b\rceil\geq\max\{|T|/b,1\}$.

Now let $h\geq 1$. Note that every vertex has at most $b$ non-neighbors, including itself. If $|T|>(\rho-1)b$, then $|L|\geq|T|-hb>(q-1)b$, so the left side is $q$. Otherwise let $T_1=T\cap N_R(i_1)$. Then
$$\E|T_1|\geq(1-1/\kappa)|T|\qquad\text{and}\qquad\Pr[T_1\neq\emptyset]\geq 1-1/\kappa,$$
where the second bound follows by fixing one vertex of $T$. Since $|T_1|/b\leq\rho-1$, the induction hypothesis, with the value zero when $T_1=\emptyset$, yields
\begin{align*}
\E\min\{\lceil|L|/b\rceil,q\}
&\geq\frac{q}{\rho-1}\E\max\{|T_1|/b,\one_{T_1\neq\emptyset}\}\\
&\geq\frac{q(1-1/\kappa)}{\rho-1}\max\{|T|/b,1\}
\geq\frac{q}{\rho}\max\{|T|/b,1\}.
\end{align*}
For the last inequality, we use $\rho\leq\kappa$. This proves the lemma.
\end{proof}

\begin{proof}[Proof of Theorem~\ref{thm:flex-ore}]
Let $d$, $s$ and $\mu$ be as in the theorem, and set $r=s+1$. We choose constants with
\begin{equation}\label{eq:ore-consts}
0<1/n\ll 1/M_0\ll 1/k_0\ll\vartheta\ll\mu,1/d\leq 1,
\end{equation}
as in the proof of Theorem~\ref{thm:flex}, and set $\varepsilon=\vartheta/4$. Let $H$ satisfy the hypotheses of the theorem. Thus $\Delta(H)\leq 2d$ by Lemma~\ref{lem:ore}~\ref{ore:max}. For each integer $k$ with $k_0\leq k\leq M_0$ and each graph $R$ on $[k]$ with $\delta(R)\geq(1-1/r-\vartheta)k$, we construct the objects required by Proposition~\ref{prop:embed}.

We fix such $k$ and $R$. We follow the proof of Lemma~\ref{lem:hom} in Section~\ref{sec:hom}, and change the sets $Y_t$, $S$, $P$ and $I$. We use the notation and the numbered facts~\eqref{eq:hom-near}--\eqref{eq:hom-capped} of Section~\ref{sec:hom}, and the cliques $Q(i)$, the graph $R'$, the clusters $j_t$, the sets $\widetilde X_i$ and the family $\mathcal{F}$ are defined as there. Let $I$ be the set of high vertices of $H$. The main new steps are the choice of $P$ in Claim~\ref{claim:P-ore} and a new proof of Claim~\ref{claim:hom-average}.

\parhead{Constants.} Let $M=2(2d)^7$, $N=\vartheta^2n$, $\eta=1/(4r^2)$ and $b=(1/r+\vartheta)k$. Note that $r\geq 5/2$, and $d\geq 2$ if $s=d$, as $s\geq 3/2$. The bound~\eqref{eq:common} holds by~\eqref{eq:ore-consts}.

\parhead{Cliques.} As before, we obtain the cliques $Q(i)$ and the graph $R'$ from Lemma~\ref{lem:cliques} and~\eqref{eq:common}. Here any set of at most $d$ clusters still has more than $k/(4(d+1))$ common neighbors, as $r<2(d+1)$ gives $k/(2r)>k/(4(d+1))$.

\parhead{Centers and the sets $Y_t$.} The centers $c_1,\dots,c_N$ are chosen as in Section~\ref{sec:hom}, pairwise at distance at least $8$, and~\eqref{eq:hom-near} holds. The clusters $j_t$ and the sets $\widetilde{X}_i$ are chosen as before. For $t\in[N]$, we now let $Y_t=B^2(c_t)\cup(I\cap B^3(c_t))$, so $|Y_t|\leq M$. We add the high vertices at distance $3$ from $c_t$ so that every high vertex with a neighbor in $B^2(c_t)$ lies in $Y_t$, which we need for~\ref{L:structure}. As the centers are pairwise at distance at least $8$, the sets $Y_t$ are still pairwise disjoint, and there is no edge between two of them. The graph $H[Y_t]$ has a proper coloring with $d+1$ colors, as we can give all high vertices one color and color the low vertices greedily. We define $\chi_t$ from this coloring as before. The bound~\eqref{eq:hom-phi0} holds by~\eqref{eq:ore-consts}.

\parhead{The set $S$.} If $s=d+1/2$, we let $S=\emptyset$. Now let $s=d$. As before, let $S'$ be a maximal set of flexible vertices of $H$ at distance at least $6$ from each other, from every center and from every high vertex. Let $S$ be a subset of $S'$ of size $\min\{|S'|,\mu n/(8M)\}$. We choose the vertices $y_x$ and $y'_x$ and the family $\mathcal{F}$ as before. Every vertex at distance at most $5$ from a vertex of $S$ is low. Hence~\eqref{eq:hom-flexible} applies to every vertex of $S$ of degree $d$.

\parhead{The set $P$.} Let $P$ be a set of $N$ low vertices, flexible if $s=d$, at distance at least $6$ from each other and from every vertex of $S$, and at distance at least $4$ from every set $Y_t$. The next claim shows that such a set $P$ exists, and gives the order that Lemma~\ref{lem:hosts} requires.

\begin{claim}\label{claim:P-ore}
There is such a set $P$, and the low neighbors of every vertex $x\in P$ have an order $z_1,\dots,z_\ell$ such that for every $t\in[\ell]$,
$$d_H\big(z_t,I\cup\{x,z_1,\dots,z_{t-1}\}\big)\leq\lceil r\rceil-2.$$
\end{claim}

\begin{proof}
We first show that $P$ exists. If $s=d+1/2$, at least $n/2$ vertices are low, by Lemma~\ref{lem:ore}~\ref{ore:few}. If $s=d$, every high vertex and every neighbor of a high vertex is flexible, as its component has a vertex of degree larger than $d$. The vertices of $N_H(I)$ are low, and $|I|\leq|N_H(I)|$ by Lemma~\ref{lem:ore}~\ref{ore:few}, so at most half of the flexible vertices are high, and at least $\mu n/2$ flexible vertices are low.

Since $|S|\leq\mu n/(8M)$, at most $M|S|\leq\mu n/8$ vertices are at distance at most $5$ from a vertex of $S$. Recall that every vertex of $Y_t$ is at distance at most $3$ from $c_t$. A vertex at distance at most $3$ from a set $Y_t$ is at distance at most $6$ from some center. By~\eqref{eq:hom-near}, there are at most $\vartheta n/100$ such vertices. This leaves at least $\mu n/4$ candidates for $P$, both for $s=d+1/2$ and for $s=d$. Each chosen vertex rules out at most $M$ candidates, namely those at distance at most $5$ from it. Hence a maximal set of candidates pairwise at distance at least $6$ has at least $\mu n/(4M)\geq\vartheta^2n$ vertices by~\eqref{eq:ore-consts}.

Finally, we prove the statement on the order. If $s=d+1/2$, then any order works, as the left side is at most $d_H(z_t)\leq d=\lceil r\rceil-2$.

Now let $s=d$, so that $\lceil r\rceil-2=d-1$. If $z_t$ has a high neighbor, then $d_H(z_t)\leq d-1$ by Lemma~\ref{lem:ore}~\ref{ore:nbr}, so the left side is at most $d-1$. It remains to bound the left side for the vertices $z_t$ with no high neighbor. If $d_H(x)\leq d-1$, then every order works, as the left side is at most $1+(t-1)\leq d-1$ for all $z_t$ with no high neighbor. If $d_H(x)=d$, then $x$ has no high neighbor by Lemma~\ref{lem:ore}~\ref{ore:nbr}. This means that $x$ and all its neighbors have degree at most $d$. As $x$ is flexible, \eqref{eq:hom-flexible} yields an order of $N_H(x)$ in which each vertex has at most $d-2$ neighbors before it. A vertex with no high neighbor then has at most $d-1$ neighbors among $x$ and the vertices before it. This proves the claim.
\end{proof}

\parhead{The set $Y$ and the map $\varphi_0$.} By Claim~\ref{claim:P-ore}, we can apply Lemma~\ref{lem:hosts} with $I$ the set of high vertices. Then $Y$ is the union of the sets $Y_t$ and $Y_x$, and $\varphi_0$ is the union of the maps $\chi_t$ and $\varphi_P$. As $P$ is at distance at least $4$ from every set $Y_t$ and $Y_x\subseteq B^2(x)$, the map $\varphi_0$ is a homomorphism from $H[Y]$ to $R$. Moreover, $|\varphi_0^{-1}(i)|\leq\vartheta n/(5k)$ as before. Every vertex of $Y$ is at distance at most $3$ from some center or at most $2$ from a vertex of $P$. Hence $|Y|\leq\vartheta n/50$ by~\eqref{eq:hom-near}, as $|P|=N$.

We need that no high vertex outside $Y$ has a neighbor in $Y$, as the high vertices outside $Y$ are mapped independently of $\varphi_0$. This property holds, since a high vertex with a neighbor in $B^2(c_t)$ or in $N_H[x]$ with $x\in P$ lies in $Y$, and the other vertices of $Y$ lie in the independent set $I$.

\parhead{The sets $I_0$ and $Z$.} Let $I_0$ be the union of $I\setminus Y$ and the vertices of the pairs of $\mathcal{F}$, and let $Z=V(H)\setminus(Y\cup I_0)$. Thus $Z$ is a set of low vertices. We have $|I|\leq n/2$ by Lemma~\ref{lem:ore}~\ref{ore:few} and $2|S|\leq n/100$. Hence $|Z|\geq n/2-\vartheta n/50-n/100\geq n/3$.

The vertices of $S$ are pairwise at distance at least $6$, and at distance at least $6$ from every center, every high vertex and every vertex of $P$. It is easy to check that the following facts about distances in Section~\ref{sec:hom} hold with $I_0$ in place of $I$.
\begin{itemize}
\item The pairs of $\mathcal{F}$ are disjoint, $I_0$ is independent, and $N[I_0]$ and $Y$ are disjoint.
\item Every vertex of $S$ lies in $Z$ and has no neighbor in $Y$.
\item Every vertex of $H$ has neighbors in at most one pair of $\mathcal{F}$.
\item A vertex $x\in S$ of degree $d$ has exactly the neighbors $y_x$ and $y'_x$ in $I_0$, and a vertex of $S$ of degree at most $d-1$ has no neighbor in $I_0$.
\end{itemize}

Recall that $D$ is the set of vertices of $Z$ with a neighbor in $Y$. Every vertex of $Y\cup D$ is at distance at most $4$ from some center or at most $3$ from a vertex of $P$. Hence $|Y\cup D|\leq 2MN\leq\vartheta n/50$ by~\eqref{eq:hom-near}. In particular,~\eqref{eq:hom-deltaD} holds, as $|Z|\geq n/3$.

\parhead{Checking~\ref{L:hall}.} We use the notation of Lemma~\ref{lem:process} with $I_0$ in place of $I$. Recall that~\ref{L:hall} asks that $\sum_{z\in Z\setminus D}\Pr[|T_z|>j(z)b]\geq(|T|/k+3\vartheta)|Z|$ for every $T\subseteq[k]$ with $1\leq|T|\leq db$. The statement of Claim~\ref{claim:hom-average} stays the same, but we need a new proof. A neighbor of $z$ counted by $j(z)$ makes at most $b$ clusters of $T_z$ unavailable to $z$. On the other hand, a neighbor of $z$ in $I_0$ is mapped to a random cluster, so on average it removes at most $|T|b/k$ clusters from $T$. Conditioning on all $\zeta_y$ with $y\in I_0$ does not change the joint distribution of the $\xi_{z'}$ with $z'\in Z$, so~\eqref{eq:hom-rank} still holds.

\begin{proof}[Proof of Claim~\ref{claim:hom-average} for $\sigma_2(H)\leq s$]
Fix $T$ as in the claim and let $\alpha=|T|/k$, $\kappa=k/b$, $t=|T|/b$ and $\beta=|D|/|Z|$. Let $Z^+$ be the set of vertices of $Z\setminus D$ with a high neighbor if $s=d$, and let $Z^+=Z\setminus D$ if $s=d+1/2$.

\parhead{Vertices of $Z^+$.} We show that every $z\in Z^+$ satisfies
\begin{equation}\label{eq:ore-Uplus}
\Pr\big[|T_z|>j(z)b\big]\geq\alpha+\eta.
\end{equation}
We derive this from Lemma~\ref{lem:list}, applied to the random clusters of the high neighbors of $z$. We first check that no neighbor of $z$ lies in a pair of $\mathcal{F}$. If $s=d+1/2$, then $S=\emptyset$, so $\mathcal{F}$ is empty. If $s=d$, then the neighbors of $z$ are at distance at most $2$ from a high vertex, and $S$ is at distance at least $6$ from every high vertex. Hence no neighbor of $z$ lies in a pair of $\mathcal{F}$.

Let $y_1,\dots,y_h$ be the high neighbors of $z$, and let $q-1$ be the number of its low neighbors, so that $h+q-1=d_H(z)$. The high neighbors of $z$ lie in $I_0$ and the low neighbors of $z$ lie in $Z$, as $z$ has no neighbor in $Y$ and no neighbor in a pair of $\mathcal{F}$. Moreover, $j(z)$ is the number of low neighbors $z'$ of $z$ with $\xi_{z'}<\xi_z$. By~\eqref{eq:hom-rank}, $j(z)$ is uniform on $\{0,\dots,q-1\}$ and independent of $\zeta_{y_1},\dots,\zeta_{y_h}$. Here
$$T_z=T\cap N_R(\zeta_{y_1})\cap\dots\cap N_R(\zeta_{y_h}),$$
with $T_z=T$ if $h=0$. As $j(z)$ is uniform and independent of $T_z$, we obtain~\eqref{eq:hom-capped}.

Let $\rho=h+q$. We have $\rho\leq r-1/2$. Indeed, if $h\geq 1$, then $z$ has degree at most $2s-d-1$ by Lemma~\ref{lem:ore}~\ref{ore:nbr}, so $\rho\leq 2s-d\leq r-1/2$. If $h=0$, then $s=d+1/2$ by the choice of $Z^+$, and $\rho=q\leq d+1=r-1/2$.

The clusters $\zeta_{y_1},\dots,\zeta_{y_h}$ are independent and uniform. Recall that $\delta(R)\geq k-b$, $\kappa\in[r-1/4,r]$ by~\eqref{eq:ore-consts}, and $t\leq d\leq\kappa-1/2$. Hence $\rho<\kappa$, and Lemma~\ref{lem:list} yields
$$\Pr\big[|T_z|>j(z)b\big]\geq\min\Big\{\frac{\max\{t,1\}}{\rho},1\Big\}\geq\alpha+\eta,$$
where the first inequality also uses~\eqref{eq:hom-capped}. For the second, $\alpha=t/\kappa$, $\eta=1/(4r^2)$, and
$$1-\alpha\geq\frac{1}{2\kappa}\geq\eta,\qquad
\frac{\max\{t,1\}}{\rho}-\alpha\geq\frac{\kappa-\rho}{\kappa\rho}\geq\eta.$$
This proves~\eqref{eq:ore-Uplus}.

\parhead{The average for $s=d+1/2$.} Now $Z^+=Z\setminus D$, and so the sum in the claim divided by $|Z|$ is at least $(1-\beta)(\alpha+\eta)\geq\alpha+\eta-2\beta\geq\alpha+3\vartheta$, as $\beta\leq\vartheta/10$ by~\eqref{eq:hom-deltaD} and $\eta\geq 4\vartheta$ by~\eqref{eq:ore-consts}.

\parhead{The average for $s=d$.} The vertices of $(Z\setminus D)\setminus Z^+$ have no neighbor in $Y$ and no high neighbor, and all vertices of $Z$ are low. The vertices of $S$ lie in $(Z\setminus D)\setminus Z^+$, as they are at distance at least $6$ from every high vertex. Therefore, the proof of Claim~\ref{claim:hom-average} in Section~\ref{sec:hom} applies to the vertices of $(Z\setminus D)\setminus Z^+$.

Hence $\Pr[|T_z|>j(z)b]$ is at least $\alpha-(d+1)\vartheta$ for $z\in(Z\setminus D)\setminus Z^+$ and at least $\alpha+1/(2d(d+1))$ for $z\in S$. By~\eqref{eq:ore-Uplus}, it is at least $\alpha+\eta$ for $z\in Z^+$. As $\alpha-(d+1)\vartheta\leq 1$ and $|Z|\leq n$, we have
$$\frac{1}{|Z|}\sum_{z\in Z\setminus D}\Pr\big[|T_z|>j(z)b\big]\geq\alpha-(d+1)\vartheta-\beta+\frac{1}{n}\Big(\eta|Z^+|+\frac{|S|}{2d(d+1)}\Big).$$
In view of~\eqref{eq:hom-deltaD}, it suffices to show that the term in parentheses is at least $(d+5)\vartheta n$.

By the maximality of $S'$, every flexible vertex is at distance at most $5$ from a center, a high vertex or a vertex of $S'$. The graph $H$ has at least $\mu n$ flexible vertices, so~\eqref{eq:hom-near} gives
$$\mu n\leq M(|I|+|S'|)+\frac{\vartheta n}{100}.$$
Since $|S|=\min\{|S'|,\mu n/(8M)\}$, we have $|I|+|S|\geq\mu n/(8M)$ by~\eqref{eq:ore-consts}. As $S$ is at distance at least $6$ from $I$, no vertex of $N_H(I)$ lies in a pair of $\mathcal{F}$, so the vertices of $N_H(I)$ outside $Z^+$ lie in $Y\cup D$. Thus Lemma~\ref{lem:ore}~\ref{ore:few} and~\eqref{eq:hom-near} imply $|Z^+|\geq|I|-\vartheta n/50$, and hence $|Z^+|+|S|\geq\mu n/(10M)$. We have $\eta=1/(4(d+1)^2)\leq 1/(2d(d+1))$, and so
$$\eta|Z^+|+\frac{|S|}{2d(d+1)}
\geq\eta(|Z^+|+|S|)
\geq\frac{\eta\mu n}{10M}
\geq(d+5)\vartheta n$$
by~\eqref{eq:ore-consts}. This proves the claim.
\end{proof}

\parhead{Completing the proof.} We apply Lemma~\ref{lem:process} with $I_0$ in place of $I$. Its assumptions hold. Indeed, $\Delta(H)\leq 2d$, and $\varphi_0$ is a homomorphism from $H[Y]$ to $R$. Moreover, the following hold.
\begin{itemize}
\item \ref{L:sizes} holds by the bound on $|\varphi_0^{-1}(i)|$ above, as $|Z|\geq n/3$.
\item \ref{L:structure} holds, as all vertices of $Z$ are low, $I_0$ is independent, and $N[I_0]$ and $Y$ are disjoint.
\item \ref{L:hall} is Claim~\ref{claim:hom-average}.
\end{itemize}
Lemma~\ref{lem:process} yields a homomorphism $\varphi:H\to R$ which extends $\varphi_0$ and satisfies~\ref{embed:sizes}. As $\varphi$ extends $\varphi_P$, property~\ref{embed:hosts} holds by Lemma~\ref{lem:hosts}. The proof of~\ref{embed:buffer} in Section~\ref{sec:hom} applies, as $B^2(c_t)\subseteq Y_t$. Property~\ref{embed:far} holds, as the vertices of $P$ are pairwise at distance at least $6$, and as each $\widetilde X_i$ consists of centers and no center lies in $P$. Hence Proposition~\ref{prop:embed} applies, and every $n$-vertex graph $G$ with $\delta(G)\geq(s/(s+1)-\varepsilon)n$ contains $H$.
\end{proof}

\subsection{The half-integer case}\label{subsec:ore-half}

For $s=d+1/2$, Theorem~\ref{thm:flex-ore} has no condition on flexible vertices. For large $n$, the bound $\delta(G)\geq(sn-1)/(s+1)$ of Theorem~\ref{thm:ore} is therefore not sharp, as we can lower this bound to $\delta(G)\geq(s/(s+1)-\varepsilon)n$. We first bound the constant $\varepsilon$ of Theorem~\ref{thm:flex-ore}. Then we compare Theorem~\ref{thm:ore} with a conjecture of Csaba and Nagy-Gy\"orgy.

Let $s=d+1/2$, let $n$ be divisible by $d+1$, and let $H=(n/(d+1))K_{d+1}$ and $G$ be as in the case $d+1\mid n$ of Subsection~\ref{subsec:concl-b}. Then $\sigma_2(H)=d\leq s$, $G$ does not contain $H$, and $\delta(G)=dn/(d+1)-1$. As $s/(s+1)-d/(d+1)=1/((d+1)(2d+3))$, the constant $\varepsilon$ of Theorem~\ref{thm:flex-ore} with $s=d+1/2$ is at most $1/((d+1)(2d+3))$.

Recall from Subsection~\ref{subsec:open} that Csaba and Nagy-Gy\"orgy~\cite{CNG19} conjectured that $H$ and $F$ pack whenever $(\lfloor\sigma_2(H)\rfloor+1)(\Delta(F)+1)\leq n+1$. They also proved that $H$ and $F$ pack when $\sigma_2(H)\leq 5/2$, $3(\Delta(F)+1)\leq n$ and $n$ is large.

If $\sigma_2(H)$ is a fixed integer, then for large $n$ their conjecture is the same as Theorem~\ref{thm:ore}. If $\sigma_2(H)=d+1/2$, then their conjecture asks for $\delta(G)\geq(dn-1)/(d+1)$. This is smaller than the bound $(sn-1)/(s+1)$ of Theorem~\ref{thm:ore} by about $n/((d+1)(2d+3))$. The example above shows that the bound $(dn-1)/(d+1)$ would be best possible for the class $\sigma_2(H)\leq d+1/2$.

Recall that for $d\geq 2$, Lemma~\ref{lem:few} holds for $\sigma_2(H)\leq d+1/2$. Hence the conjecture holds for large $n$ when $\sigma_2(H)=d+1/2$ and $H$ has at most $\mu n$ flexible vertices, for some $\mu>0$ depending only on $d$. For large $n$ and $\sigma_2(H)\geq 3$, the first open case is $\sigma_2(H)=7/2$, for graphs $H$ with a linear number of flexible vertices. For such $H$, Theorem~\ref{thm:flex-ore} needs $\delta(G)\geq(7/9-\varepsilon)n$ for some small $\varepsilon>0$, while the conjecture asks only for $\delta(G)\geq(3n-1)/4$.

\section{The moment inequality and the Poincar\'e inequality}\label{app:proofs}

We prove Lemmas~\ref{lem:moment} and~\ref{lem:poincare}, with the notation of Section~\ref{sec:random-step}. Write $\Gamma$ for the carr\'e du champ in~\eqref{eq:carre-du-champ}. For a Markov process on a finite set which is reversible with respect to $\Pr$ and satisfies $\operatorname{Var}(f)\leq\E\Gamma(f)$ for every real function $f$, Lemma~\ref{lem:moment} gives, for every function $\Phi$ with real symmetric matrix values, $\E\tr[(\Phi-\E\Phi)^4]\leq 64\,\E\tr[\Gamma(\Phi)^2]$. Lemma~\ref{lem:poincare} verifies both hypotheses for our process, for which $\Gamma=\Gamma_\psi+\Gamma_\xi$ by~\eqref{eq:Gamma-parts}.

\begin{proof}[Proof of Lemma~\ref{lem:moment}]
As $\Gamma(\Phi-\E \Phi)=\Gamma(\Phi)$, we may assume that $\E \Phi=0$. Let $G=\Gamma(\Phi)$. We can write $\E\tr\Phi^4$ as $\tr[(\E[\Phi^2])^2]$ plus the sum of the variances of the entries of $\Phi^2$, since $\tr(N^{\top}N)$ is the sum of the squares of the entries of a real matrix $N$. We bound both terms by using the Poincar\'e inequality, and then we solve a quadratic inequality.

Let $\zeta\in\mathbb{R}^m$. Note that the sum of $\Gamma$ over the coordinates of $\Phi \zeta$ is $\zeta^{\top}G\zeta$ by~\eqref{eq:carre-du-champ}, as $\|N\zeta\|^2=\zeta^{\top}N^2\zeta$ for every real symmetric matrix $N$. As $\E[\Phi\zeta]=0$, summing the Poincar\'e inequalities for the coordinates of $\Phi \zeta$ yields $\zeta^{\top}\E[\Phi^2]\zeta\leq \zeta^{\top}(\E G)\zeta$. Thus we have $\E[\Phi^2]\preceq\E G$. Since $(\E G(i,j))^2\leq\E[G(i,j)^2]$ for all $i$ and $j$, we obtain
$$\tr[(\E[\Phi^2])^2]\overset{\eqref{eq:trace-order}}{\leq}\tr[(\E G)^2]\leq\E\tr G^2.$$

Next, we apply the Poincar\'e inequality to each entry of $\Phi^2$, and obtain $\E\tr\Phi^4-\tr[(\E[\Phi^2])^2]\leq\E\tr\Gamma(\Phi^2)$. For real symmetric matrices $A$ and $B$, we have $A^2-B^2=(A-B)A+B(A-B)$. As $(y+y')^2\leq 2y^2+2y'^2$ for each entry, and by the cyclicity of the trace, this gives
$$\tr[(A^2-B^2)^2]\leq 2\tr\big((A-B)^2A^2\big)+2\tr\big((A-B)^2B^2\big).$$
We apply this inequality with $A=\Phi(\omega')$ and $B=\Phi(\omega)$ in the definition~\eqref{eq:carre-du-champ} of $\Gamma(\Phi^2)(\omega)$. By reversibility, exchanging $\omega$ and $\omega'$ shows that the sums with $A^2$ and $B^2$ have the same expectation. As $\sum_{\omega'}\kappa(\omega,\omega')(\Phi(\omega')-\Phi(\omega))^2=2G(\omega)$, we obtain
$$\E\tr\Phi^4\leq\tr[(\E[\Phi^2])^2]+\E\tr\Gamma(\Phi^2)\leq\E\tr G^2+4\,\E\tr(G\Phi^2).$$

Let $a=(\E\tr\Phi^4)^{1/2}$ and $b=(\E\tr G^2)^{1/2}$. By the Cauchy--Schwarz inequality, first for the entries and then for the expectation, we have $\E\tr(G\Phi^2)\leq ab$, which implies $a^2\leq b^2+4ab$. Hence $a\leq(2+\sqrt5)b\leq 8b$. This proves the lemma.
\end{proof}

\begin{proof}[Proof of Lemma~\ref{lem:poincare}]
The process is reversible with respect to $\Pr$. Indeed, the swap of $y$ and $z$ is its own inverse, and $\Pr(\omega^{yz})=\Pr(\omega)$. Moreover, if $\iota'\neq\iota$ is the value of $\xi_{x,u}$ in $\omega$, then the process jumps from $\omega^{x,u,\iota}$ back to $\omega$ at rate $\Pr[\xi_{x,u}=\iota']$, and $\Pr(\omega)\Pr[\xi_{x,u}=\iota]=\Pr(\omega^{x,u,\iota})\Pr[\xi_{x,u}=\iota']$.

Now let $f:\Omega\to\mathbb{R}$, and write $\operatorname{Var}_Zf$ for the variance in a coordinate $Z$ with the other coordinates fixed. As the coordinates $\psi$ and $\xi_{x,u}$ are independent, we can apply the Efron--Stein inequality~\cite{ES81,Ste86} (see also~\cite{BLM13}) and obtain
$$\operatorname{Var}f\leq\E\operatorname{Var}_\psi f+\sum_{x,u}\E\operatorname{Var}_{\xi_{x,u}}f.$$
The sum over $x$ and $u$ in this bound is $\E\Gamma_\xi(f)$. Indeed, let $x\in X$ and $u\in U$, fix the other coordinates, let $f_\iota$ be the value of $f$ at $\xi_{x,u}=\iota$, and let $p=\Pr[\xi_{x,u}=1]$. Then $\operatorname{Var}_{\xi_{x,u}}f=p(1-p)(f_1-f_0)^2$, and the average over $\xi_{x,u}$ of the part of $\Gamma_\xi(f)$ with this $x$ and $u$ is also $p(1-p)(f_1-f_0)^2$.

It remains to show that $\E\operatorname{Var}_\psi f\leq\E\Gamma_\psi(f)$. Conditioning on the variables $\xi_{x,u}$ reduces this to the claim below. For $h\geq2$, the graph on $\Psi$ in which two bijections are adjacent if they differ by a swap is $\binom h2$-regular. With $\Omega=\Psi$ and $\kappa_0=1/h$ in the example after Definition~\ref{def:markov}, the claim says that the second largest adjacency eigenvalue of this graph is at most $\binom h2-h$. This is equivalent to the lower bound $2/h$ on the spectral gap of the random transposition walk of Diaconis and Shahshahani~\cite{DS81}, who computed this gap. We give a direct proof.

\begin{claim}\label{claim:transposition}
Let $\psi\in\Psi$ be uniformly random. Then $\operatorname{Var}g(\psi)\leq\E\Gamma_\psi(g)$ for every function $g:\Psi\to\mathbb{R}$, viewed as a function on $\Omega$.
\end{claim}

\begin{proof}
We prove the claim for all sets $X$ and $U$ of the same size $h\geq 1$ by induction on $h$. For such sets, we define $\Psi$, $\psi^{yz}$ and $\Gamma_\psi$ as in Section~\ref{sec:random-step}. For $h=1$, both sides are $0$. For $h=2$, if $g$ takes the values $a$ and $b$ at the two bijections, then both sides are $(a-b)^2/4$. Let $h\geq 3$. We may assume that $\E g(\psi)=0$. Let $\alpha=\E[g(\psi)^2]$, let $g_x(u)=\E[g(\psi)\mid\psi(x)=u]$ for $x\in X$ and $u\in U$, and let $\beta=\sum_{x\in X}\E[g_x(\psi(x))^2]$. For each $x\in X$, we will condition on $\psi(x)$ and apply the induction hypothesis to $X\setminus\{x\}$. This leaves the term $\E[g_x(\psi(x))^2]$, and the sum of these terms is $\beta$.

We first show that $\beta\leq h\alpha/(h-1)$. From now on in this proof, a sum over $x$ or $y$ is over $X$, and a sum over $u$ or $v$ is over $U$. Note that $\sum_{u}g_x(u)=h\,\E g(\psi)=0$ for $x\in X$. For distinct $x,y\in X$, the pair $(\psi(x),\psi(y))$ is uniform among the ordered pairs of distinct elements of $U$, and so
$$\E\big[g_x(\psi(x))g_y(\psi(y))\big]=\frac{1}{h(h-1)}\sum_{u\neq v}g_x(u)g_y(v)=-\frac{1}{h(h-1)}\sum_{u}g_x(u)g_y(u).$$
Let $\chi=\sum_{x}g_x(\psi(x))$. As $\sum_{u}\sum_{x}g_x(u)^2=h\beta$, we obtain
$$\E[\chi^2]=\beta-\frac{1}{h(h-1)}\sum_{u}\bigg(\Big(\sum_{x}g_x(u)\Big)^2-\sum_{x}g_x(u)^2\bigg)\leq\frac{h}{h-1}\,\beta.$$
Moreover, since $\E[g(\psi)\mid\psi(x)]=g_x(\psi(x))$ for $x\in X$, we have $\E[g(\psi)\chi]=\beta$. By the Cauchy--Schwarz inequality, $\beta^2\leq\alpha\,\E[\chi^2]\leq h\alpha\beta/(h-1)$, which implies $\beta\leq h\alpha/(h-1)$.

Now let $x\in X$. Note that, conditioned on $\psi(x)=u$, the restriction of $\psi$ to $X\setminus\{x\}$ is a uniformly random bijection onto $U\setminus\{u\}$, and a swap of two vertices of $X\setminus\{x\}$ keeps $\psi(x)$. As $\operatorname{Var}g(\psi)=\E\operatorname{Var}(g(\psi)\mid\psi(x))+\E[g_x(\psi(x))^2]$, the induction hypothesis gives
$$\alpha\leq\frac{1}{2(h-1)}\sum_{\{y,z\}\in\binom{X\setminus\{x\}}2}\E\big[(g(\psi^{yz})-g(\psi))^2\big]+\E[g_x(\psi(x))^2].$$
We take the average over $x\in X$. Each pair $\{y,z\}$ appears in the sum for $h-2$ vertices $x$, and so
$$\alpha\leq\frac{h-2}{h-1}\,\E\Gamma_\psi(g)+\frac{\beta}{h}\leq\frac{h-2}{h-1}\,\E\Gamma_\psi(g)+\frac{\alpha}{h-1}.$$
As $h\geq 3$, this proves the claim.
\end{proof}

By Claim~\ref{claim:transposition}, we have $\E\operatorname{Var}_\psi f\leq\E\Gamma_\psi(f)$, and therefore $\operatorname{Var}f\leq\E\Gamma_\psi(f)+\E\Gamma_\xi(f)=\E\Gamma(f)$.
\end{proof}
\fi

\end{document}